\documentclass[11pt,a4paper]{article}
\usepackage{mathrsfs}
\usepackage[T1]{fontenc}
\usepackage{lmodern}
\usepackage[margin=25mm]{geometry}
\usepackage{amsmath,amssymb,amsthm,mathtools,microtype}
\usepackage[colorlinks=true,linkcolor=blue,urlcolor=blue]{hyperref}
\numberwithin{equation}{section}
\newtheorem{theorem}{Theorem}[section]
\newtheorem{lemma}[theorem]{Lemma}
\newtheorem{proposition}[theorem]{Proposition}
\newtheorem{remark}[theorem]{Remark}

\newtheorem{definition}[theorem]{Definition}
\newcommand{\R}{\mathbb R}
\newcommand{\E}{\mathbb E}

\newcommand{\dd}{\,\mathrm d}
\newcommand{\Law}{\operatorname{Law}}
\newcommand{\TV}{\mathrm{TV}}
\title{Sharp Propagation of Chaos for Planar Coulomb Particles with Memory}
\author{%
Zehu Yu \quad Hongjun Gao\thanks{Corresponding author.}\\[0.5em]
\small School of Mathematics, Southeast University,\\
\small Nanjing 211189, P. R. China\\[0.3em]
\small \href{mailto:yuzehu98@163.com}{\texttt{yuzehu98@163.com}}
\quad
\href{mailto:hjgao@seu.edu.cn}{\texttt{hjgao@seu.edu.cn}}%
}
\date{}
\begin{document}
\maketitle
\begingroup
\renewcommand{\thefootnote}{}
\footnotetext[0]{This work is supported in part by the NSFC Grant No.
12571164 and the Jiangsu Provincial Scientific Research Center
of Applied Mathematics under Grant No.\ BK20233002.}
\endgroup
\begin{abstract}
We study a planar diffusive particle system associated with the Keller--Segel model with indirect signal production. Each particle interacts with the past positions of the other particles through the Coulomb kernel, with an exponentially decaying memory weight. For continuous initial probability densities that vanish at infinity, by using a global nonlinear reference solution with marginal densities bounded on finite time intervals and establishing exponential estimates for historical interactions with the Coulomb singularity under the reference law, we construct an exchangeable family of global weak solutions for every positive sensitivity, without spatial regularization. We first establish a bound on the joint path relative entropy that is independent of the particle number. Using this bound to close the entropy hierarchy, we obtain an explicit $O(k^2/N^2)$ upper bound on the relative entropy of the $k$-particle path marginal with respect to the $k$-fold product of the nonlinear reference path law. Pinsker's inequality then yields an explicit $O(k/N)$ upper bound on the total variation distance between these two path laws. For continuous compactly supported initial densities, we prove matching lower bounds of order $k^2/N^2$ in relative entropy and $k/N$ in total variation on every fixed time horizon $T>0$, with constants independent of $k$ and $N$, uniformly for $1\le k\le N$. Moreover, we show that when the time $T$ is sufficiently small, the one-particle marginal relative entropy has sharp order $T^3/N^2$, while the multi-particle marginal relative entropies have sharp order $T^3\log(1/T)k(k-1)/N^2$, uniformly for $2\leq k\leq N$. In the sharp short time estimates, the additional logarithmic factor $\log(1/T)$ in the multi-particle marginal relative entropies, compared to the one-particle case, stems from the distinct leading order terms of the projected drift error corresponding with the marginal entropy identity. Specifically, for $k \ge 2$, the leading contribution originates from the pairwise interactions among the $k$ observed particles; for $k = 1$, this term vanishes identically because self-interactions are excluded from the Coulomb kernel of the particle system.

\end{abstract}
\noindent\textbf{Keywords.} Coulomb interaction; Keller--Segel equation; indirect signal production; path relative entropy; propagation of chaos.

\noindent\textbf{MSC:} 60H30, 65C35, 92C17, 35K55.
\section{Introduction}
Chemotaxis describes directed motion in response to a chemical gradient.
The Keller--Segel model combines random individual motion with attraction towards a population generated signal and provides a basic framework for aggregation \cite{1970-JTB-KellerSegel, 1992-TAMS-JaegerLuckhaus}.
Deriving the macroscopic equation from an interacting particle system provides a rigorous justification of the continuum model. Quantitative propagation of chaos further measures the error in approximating the particle system by independent copies of the limiting nonlinear process.
In two dimensions, the attractive Coulomb kernel of Keller--Segel equations is defined by
\begin{equation}\label{eq:coulombkernel}
 K(z):=-\frac{z}{2\pi|z|^2},\qquad z\in\R^2\setminus\{0\},
 \qquad K(0):=0.
\end{equation}
It is singular at the origin, so classical propagation of chaos results based on globally Lipschitz interaction kernels~\cite{1967--McKean,1991--Sznitman} do not apply directly. The analysis must therefore account for the singular attraction when particles approach one another.

The classical two-dimensional Keller--Segel models with direct signal production include the parabolic--parabolic system
\begin{equation}\label{eq:classical_ks_pp}
\begin{cases}
 u_t=\Delta u-\chi\nabla\cdot(u\nabla v),\\
 v_t=\Delta v- v+u,
\end{cases}
\end{equation}
and the parabolic--elliptic system
\begin{equation}\label{eq:classical_ks_pe}
\begin{cases}
 u_t=\Delta u-\chi\nabla\cdot(u\nabla v),\\
 -\Delta v=u.
\end{cases}
\end{equation}
The latter system \eqref{eq:classical_ks_pe} uses the Coulomb kernel~\eqref{eq:coulombkernel}. For the classical planar Keller--Segel models with unit mass and diffusion coefficient one, global existence holds when $\chi<8\pi$ under the respective initial data assumptions, both in the parabolic--elliptic system~\eqref{eq:classical_ks_pe}~\cite{2006-EJDE-BlanchetDolbeaultPerthame,2016-FE-NagaiOgawa} and in the parabolic--parabolic system~\eqref{eq:classical_ks_pp}~\cite{2008-CMS-CalvezCorrias,2013-CVPDE-Mizoguchi}. For the parabolic--elliptic system~\eqref{eq:classical_ks_pe}, $\chi>8\pi$ yields finite time blow-up under suitable initial data assumptions~\cite{2006-EJDE-BlanchetDolbeaultPerthame}.
For the parabolic--parabolic model \eqref{eq:classical_ks_pp}, Schweyer~\cite{2014--Schweyer} constructed radially symmetric finite time blow-up solutions. 

Godinho and Qui\~ninao~\cite{2015-AIHPPS-GodinhoQuininao} studied a softened interaction of magnitude $|x|^{-\beta}$ on the particle system, $0<\beta<1$, rather than the Coulomb kernel \eqref{eq:coulombkernel}.
Fournier and Jourdain~\cite{2017-AAP-FournierJourdain} obtained existence of the planar Keller--Segel particle system for $\chi<8\pi$. In the very subcritical regime $\chi<2\pi$, they proved subsequential convergence of the empirical measure processes to weak solutions of the parabolic--elliptic Keller--Segel system~\eqref{eq:classical_ks_pe}, and moreover Tardy \cite{2024-EJP-Tardy} extended this convergence result to the regime $\chi<8\pi$.
Bresch, Jabin, and Wang \cite{2023-DMJ-BreschJabinWang} developed a modulated free energy method for singular attractive interactions, yielding a quantitative derivation of a periodic counterpart of the parabolic--elliptic model~\eqref{eq:classical_ks_pe} throughout the subcritical regime $\chi<8\pi$. In the supercritical regime $\chi>8\pi$, Fournier and Tardy \cite{2025-JEMSJ-FournierTardy} studied finite time explosion and
characterized the collision and clustering dynamics near explosion.
 For the history dependent parabolic--parabolic model~\eqref{eq:classical_ks_pp}, Fournier and Toma\v{s}evi\'{c} \cite{2023-JFA-FournierTomasevic} proved particle existence and identified subsequential empirical measure limits through a nonlinear martingale problem under a sufficiently small sensitivity condition. In subsequent work, Fournier and Toma\v{s}evi\'{c}~\cite{2026--FournierTomasevic} studied a two species particle system consisting of cells and chemoattractant particles with mollified interactions. Under a sufficiently small sensitivity condition and assumptions on the mollifiers, they proved subsequential convergence to the parabolic--parabolic Keller--Segel equation as the number of particles tends to infinity. For a fixed number of cells, they also obtained the non-Markovian one species particle system, introduced by Talay and Toma\v{s}evi\'{c}~\cite{2020-B-TalayTomasevic}, Toma\v{s}evi\'{c} \cite{2021-AAP-Tomasevic} and further studied by Fournier and Toma\v{s}evi\'{c}~\cite{2023-JFA-FournierTomasevic}, as the limit when the chemoattractant production rate tends to infinity. 

The Keller--Segel system with indirect signal production
\begin{equation}\label{eq:indirect_keller_segel_2}
\left\{\begin{array}{l}
u_t=\Delta u-\chi\nabla \cdot(u \nabla v), \\
0=\Delta v+w, \\
 w_t+ w=u
\end{array}\right.
\end{equation} 
introduces an intermediate field satisfying $\partial_tw=u-w$.
With zero initial intermediate field, $w(t)=\int_0^t e^{s-t}u(s)\dd s$.
At the microscopic level \eqref{eq:particle_system_IKS}, the current position of a particle therefore interacts with the entire weighted history of the other particles.
Tao and Winkler \cite{2017-JEMSJ-TaoWinkler} investigated infinite time aggregation for the indirect signal production model \eqref{eq:indirect_keller_segel_2} on a bounded domain, while Xiang and Yang \cite{2025-JEE-XiangYang} studied the critical mass phenomenon for the corresponding Cauchy problem on the plane. Based on the global existence theory of the deterministic equations \cite{2025-JEE-XiangYang}, Yu and Gao~\cite{2026--YuGao} established global well-posedness for the nonlinear stochastic McKean--Vlasov equation associated with this model \eqref{eq:indirect_keller_segel_2}. Their result, recalled in Theorem~\ref{thm:nonlinearinput}, provides the nonlinear reference process used in our analysis of the particle system \eqref{eq:particle_system_IKS}.

In this paper, we establish quantitative propagation of chaos for the particle system~\eqref{eq:particle_system_IKS} associated with the Keller--Segel model with indirect signal production. Let $C_0(\R^2)$ denote the space of continuous functions that vanish at infinity. For every $\chi>0$ and every initial probability density $\rho_0\in C_0(\R^2)$, Theorem~\ref{thm:uncutquantitative} constructs an exchangeable global weak solution of the unregularized particle system for each $N\ge2$, by using the nonlinear reference path law $Q$ supplied by \cite{2026--YuGao}. Moreover, for every $T>0$, the constructed particle path law $P_N$ satisfies
\[
 H\!\left(P_N|_{[0,T]}\,\middle|\,
 (Q|_{[0,T]})^{\otimes N}\right)\le C_T,
\]
where $C_T$ is independent of $N$, and $H(P\mid S)$ denotes the relative entropy of $P$ with respect to $S$.

For $1\le k\le N$, let $P_N^{(k)}:=\Law_{P_N}(X^1,\ldots,X^k)$ denote the joint law of the first $k$ particle trajectories and set
\[
 H_k(t):=H\!\left(
 P_N^{(k)}|_{[0,t]}\,\middle|\,
 (Q|_{[0,t]})^{\otimes k}
 \right).
\]
Building on the joint relative entropy bound obtained in Theorem~\ref{thm:uncutquantitative}, Theorem~\ref{thm:sharprate} establishes the quantitative
estimates
\[
 H_k(t)\le\mathcal C_T\frac{k^2}{N^2},
 \qquad
 \left\|P_N^{(k)}|_{[0,t]}-(Q|_{[0,t]})^{\otimes k}
 \right\|_{\TV}
 \le\sqrt{\frac{\mathcal C_T}{2}}\frac{k}{N},
\]
uniformly for $0\le t\le T$ and $1\le k\le N$, where $\|P-S\|_{\TV}:=\sup_A|P(A)-S(A)|$ denotes the total variation distance, and $\mathcal C_T$ is independent of $k$ and $N$.

For continuous compactly supported initial densities, Theorem~\ref{thm:lowerbound} establishes matching lower bounds of order $k^2/N^2$ in relative entropy and $k/N$ in total variation on every fixed time horizon $T>0$, uniformly for $1\le k\le N$. These results establish the optimal dependence on both $k$ and $N$ in the quantitative propagation of chaos estimates.

Finally, under the same assumptions as Theorem~\ref{thm:uncutquantitative}, Proposition~\ref{lem:multiparticleshorttimeentropy} determines the precise asymptotic behavior of the marginal path relative entropies as $T\downarrow0$. We obtain the distinct asymptotic orders
\[
 H_1(T)\asymp\frac{T^3}{N^2},
 \qquad
 H_k(T)\asymp\frac{k(k-1)}{N^2}T^3\log(1/T),
 \quad 2\le k\le N.
\]
 We also determine the leading coefficients explicitly in both asymptotic formulas.

Compared with the classical parabolic--elliptic Keller--Segel particle system \eqref{eq:classical_ks_pe}, the indirect signal production mechanism alters both the global well-posedness threshold and the quantitative structure of propagation of chaos. First, whereas the classical results of Fournier and Jourdain~\cite{2017-AAP-FournierJourdain}, Tardy~\cite{2024-EJP-Tardy}, and Bresch, Jabin, and Wang~\cite{2023-DMJ-BreschJabinWang} are restricted to the subcritical regime $0<\chi<8\pi$ due to the critical mass phenomenon of \eqref{eq:classical_ks_pe}, the exponentially decaying memory in the historical Coulomb interaction considered here eliminates this threshold and yields global weak solutions of the particle system \eqref{eq:particle_system_IKS} on $\mathbb{R}^2$ for every $\chi>0$ without spatial regularization. Second, while~\cite{2017-AAP-FournierJourdain,2024-EJP-Tardy} establish subsequence convergence of the empirical measures and \cite{2023-DMJ-BreschJabinWang} obtains a $L^\infty L^1$ bound of order $\sqrt{k}\,N^{-\theta}$ on the torus with some $\theta>0$, our analysis operates directly in path space on the whole plane. We obtain explicit $O(k^2/N^2)$ relative entropy and $O(k/N)$ total variation bounds for the $k$-particle path marginals, and establish matching lower bounds uniformly for $1\le k\le N$, thereby identifying the optimal convergence rates in both $k$ and $N$. Finally, our framework resolves the sharp short time behavior of the marginal relative entropies, and obtains the one-particle rate $T^3/N^2$ and the multi-particle rate $T^3\log(1/T)k(k-1)/N^2$ for $2\le k\le N$.

The construction for the classical Keller--Segel particle system with respect to \eqref{eq:classical_ks_pe} in~\cite{2017-AAP-FournierJourdain} relies on estimates for particle distances and collisions. A key ingredient is the antisymmetry of the simultaneous pair forces, $K(X_t^i-X_t^j)=-K(X_t^j-X_t^i)$, which allows interaction terms to be combined when applying It\^o's formula to squared particle distances and sums of squared distances from a cluster centre. Although the Coulomb kernel remains odd, the historical forces of the indirect signal-production model \eqref{eq:particle_system_IKS} are generally not antisymmetric under exchange of the particle labels,
\[
 \int_0^t e^{s-t}K(X_t^i-X_s^j)\dd s
 \ne-\int_0^t e^{s-t}K(X_t^j-X_s^i)\dd s,
\]
which shows that the force on particle \(i\) due to the past trajectory of particle \(j\) and the force on particle \(j\) due to the past trajectory of particle \(i\) are generally not opposite, unlike the instantaneous interaction in the classical Keller--Segel particle system. Thus the same calculations do not yield the Bessel-type equations used in~\cite{2017-AAP-FournierJourdain}. The modulated free energy method of~\cite{2023-DMJ-BreschJabinWang} uses an interaction energy, determined by the current particle positions, to obtain quantitative propagation of chaos with respect to \eqref{eq:classical_ks_pe}. In the present model \eqref{eq:particle_system_IKS}, the drift also depends on the past trajectories. Consequently, the drift in the evolution equation for the joint position density is the conditional expectation of the historical force given the current positions of all particles. More precisely, let $p_N(t,\mathbf x)$ denote the density of $(X_t^1,\ldots,X_t^N)$ under the constructed particle law $P_N$, where $\mathbf x:=(x_1,\ldots,x_N)\in(\R^2)^N$. It satisfies, in the sense of distributions,
\begin{equation}\label{eq:positiondensityevolution}
 \partial_t p_N(t,\mathbf x)
 =\sum_{i=1}^N\Delta_{x_i}p_N(t,\mathbf x)
 -\sum_{i=1}^N\nabla_{x_i}\cdot
 \bigl(p_N(t,\mathbf x)\beta_i^N(t,\mathbf x)\bigr),
 \qquad p_N(0,\mathbf x)=\prod_{i=1}^N\rho_0(x_i),
\end{equation}
where the conditional drift is
\begin{equation}\label{eq:positionconditionaldrift}
 \beta_i^N(t,\mathbf x)
 :=\frac\chi N\sum_{j\ne i}
 \E_{P_N}\!\left[
 \left.\int_0^t e^{s-t}K(x_i-X_s^j)\dd s
 \,\right|\,X_t^1=x_1,\ldots,X_t^N=x_N
 \right].
\end{equation}
 The conditional distribution of the past trajectories in~\eqref{eq:positionconditionaldrift} is not determined by $p_N(t,\cdot)$ alone, so~\eqref{eq:positiondensityevolution} does not give a closed evolution for the joint position density.

The lack of antisymmetry of the historical forces and the absence of a closed evolution equation for the joint position density motivate us to work directly on path space. We construct the interacting particle law by a Girsanov change of measure from $Q^{\otimes N}$, where $Q$ is the path law of the nonlinear reference process constructed in~\cite{2026--YuGao}. For the stochastic integral in the Girsanov change of measure to be well defined, the difference between the particle drift and the nonlinear reference drift must be square integrable in time almost surely. A natural approach to estimating the squared historical force is to apply the Cauchy--Schwarz inequality in time. However, this leads to an integral involving the squared Coulomb kernel, which is not locally integrable in two dimensions and may therefore have infinite expectation. We overcome this difficulty by estimating higher moments of the historical force directly. Following the classical argument underlying Kac's moment formula \cite{1999-SPA-FitzsimmonsPitman}, we exploit the Markov property of Brownian motion and heat kernel estimates to control the spatial singularity of the Coulomb kernel by integrable singularities in the time variables, as shown in Appendix~\ref{app:occupation}. This allows us to establish exponential integrability of the squared historical force under the Brownian reference law. Using Girsanov's theorem and uniqueness in law for the reference equation, we transfer this estimate to the nonlinear reference law. Then, we exploit the fact that, under the product reference law, given the trajectory of particle $i$, the contributions of the other particles to the historical force on particle $i$ are independent. By centering these forces conditionally, we establish an exponential moment bound for the sum of squared drift fluctuations that is uniform in the number of particles in Proposition \ref{prop:totalfluctuation}.

A further difficulty is that square integrability in time of the drift difference only guarantees that the corresponding stochastic exponential in the Girsanov transform is a local martingale. To construct the interacting particle law, we must establish its true martingale property. However, the available exponential moment estimates do not directly verify Novikov's condition for arbitrary sensitivity and time horizons as shown in Remark \ref{rem:novikovdensity}. To overcome this difficulty, instead of using Girsanov transform directly, we use the Girsanov transform with suitable stopping times, and prove that the exponential moment bound enables us to control the relative entropy of the stopped particle laws uniformly in the stopping level and hence establish uniform integrability of the stopped Girsanov densities. The uniform integrability and Vitali's convergence theorem yield the true martingale property of the unstopped Girsanov density. Consequently, we construct a global weak solution of the unregularized particle system for every $\chi>0$ and simultaneously obtain a bound on its joint path relative entropy that is uniform in $N$ on every finite time interval, without assuming any prior integrability estimates under the interacting law.

To establish quantitative propagation of chaos, we adopt the hierarchy of relative entropies on path space developed by Lacker~\cite{2023-PMP-Lacker}, whose framework already accommodates non-Markovian interactions. Applying this framework to the present model requires suitable integrability estimates for the singular historical interaction under the interacting particle law, which can be obtained by using the exponential moment estimate under the reference law and the joint entropy bound. Following Lacker's method~\cite{2023-PMP-Lacker}, we control the contribution of the unobserved particles through the difference between successive marginal relative entropies. For the interactions among the observed particles, we adapt the exponential moment argument used in the construction of the particle system \eqref{eq:particle_system_IKS}. Combined with the entropy inequality \eqref{eq:entropyvariational}, this approach allows us to retain the sharp quadratic dependence on $k$ in the entropy hierarchy. Finally, we construct an explicit comparison function to close the hierarchy and obtain upper bounds of order $k^2/N^2$ in relative entropy and $k/N$ in total variation.

To establish the optimality of rates of propagation of chaos, we investigate the effects of excluding self-interaction in the particle system \eqref{eq:particle_system_IKS} and the correlations between distinct particles. In the particle system \eqref{eq:particle_system_IKS}, each particle interacts with only $N-1$ other particles. For a single observed particle, the exclusion of self-interaction produces a bias, which turns out to be the dominant term and yields the optimal rate in $N$ for the one-particle marginal. However, a lower bound based on a single particle alone does not capture the dependence on the number  $k\ge 2$ of observed particles. For $k\ge2$, we show that, at sufficiently small positive times, the drift error \eqref{eq:driftcenteredpairs} of each observed particle is positively correlated with the centered initial position of every other observed particle. Quantifying the cumulative effect of these correlations yields a lower bound of order $k^2/N^2$ in relative entropy. Since the entropy lower bound does not imply a corresponding lower bound in total variation through Pinsker's inequality, we further construct a bounded functional of the observed trajectories that detects these correlations and yields a lower bound of order $k/N$. This establishes the optimal dependence on both $k$ and $N$ in relative entropy and total variation.

Finally, we investigate how the Coulomb singularity influences the short time behavior of the marginal relative entropies. Although the bounds on marginal path relative entropy are sharp in both $k$ and $N$ for each fixed $T>0$, the sharp dependence on $T$ as $T\to 0$  remains to be determined. By identifying the leading contributions to the projected drift error \eqref{eq:sharpdecomposition}, we reveal two distinct mechanisms. For a single observed particle, the leading contribution arises from the drift correction caused by the exclusion of self-interaction. For two or more observed particles, the fluctuations of their mutual historical interactions become dominant. A precise analysis of the second moment of the historical interaction between two independent reference particles reveals a logarithmic factor, which arises from the Coulomb singularity in two dimensions. This explains the distinct asymptotic orders $T^3/N^2$ and $T^3\log(1/T)k(k-1)/N^2$ of the one-particle and multi-particle path relative entropies, respectively. Thus, using the entropy identity \eqref{eq:marginalentropyidentity}, we derive explicit formulas in both asymptotic expansions of marginal relative entropies.

The paper is organized as follows.
Section~\ref{sec:model} introduces the model and states the main results.
Section~\ref{sec:exponential} establishes exponential moment estimates for the historical force and the particle drift fluctuations under the reference law.
Section~\ref{sec:uncutentropy} constructs a global particle weak solution and bounds its path relative entropy with respect to the product reference law by a constant independent of the number of particles.
Section~\ref{sec:sharprate} proves the quantitative upper bounds on marginal path relative entropy and total variation distance.
Section~\ref{sec:optimality} establishes matching lower bounds in both distances, uniformly for $1\le k\le N$, and obtains the sharp short time estimates for the marginal relative entropies.
The appendices provide some auxiliary proofs.

\section{The particle system and main results}\label{sec:model}
Recall the Coulomb kernel $K$ defined in~\eqref{eq:coulombkernel}.
For $\chi>0$, unit mass, and $w_0=0$, consider the following particle system associated with the indirect signal-production Keller--Segel system \eqref{eq:indirect_keller_segel_2} in two dimensions,
\begin{equation}\label{eq:particle_system_IKS} 
 \dd X_t^i=\frac\chi N\sum_{j\ne i}
 \left(\int_0^t e^{s-t}K(X_t^i-X_s^j)\dd s\right)
 \mathbf1_{\{X_t^i\ne X_t^j\}}\dd t+\sqrt2\dd\widetilde W_t^i.
\end{equation}
\begin{definition}[Particle weak solution]\label{def:particlesolution}
A weak solution of~\eqref{eq:particle_system_IKS} consists of a filtered probability space, an adapted continuous $\R^{2N}$-valued process $\mathbf X:=(X^1,\ldots,X^N)$, and a $2N$-dimensional standard Brownian motion $\widetilde{\mathbf W}:=(\widetilde W^1,\ldots,\widetilde W^N)$, independent of the initial positions $\mathbf X_0:=(X^1_0,\ldots,X^N_0)$, such that the integral form of~\eqref{eq:particle_system_IKS} holds almost surely for every time.
For every $T<\infty$ and $i\ne j$, require
$\int_0^t e^{s-t}|K(X_t^i-X_s^j)|\dd s<\infty$ for almost every $t\le T$, almost surely.
In addition, for every $i$, the full drift in~\eqref{eq:particle_system_IKS} is time integrable almost surely, i.e.,
\[
 \int_0^T\left|
 \frac\chi N\sum_{j\ne i}
 \left(\int_0^t e^{s-t}K(X_t^i-X_s^j)\dd s\right)
 \mathbf1_{\{X_t^i\ne X_t^j\}}
 \right|\dd t<\infty.
\]
\end{definition}
The candidate mean-field equation for the particle system is
\begin{equation}\label{eq:mckean_vlasov_IKS}
 \dd Y_t=b[\rho](t,Y_t)\dd t+\sqrt2\dd W_t,\quad
 b[\rho](t,x):=\chi\int_0^t e^{s-t}(K*\rho_s)(x)\dd s,
 \quad\Law(Y_t)=\rho_t(x)\dd x.
\end{equation}
We call $Y$ the reference process.

We recall the global strong well-posedness result for the nonlinear equation \eqref{eq:mckean_vlasov_IKS} from \cite[Theorem 1.2]{2026--YuGao}.
\begin{theorem}\label{thm:nonlinearinput}
Let $\rho_0\in C_0(\R^2)$ be a probability density, and let $\chi>0$. Equation~\eqref{eq:mckean_vlasov_IKS} admits a global strong solution $Y$ with initial density $\rho_0$. Pathwise uniqueness holds in the class of solutions whose marginal densities are bounded on finite time intervals. The time marginals of the constructed solution coincide with the deterministic density of the indirect signal-production Keller--Segel equations with $w_0=0$,
\begin{equation}\label{eq:indirect_keller_segel}
 \partial_t\rho=\Delta\rho-\chi\nabla\!\cdot(\rho\nabla v),\qquad
 -\Delta v=w,\qquad \partial_tw=\rho-w,
\end{equation}
which satisfies, for every $T<\infty$,
\begin{equation}\label{eq:MVinput}
 \sup_{0\le t\le T}\|\rho_t\|_\infty<\infty,\qquad \|\rho_t\|_1=1.
\end{equation}
For each $t\ge0$, let
\[
 e_t:C([0,\infty);\R^2)\longrightarrow\R^2,
 \qquad e_t(\omega):=\omega(t),
\]
be the evaluation map at time $t$.
Define the nonlinear reference path law by
\begin{equation}\label{eq:nonlinearpathlaw}
 Q:=\Law(Y),\qquad
 Q\circ e_t^{-1}=\Law(Y_t)=\rho_t(x)\dd x.
\end{equation}

\end{theorem}

Splitting the unit ball and its complement gives, for $f\in L^1\cap L^\infty$,
\begin{equation}\label{eq:convolutionbound}
 \|K*f\|_\infty\le\|f\|_\infty+\frac1{2\pi}\|f\|_1.
\end{equation}
Indeed, the integral of $|K|$ on the unit ball is $1$, while outside it, $|K|\le1/(2\pi)$.
Throughout the particle analysis, we fix the nonlinear density family $\rho$ supplied by Theorem~\ref{thm:nonlinearinput}. The resulting $b[\rho]$ is a prescribed deterministic Borel drift. By~\eqref{eq:convolutionbound}, it satisfies
\begin{equation}\label{eq:referencedriftbound}
 |b[\rho](s,x)|\le B_T,\qquad 0\le s\le T,\quad x\in\R^2,
\end{equation}
where $B_T$ is defined in~\eqref{eq:uncutconstants}.

\subsection{Notations and conventions}\label{sec:notations_conventions}

Define
\begin{equation}\label{eq:uncutconstants}
 \begin{split}
 B_T&:=\chi\left(\sup_{s\le T}\|\rho_s\|_\infty+\frac1{2\pi}\right),\qquad
 \alpha_T:=\frac\pi{9T},\qquad\Lambda_T:=\sqrt2 e^{B_T^2T/4},\\
 \lambda_T&:=\frac{\alpha_T}{64\chi^2\Lambda_T},\qquad
 C_T:=\left(\log2+\frac1{32}\right)\left(e^{T/(4\lambda_T)}-1\right).
 \end{split}
\end{equation}
These constants are independent of $N$, and they are explicit in $T,\chi$ and the nonlinear density bound in~\eqref{eq:MVinput}.

On the canonical path space $C([0,\infty);(\R^2)^N)$, let
\[
 \mathcal F_t
 :=\sigma\{\boldsymbol\omega\mapsto\boldsymbol\omega(s):0\le s\le t\}
\]
be the raw canonical filtration.
Probability laws and their finite time restrictions are defined on the Borel sigma fields of the corresponding path spaces.
For stochastic calculus under a specified probability law, we use the usual augmentation of this filtration on a fixed finite interval when needed.
The consistency and extension arguments are carried out on the raw Borel path spaces.
The same convention applies to the filtration $(\mathcal F_t^k)_{t\ge0}$ generated by the first $k$ coordinates.

For probability measures $P,S$ on the same space, define the relative entropy by
\[
 H(P\mid S):=\int\log\!\left(\frac{\dd P}{\dd S}\right)\dd P
\]
when $P\ll S$, and set $H(P\mid S):=+\infty$ otherwise. Define the total variation distance by $\|P-S\|_{\TV}:=\sup_A|P(A)-S(A)|$, so Pinsker's inequality~\cite[Lemma~2.5(i)]{Tsybakov2009} reads
\begin{equation}\label{eq:pinsker}
	\|P-S\|_{\TV}^2\le H(P\mid S)/2.
\end{equation}
We write $\|f\|_p$ for the $L^p(\R^2)$ norm of $f$,
$1\le p\le\infty$, and $|v|$ for the Euclidean norm
of a vector $v$. In particular,
\begin{equation}\label{eq:apptvl1}
 \|p\dd x-q\dd x\|_{\TV}=\frac12\|p-q\|_1
\end{equation}
for probability densities $p,q$. Indeed, the equality $\int(p-q)\dd x=0$ implies equality of the integrals of the positive and negative parts, so
\[
 \sup_A\left|\int_A(p-q)\dd x\right|
 =\int(p-q)_+\dd x=\frac12\int|p-q|\dd x.
\]
The supremum is attained at $A=\{p\ge q\}$.
For probability laws $P,S$ on the same measurable space, take the common dominating measure $\mu:=P+S$ and write $p:=\dd P/\dd\mu$ and $q:=\dd S/\dd\mu$.
The preceding positive and negative parts calculation, with $\dd\mu$ in place of $\dd x$, gives
$\int|p-q|\dd\mu=2\|P-S\|_{\TV}$.
Thus, for every bounded measurable real valued function $f$,
\begin{equation}\label{eq:tvboundedobservable}
\begin{aligned}
 |\E_P f-\E_S f|
 &=\left|\int f(p-q)\dd\mu\right|\\
 &\le\|f\|_\infty\int|p-q|\dd\mu
 =2\|f\|_\infty\|P-S\|_{\TV}.
\end{aligned}
\end{equation}

An expectation subscript specifies the probability law of integration. For a probability law $P$, $\E_P F:=\int F\dd P$. We use the following specific laws.
\begin{itemize}
\item $\E_z$ is expectation for the Brownian diffusion $Z_s=z+\sqrt2W_s$ started at the deterministic point $z$.
\item Let $R$ denote the law of $Z_t=Z_0+\sqrt2 W_t$, where $W$ is a standard two-dimensional Brownian motion and $Z_0$ is independent of $W$ with distribution $\rho_0(x)\dd x$. For nonnegative measurable path functions,
\begin{equation}\label{eq:brownianmixture}
 \E_R F(Z)=\int_{\R^2}\rho_0(z)\E_z F(Z)\dd z.
\end{equation}
Thus bounds uniform in the starting point under $\E_z$ also hold under $\E_R$.
\item Recall $Q$ from~\eqref{eq:nonlinearpathlaw}. It is the path law of the solution $Y$ fixed in Theorem~\ref{thm:nonlinearinput}, and the candidate limiting path law for the particles.
The product $Q^{\otimes N}$ describes independent copies of this nonlinear path. $Q$ and $Q^{\otimes N}$ are both called the nonlinear reference law.
\item $P_{N,m}$ is the interacting law with the stopping time constructed in  Lemma~\ref{lem:localizedconstruction}, and $P_N$ is its unstopped counterpart, which is the constructed law of the particle system \eqref{eq:particle_system_IKS}.
\end{itemize}
The notation $\E_P[F|\mathcal X^i]$ means conditional expectation under $P$ given the sigma field generated by the $i$th path of the stochastic process $\boldsymbol{\mathcal X}:=(\mathcal X^1, \ldots,\mathcal X^N)$, and $\E_P[F|\mathcal F_s]$ denotes the conditional expectation of $F$ under $P$ given the information contained in $\{\mathcal F_r\}_{0\le r \le t}$ up to time $s$. We write $\mathbf Y:=(Y^1,\ldots,Y^N)$ for the independent nonlinear reference processes under $Q^{\otimes N}$, $\mathbf X^{(m)}:=(X^{1,m},\ldots,X^{N,m})$ for coordinates under $P_{N,m}$, and $\mathbf X:=(X^1,\ldots,X^N)$ for coordinates under $P_N$. Most bold symbols denote vectors indexed by particle labels, such as $\mathbf X$, $\mathbf Y $, $\mathbf W:=(W^1,\ldots,W^N)$, $\mathbf x:=(x_1,\ldots,x_N)$, and $\boldsymbol\omega:=(\omega^1,\ldots,\omega^N)$, etc. Individual components are written without boldface, although each takes values in $\R^2$ or $C([0,T];\R^2)$.

\subsection{Main results}\label{sec:mainresults}
This section collects the three main results. Theorem~\ref{thm:uncutquantitative} constructs a global particle path law for the unregularized system~\eqref{eq:particle_system_IKS}. Theorem~\ref{thm:sharprate} bounds the marginal path relative entropy by $O(k^2/N^2)$ and the total variation distance by $O(k/N)$. For continuous compactly supported initial densities, Theorem~\ref{thm:lowerbound} gives matching lower bounds in both distances, uniformly for $1\le k\le N$, on every fixed time horizon $T>0$. The proofs appear in Sections~\ref{sec:uncutentropy}, \ref{sec:sharprate}, and~\ref{sec:optimality}, respectively.
\begin{theorem}[Weak solution of the particle system \eqref{eq:particle_system_IKS}]\label{thm:uncutquantitative}
Let $\rho_0\in C_0(\R^2)$ be a probability density, and let $\chi>0$ be arbitrary. Let $Q$ be the reference path law supplied by Theorem~\ref{thm:nonlinearinput}. Then one can construct a weak solution of the particle system \eqref{eq:particle_system_IKS} with initial law $\rho_0^{\otimes N}$, as in Definition \ref{def:particlesolution}. Moreover, for each $N$, the constructed exchangeable law $P_N$ of the global weak solution of~\eqref{eq:particle_system_IKS} satisfies that, for every finite time $T$,
\begin{equation}\label{eq:uncutentropybound}
 H(P_N|_{[0,T]}\mid Q|_{[0,T]}^{\otimes N})\le C_T,
\end{equation}
where $C_T$ is given by~\eqref{eq:uncutconstants}.
\end{theorem}

\begin{theorem}[Upper bounds on total variation distance and marginal relative entropy]\label{thm:sharprate}
Under the assumptions of Theorem~\ref{thm:uncutquantitative}, the same constructed laws satisfy, for all $N\ge2$, $1\le k\le N$, and $0\le t\le T$,
\begin{equation}\label{eq:sharpclaims}
 H(P_N^{(k)}|_{[0,t]}\mid Q|_{[0,t]}^{\otimes k})
 \le \mathcal C_T\frac{k^2}{N^2},\qquad
 \|P_N^{(k)}|_{[0,t]}-Q|_{[0,t]}^{\otimes k}\|_{\TV}
 \le\sqrt{\mathcal C_T/2}\,\frac{k}{N}.
\end{equation}
Recall $B_T,\lambda_T,C_T$ from~\eqref{eq:uncutconstants}. An explicit choice of $\mathcal C_T$ is
\begin{equation}\label{eq:sharpconstant}
 \mathcal C_T:=
 \left[C_T+T\left(\frac{3\log2}{8\lambda_T}+\frac{3B_T^2}{4}\right)\right]
 \exp\left\{\frac{15T}{16\lambda_T}\right\}.
\end{equation}

\end{theorem}

\begin{theorem}[Matching lower bounds on total variation distance and marginal relative entropy]\label{thm:lowerbound}
Let $\rho_0\in C_c(\R^2)$ be a nonnegative probability density, and let $\chi>0$. Retain the nonlinear reference law $Q$ of Theorem \ref{thm:nonlinearinput} and constructed laws of Theorem~\ref{thm:uncutquantitative}. Choose $\varphi\in C_c^\infty(\R^2)$ equal to $|x|^2$ on a neighborhood of $\operatorname{supp}\rho_0$. Then there is $t_*>0$, independent of $N$, such that for $0<t\le t_*$,
\begin{equation}\label{eq:lowerTV}
 \|\Law_{P_N}(X_t^1)-\rho_t(x)\dd x\|_{\TV}
 \ge\frac{\chi t^2}{16\pi\|\varphi\|_\infty}\frac1N.
\end{equation}
For every $T>0$, there are positive constants $c_T,c_T^{\mathrm{ent}}$, independent of $N,k$, such that for all $N\ge2$ and $1\le k\le N$,
\begin{equation}\label{eq:optimalfixedTV}
 c_T\frac{k}{N}
 \le\|P_N^{(k)}|_{[0,T]}-Q|_{[0,T]}^{\otimes k}\|_{\TV}
 \le\sqrt{\frac{\mathcal C_T}{2}}\frac{k}{N},
\end{equation}
\begin{equation}\label{eq:optimalfixedentropy}
 \frac{c_T^{\mathrm{ent}}k^2}{N^2}
 \le H(P_N^{(k)}|_{[0,T]}\mid Q|_{[0,T]}^{\otimes k})
 \le\frac{\mathcal C_T k^2}{N^2}.
\end{equation}
The constants $c_T$ and $c_T^{\mathrm{ent}}$ are specified in~\eqref{eq:collectivetvlowerconstant} and~\eqref{eq:entropylowerconstant}, respectively.
\end{theorem}

The next proposition determines the short time order of marginal path relative entropies by computing the leading contribution in the projected drift error \eqref{eq:sharpdecomposition}.

\begin{proposition}\label{lem:multiparticleshorttimeentropy}
Under the assumptions of Theorem~\ref{thm:uncutquantitative},
\begin{equation}\label{eq:multiparticleentropyasymptotic}
\begin{aligned}
 H(P_N^{(k)}|_{[0,T]}\mid Q|_{[0,T]}^{\otimes k})
 =\frac{\chi^2\|\rho_0\|_2^2}{48\pi}\frac{k(k-1)}{N^2}
   T^3\log(1/T)\bigl(1+o(1)\bigr),\qquad \text{as } T\downarrow0,
\end{aligned}
\end{equation}
where $o(1)$ is uniform over $2\le k\le N$.
If $k=1$, then
\begin{equation}\label{eq:oneparticleentropyasymptotic_2}
 H(P_N^{(1)}|_{[0,T]}\mid Q|_{[0,T]})=\frac{\chi^2T^3}{12N^2}
       \int_{\R^2}|(K*\rho_0)(x)|^2\rho_0(x)\dd x
       +o\left(\frac{T^3}{N^2}\right), \qquad \text{as } T\downarrow0.
\end{equation}
\end{proposition}

\section{Exponential estimates for historical interactions}\label{sec:exponential}
The moment estimate in the following lemma uses the classical Kac moment method of \cite{1999-SPA-FitzsimmonsPitman}. 
Here we argue directly by ordering times and iterating conditional expectations using the Markov property.

\begin{lemma}\label{lem:occupation}
For each fixed point $z\in \mathbb R^2$, let $Z_s:=z+\sqrt2W_s$ be planar Brownian motion and let $A_h(a):=\int_0^h|Z_s-a|^{-1}\dd s$.
For $h>0$,
\begin{equation}\label{eq:exp}
 \sup_{z,a}\E_z e^{\theta A_h(a)^2}\le(1-9\pi\theta h)^{-1},\qquad h>0,\quad 0\le\theta<(9\pi h)^{-1}.
\end{equation}
\end{lemma}

\begin{proof}
	The details of the proof are given in Appendix \ref{app:occupation}.
\end{proof}

The following lemma establishes weak well-posedness of the frozen reference equation~\eqref{eq:frozenreferenceequation}. In Lemma~\ref{lem:historysubgaussian}, weak uniqueness in law, together with Girsanov's theorem, allows expectations under the nonlinear reference law $Q$ to be written as weighted expectations under the Brownian reference law $R$. This representation transfers the Brownian occupation estimates in Lemma \ref{lem:occupation} to the nonlinear reference process $Y$. After rescaling the coordinates by $1/\sqrt2$, it also verifies the reference equation requirement of~\cite[Definition 2.1]{2023-PMP-Lacker}, used for the marginal path entropy identity in Lemma~\ref{lem:marginalentropy}.

\begin{lemma}\label{lem:frozenreference}
Let $k\ge1$, $0\le r<T$, and $\gamma\in C([0,r];(\R^2)^k)$. The following system, indexed by $i=1,\ldots,k$,
\begin{equation}\label{eq:frozenreferenceequation}
 Y_t^{r,\gamma,i}=
 \begin{cases}
  \gamma_t^i, & 0\le t\le r,\\[0.3em]
  \displaystyle
  \gamma_r^i+\int_r^t b[\rho](s,Y_s^{r,\gamma,i})\dd s
  +\sqrt2(W_t^i-W_r^i), & r<t\le T
 \end{cases}
\end{equation}
 has a weak solution that is unique in law.

We write $\mathbf Y^{r,\gamma}:=(Y^{r,\gamma,1},\ldots,Y^{r,\gamma,k})$ to indicate the starting time and prescribed history. The family $\rho$ is the fixed nonlinear density family supplied by Theorem~\ref{thm:nonlinearinput}.
\end{lemma}
\begin{proof}
Fix $T>0$ and recall the drift bound in~\eqref{eq:referencedriftbound}.
For any starting time $r\le T$ and deterministic history $\gamma\in C([0,r];(\R^2)^k)$,
let $\mathbf W:=(W^1,\ldots,W^k)$ be a standard
$2k$-dimensional Brownian motion. Define the
process $\mathbf Z^{r,\gamma}:=(Z^{r,\gamma,1},\ldots,Z^{r,\gamma,k})$ by
\[
 Z_t^{r,\gamma,i}:=
 \begin{cases}
  \gamma_t^i, & 0\le t\le r,\\
  \gamma_r^i+\sqrt2(W_t^i-W_r^i), & r<t\le T,
 \end{cases}
 \qquad 1\le i\le k.
\]
Denote its law on $C([0,T];(\R^2)^k)$ by $R_{r,\gamma}$.
Define
\[
 L_{r,t}:=\exp\left\{\frac1{\sqrt2}\sum_{i=1}^k\int_r^t b[\rho](s,Z_s^{r,\gamma,i})\cdot\dd W_s^i
 -\frac14\int_r^t\sum_{i=1}^k|b[\rho](s,Z_s^{r,\gamma,i})|^2\dd s\right\}.
\]
The bound
\[
 \E_{R_{r,\gamma}}\exp\left\{\frac14\int_r^T\sum_{i=1}^k|b[\rho](s,Z_s^{r,\gamma,i})|^2\dd s\right\}
 \le e^{kB_T^2(T-r)/4}<\infty
\]
verifies Novikov's condition, so Girsanov's theorem yields weak existence for the frozen reference equation~\eqref{eq:frozenreferenceequation}.

To prove uniqueness in law for~\eqref{eq:frozenreferenceequation}, let $(\mathbf Z^{r,\gamma},\mathbf B,P)$ be any weak solution of equation \eqref{eq:frozenreferenceequation} with history $\gamma$. Here $P$ is the probability measure on the underlying filtered space, $\mathbf Z^{r,\gamma}:=(Z^{r,\gamma,1},\ldots,Z^{r,\gamma,k})$ is the solution process, and $\mathbf B:=(B^1,\ldots,B^k)$ is its driving standard $2k$-dimensional Brownian motion. Thus~\eqref{eq:frozenreferenceequation} holds with $Y^{r,\gamma,i}$ and $W^i$ replaced by $Z^{r,\gamma,i}$ and $B^i$, respectively. Define
\[
 J_{r,T}:=\exp\left\{-\frac1{\sqrt2}\sum_i\int_r^T b[\rho](s,Z_s^{r,\gamma,i})\cdot\dd B_s^i
 -\frac14\int_r^T\sum_i|b[\rho](s,Z_s^{r,\gamma,i})|^2\dd s\right\}
\]
Boundedness of $b[\rho]$ verifies Novikov's condition, so $(J_{r,t})_{r\le t\le T}$ is a true martingale under $P$ with respect to $(\mathcal F_t)_{r\le t\le T}$, where $J_{r,t}$ is defined by replacing $T$ with $t$ in the preceding display. In particular, $J_{r,r}=1$ and $\E_P J_{r,T}=1$. Define $\dd\widehat P:=J_{r,T}\dd P$ on $\mathcal F_T$. By Girsanov's theorem,
\begin{equation}\label{eq:frozeninversebrownian}
 W_t^i-W_r^i=B_t^i-B_r^i+\frac1{\sqrt2}
 \int_r^t b[\rho](s,Z_s^{r,\gamma,i})\dd s,\qquad r\le t\le T,
\end{equation}
is a Brownian increment process under $\widehat P$. Substituting~\eqref{eq:frozeninversebrownian} into~\eqref{eq:frozenreferenceequation} gives $\dd Z_s^{r,\gamma,i}=\sqrt2\dd W_s^i$ for $s\ge r$, which implies
\begin{equation}\label{eq:frozeninversepathlaw}
 \Law_{\widehat P}(\mathbf Z^{r,\gamma}|_{[0,T]})=R_{r,\gamma}.
\end{equation}
 Rewrite~\eqref{eq:frozeninversebrownian} as
\[
 \dd B_s^i=\dd W_s^i-\frac1{\sqrt2}b[\rho](s,Z_s^{r,\gamma,i})\dd s.
\]
Substituting this differential relation into the stochastic integral in $\log J_{r,T}$ yields
\begin{equation}\label{eq:frozeninverselog}
 \log J_{r,T} =-\frac1{\sqrt2}\sum_i\int_r^T b[\rho](s,Z_s^{r,\gamma,i})\cdot\dd W_s^i
   +\frac14\int_r^T\sum_i|b[\rho](s,Z_s^{r,\gamma,i})|^2\dd s,
\end{equation}
\begin{equation}\label{eq:frozenreciprocal}
 J_{r,T}^{-1}=\exp\left\{\frac1{\sqrt2}\sum_i\int_r^T b[\rho](s,Z_s^{r,\gamma,i})\cdot\dd W_s^i
 -\frac14\int_r^T\sum_i|b[\rho](s,Z_s^{r,\gamma,i})|^2\dd s\right\}=L_{r,T}(\mathbf Z^{r,\gamma}).
\end{equation}
 For every bounded Borel path function $F$,~\eqref{eq:frozeninversepathlaw} and~\eqref{eq:frozenreciprocal} imply
\begin{equation}\label{eq:frozenuniquelaw}
 \begin{aligned}
 \E_P F(\mathbf Z^{r,\gamma})&=\E_{\widehat P}[J_{r,T}^{-1}F(\mathbf Z^{r,\gamma})]
 =\E_{\widehat P}[L_{r,T}(\mathbf Z^{r,\gamma})F(\mathbf Z^{r,\gamma})]\\
 &=\int L_{r,T}(\omega)F(\omega)\,R_{r,\gamma}(\dd\omega),
 \end{aligned}
\end{equation}
 which proves uniqueness in law for~\eqref{eq:frozenreferenceequation}.
\end{proof}

We next transfer the Brownian estimate of Lemma~\ref{lem:occupation} to the nonlinear reference law $Q$.

\begin{lemma}\label{lem:historysubgaussian}
Let $\alpha_T$ and $\Lambda_T$ be as in~\eqref{eq:uncutconstants}.
For $0<t\le T$ and $a\in\R^2$,
\begin{equation}\label{eq:historysquareexp}
 \E_Q\exp\left\{\alpha_T
 \left|\int_0^t e^{s-t}K(a-Y_s)\dd s\right|^2\right\}\le\Lambda_T.
\end{equation}
\end{lemma}
\begin{proof}
\emph{Step 1. Identifying the reference laws and weighted Brownian laws.}
Under the Brownian reference law $R$, set
$Z_s=Z_0+\sqrt2W_s$, where $Z_0$ has density $\rho_0$ and is independent of the standard planar Brownian motion $W$.
Define the stochastic exponential
\begin{equation}\label{eq:brownian_girsanov_density}
	 L_t:=\exp\left\{\frac1{\sqrt2}\int_0^t b[\rho](s,Z_s)\cdot\dd W_s
 -\frac14\int_0^t|b[\rho](s,Z_s)|^2\dd s\right\}.
\end{equation}
The drift bound in~\eqref{eq:referencedriftbound} ensures Novikov's condition under $R$. Hence $(L_t)_{0\le t\le T}$ is a true martingale under $R$ with respect to $(\mathcal F_t)_{0\le t\le T}$, with $L_0=1$ and $\E_R L_t=1$. Define
$\dd\widehat Q:=L_t\dd R$ on $\mathcal F_t$. Since $\E_R(L_t\mid\mathcal F_0)=L_0=1$, for every Borel set $A\in \mathcal B (\mathbb R^2)$, we obtain
\begin{equation}\label{eq:martingale_preserve_initial_distribution}
	\widehat Q(Z_0\in A)
 =\E_R[L_t\mathbf1_{\{Z_0\in A\}}]
 =\E_R[\mathbf1_{\{Z_0\in A\}}\E_R(L_t\mid\mathcal F_0)]
 =R(Z_0\in A),
\end{equation}
and then
\begin{equation}\label{eq:equ_Z0_distri.}
\operatorname{Law}_{\widehat{Q}}\left(Z_0\right)=\operatorname{Law}_R\left(Z_0\right)=\rho_0(x) \mathrm{d} x .
\end{equation}
Girsanov's theorem makes
$\widehat W_s=W_s-2^{-1/2}\int_0^s b[\rho](r,Z_r)\dd r$
a Brownian motion under $\widehat Q$, and hence
\[
 \dd Z_s=b[\rho](s,Z_s)\dd s+\sqrt2\dd\widehat W_s.
\]
Apply Lemma~\ref{lem:frozenreference} with $k=1$, $r=0$, and the one point history $\gamma_0=z$. Thus, for every Borel set $A\subset C([0,t];\R^2)$,
\begin{equation}\label{eq:historyconditionalpathlaw}
 \widehat Q\bigl(Z|_{[0,t]}\in A\mid Z_0=z\bigr)
 =Q\bigl(Y|_{[0,t]}\in A\mid Y_0=z\bigr)\quad\text{for }\rho_0(z)\dd z\text{-a.e. }z.
\end{equation}
By~\eqref{eq:equ_Z0_distri.}, $Z_0$ under $\widehat Q$ and $Y_0$ under $Q$ both have distribution $\rho_0(z)\dd z$, which combined with \eqref{eq:historyconditionalpathlaw} therefore gives
\begin{align*}
 \widehat Q(Z|_{[0,t]}\in A)
 &=\int_{\R^2}\widehat Q\bigl(Z|_{[0,t]}\in A\mid Z_0=z\bigr)
       \rho_0(z)\dd z\\
 &=\int_{\R^2}Q\bigl(Y|_{[0,t]}\in A\mid Y_0=z\bigr)
       \rho_0(z)\dd z\\
 &=Q(Y|_{[0,t]}\in A),
\end{align*}
and 
\begin{equation}\label{eq:historypathlawequality}
 \Law_{\widehat Q}(Z|_{[0,t]})=\Law_Q(Y|_{[0,t]}).
\end{equation}
Consequently, for any nonnegative measurable function $F$ of the path on $[0,t]$,
\begin{equation}\label{eq:historychangeofmeasure}
 \E_Q F(Y)=\E_{\widehat Q}F(Z)=\E_R[L_tF(Z)].
\end{equation}
For unbounded $F$, apply the identity to $F\wedge n$ and use monotone convergence, and thus finiteness of the expectation need not be assumed beforehand.

\emph{Step 2. Transferring the exponential moment bound of the  Brownian occupation integrals 
to the reference law $Q$.}
Recall $A_t(a)$ from Lemma~\ref{lem:occupation}. Since $e^{s-t}\le1$ and
$|K(x)|\le(2\pi|x|)^{-1}$, 
\[
 \left|\int_0^t e^{s-t}K(a-Z_s)\dd s\right|
 \le\int_0^t e^{s-t}|K(a-Z_s)|\dd s
 \le\frac1{2\pi}A_t(a).
\]
Applying~\eqref{eq:historychangeofmeasure} to the nonnegative exponential path function and then using the Cauchy--Schwarz inequality, we obtain
\begin{align*}
 &\E_Q\exp\left\{\alpha_T\left|\int_0^t e^{s-t}K(a-Y_s)\dd s\right|^2\right\}\\
 &=\E_R\left[L_t\exp\left\{\alpha_T\left|\int_0^t e^{s-t}K(a-Z_s)\dd s\right|^2\right\}\right]\\
 &\le\E_R\left[L_t\exp\left\{\frac{\alpha_T}{4\pi^2}A_t(a)^2\right\}\right]\\
 &\le(\E_R L_t^2)^{1/2}
       \left(\E_R\exp\left\{\frac{\alpha_T}{2\pi^2}A_t(a)^2\right\}\right)^{1/2}.
\end{align*}
Recall $\alpha_T=\pi/(9T)$. For $0<t\le T$, set
$\theta=\alpha_T/(2\pi^2)$. Then
\[
 9\pi\theta t=\frac{t}{2T}\le\frac12<1.
\]
Applying Lemma~\ref{lem:occupation} and averaging
over the initial density $\rho_0$, we obtain
\[
 \E_R e^{\theta A_t(a)^2}
 =\int_{\R^2}\rho_0(z)\,
   \E_z e^{\theta A_t(a)^2}\dd z
 \le\frac1{1-9\pi\theta t}
  \le2.
\]
 Together with the fact that
 \begin{align}
 \E_R L_t^2
 &=\E_R\Bigg[\exp\left\{\frac2{\sqrt2}\int_0^t b[\rho](s,Z_s)\cdot\dd W_s- \int_0^t|b[\rho](s,Z_s)|^2\dd s \right\}\nonumber\\
 &\qquad~~~
       \exp\left\{\frac12\int_0^t|b[\rho](s,Z_s)|^2\dd s\right\}\Bigg]\nonumber\\
 &\le e^{B_T^2t/2},\label{eq:referencedensitysecond}
\end{align}
 this yields
\begin{align*}
 \E_Q\exp\left\{\alpha_T\left|\int_0^t e^{s-t}K(a-Y_s)\dd s\right|^2\right\}
 \le\sqrt2\,e^{B_T^2T/4}=\Lambda_T.
\end{align*}
 All constants are independent of $a$.
\end{proof}

In the following lemma, we convert a exponential moment of the squared norm into a bound for the moment-generating function of the centered force.

\begin{lemma}\label{lem:centeredsubgaussian}
Let $d\ge1$. If $U\in\R^d$ satisfies $\E e^{\alpha|U|^2}\le\Lambda$ with $\alpha>0$, $\Lambda\ge1$, then
\begin{equation}\label{eq:centeredmgf}
 \E e^{\xi\cdot(U-\E U)}\le e^{(4\Lambda/\alpha)|\xi|^2},
 \qquad \xi\in\R^d,\qquad |\E U|^2\le\frac{\log\Lambda}{\alpha}.
\end{equation}
\end{lemma}
\begin{proof}
Let $\mu:=\Law(U)$. The weighted Pinsker inequality of \cite[Theorem 2.1(ii)]{2005-AFSTM6-BolleyVillani}, in the vector form of~\cite[Section~6]{2023-PMP-Lacker}, gives that for every probability measure $\nu$ with $H(\nu\mid\mu)<\infty$,
\begin{equation}\label{eq:centeredweightedpinsker}
 \left|\int u\,\nu(\dd u)-\E U\right|^2
 \le\frac{2}{\alpha}
 \left(1+\log\int e^{\alpha|u|^2}\mu(\dd u)\right)H(\nu\mid\mu)
 \le\frac{2(1+\log\Lambda)}{\alpha}H(\nu\mid\mu).
\end{equation}
By the Gibbs variational principle and
\eqref{eq:centeredweightedpinsker}, we obtain
\begin{align*}
 \log\E e^{\xi\cdot(U-\E U)}
 &=\sup_{\nu:\,H(\nu\mid\mu)<\infty}
 \left\{\xi\cdot\left(\int u\,\nu(\dd u)-\E U\right)-H(\nu\mid\mu)\right\}\\
 &\le\sup_{h\ge0}
 \left\{|\xi|\sqrt{\frac{2(1+\log\Lambda)}{\alpha}}\sqrt h-h\right\}\\
 &=\frac{1+\log\Lambda}{2\alpha}|\xi|^2
 \le\frac{4\Lambda}{\alpha}|\xi|^2.
\end{align*}
Finally, Jensen's inequality gives
\[
 e^{\alpha|\E U|^2}\le e^{\alpha\E|U|^2}
 \le\E e^{\alpha|U|^2}\le\Lambda.
\]
Taking logarithms proves the mean bound in~\eqref{eq:centeredmgf}.
\end{proof}

Independence and the near/far estimate used in~\eqref{eq:convolutionbound} give
\begin{equation}\label{eq:referencehistoryabsoluteintegrability}
 \E_{Q^{\otimes N}}\int_0^T\!\int_0^t
 e^{s-t}|K(Y_t^i-Y_s^j)|\dd s\dd t
 \le
 \left(\sup_{s\le T}\|\rho_s\|_\infty+\frac1{2\pi}\right)
 \frac{T^2}{2}<\infty,\qquad i\ne j.
\end{equation}
Thus the historical interaction
\[
 \int_0^t e^{s-t}K(Y_t^i-Y_s^j)\dd s,\qquad i\ne j,
\]
is absolutely convergent for $\dd t\otimes Q^{\otimes N}$-almost every $(t,\boldsymbol\omega)$. We choose a progressively measurable version of this process by using \eqref{eq:referencehistoryabsoluteintegrability} and taking the limit of the regularized history integrals with $K_{\varepsilon}(z):=-\frac{z}{2 \pi\left(|z|^2+\varepsilon^2\right)}$ on the set of absolute convergence and setting it to zero elsewhere.
Define
\begin{equation}\label{eq:uncutdriftdifference}
 D_i(t,\boldsymbol\omega):=\frac\chi N\sum_{j\ne i}\int_0^t e^{s-t}K(\omega_t^i-\omega_s^j)\dd s
                     -b[\rho](t,\omega_t^i).
\end{equation}
The next proposition bounds the exponential moment of $\sum_i|D_i(t,\mathbf Y)|^2$ uniformly in $N$.

\begin{proposition}\label{prop:totalfluctuation}
Let $\lambda_T$ be as in~\eqref{eq:uncutconstants}.
For $N\ge2$ and $0\le t\le T$,
\begin{equation}\label{eq:totalfluctuationexp}
 \E_{Q^{\otimes N}}\exp\left\{\lambda_T\sum_i|D_i(t,\mathbf Y)|^2\right\}
 \le2e^{1/32}.
\end{equation}
\end{proposition}
\begin{proof}
Recall the drift difference in~\eqref{eq:uncutdriftdifference}.
Fix $i$ and $0\le t\le T$.
Under $Q^{\otimes N}$, the paths $(Y^j)_{j\ne i}$ are mutually independent, each has law $Q$, and they are independent of $Y^i$. The spatially uniform estimate in Lemma~\ref{lem:historysubgaussian} therefore applies with $a=Y_t^i$ and gives the conditional exponential moment bound below, 
\[
 \E_{Q^{\otimes N}}\!\left[
 \left.\exp\left\{\alpha_T\left|\int_0^t e^{s-t}K(Y_t^i-Y_s^j)\dd s\right|^2\right\}
 \,\right|Y^i\right]\le\Lambda_T,\qquad j\ne i.
\]
Since
\[
 \sup_x\int_0^t e^{s-t}\int_{\R^2}|K(x-y)|\rho_s(y)\dd y\dd s
 \le(1-e^{-t})\left(\sup_{s\le T}\|\rho_s\|_\infty+\frac1{2\pi}\right)<\infty,
\]
Fubini's theorem gives
\begin{align}\label{eq:conditionalmean}
 &\E_{Q^{\otimes N}}\!\left[\left.\int_0^t e^{s-t}K(Y_t^i-Y_s^j)\dd s\,\right|Y^i\right]\notag\\
 &=\int_0^t e^{s-t}\int_{\R^2}K(Y_t^i-y)\rho_s(y)\dd y\dd s\notag \\
 &=\frac1\chi b[\rho](t,Y_t^i).
\end{align}
Denote the centered sum by
\[
 S_i:=\frac\chi{\sqrt N}\sum_{j\ne i}
       \left(\int_0^t e^{s-t}K(Y_t^i-Y_s^j)\dd s-\frac1\chi b[\rho](t,Y_t^i)\right).
\]
Applying Lemma~\ref{lem:centeredsubgaussian} to each of their conditional distributions, with conditional means given by~\eqref{eq:conditionalmean}, yields
\begin{align*}
 \E_{Q^{\otimes N}}[e^{\xi\cdot S_i}\mid Y^i]
 &=\prod_{j\ne i}\E_{Q^{\otimes N}}
 \!\left[
 \left.\exp\left\{\frac\chi{\sqrt N}\xi\cdot\left(
 \int_0^t e^{s-t}K(Y_t^i-Y_s^j)\dd s-\frac{b[\rho](t,Y_t^i)}\chi
 \right)\right\}\,\right|Y^i\right]\\
 &\le\exp\left\{\frac{4\Lambda_T\chi^2}{\alpha_T}
                \frac{N-1}{N}|\xi|^2\right\}
 \le\exp\left\{\frac{4\Lambda_T\chi^2}{\alpha_T}|\xi|^2\right\}.
\end{align*}
The mean bound in Lemma \ref{lem:centeredsubgaussian} gives
\begin{equation}\label{eq:conditionaldriftmeanbound}
 |b[\rho](t,Y_t^i)|^2\le\frac{\chi^2\log\Lambda_T}{\alpha_T}.
\end{equation}

Since for $\eta>0$ and $v\in\R^2$,
\begin{equation}\label{eq:gaussian_integral_form}
e^{\eta|v|^2}
 =\frac1{2\pi}\int_{\R^2}
 e^{\sqrt{2\eta}\,g\cdot v-|g|^2/2}\dd g,	
\end{equation}
applying the preceding conditional exponential moment bound with $\xi=\sqrt{2\eta}\,g$ gives
\begin{align*}
 \E_{Q^{\otimes N}}[e^{\eta|S_i|^2}\mid Y^i]
 &=\frac1{2\pi}\int_{\R^2}e^{-|g|^2/2}
 \E_{Q^{\otimes N}}\left[e^{\sqrt{2\eta}\,g\cdot S_i}\mid Y^i\right]\dd g\\
 &\le\frac1{2\pi}\int_{\R^2}e^{-|g|^2/2}
 \exp\left\{\frac{4\Lambda_T\chi^2}{\alpha_T}
 |\sqrt{2\eta}\,g|^2\right\}\dd g\\
 &=\frac1{2\pi}\int_{\R^2}
 \exp\left\{-\frac12\left(1-\frac{16\Lambda_T\chi^2\eta}{\alpha_T}\right)|g|^2\right\}\dd g\\
 &=\left(1-\frac{16\Lambda_T\chi^2\eta}{\alpha_T}\right)^{-1},
 \qquad \frac{16\Lambda_T\chi^2\eta}{\alpha_T}<1.
\end{align*}
Expanding~\eqref{eq:uncutdriftdifference}, with exactly $N-1$ summands, gives
\begin{equation}\label{eq:conditionalcentering}
 \sqrt N D_i(t,\mathbf Y)=S_i-\frac1{\sqrt N}b[\rho](t,Y_t^i).
\end{equation}
By~\eqref{eq:conditionalcentering} and $|u-v|^2\le2|u|^2+2|v|^2$,
\[
 N|D_i(t,\mathbf Y)|^2
 =\left|S_i-\frac{b[\rho](t,Y_t^i)}{\sqrt N}\right|^2
 \le2|S_i|^2+\frac2N|b[\rho](t,Y_t^i)|^2.
\]
The definition in~\eqref{eq:uncutconstants} gives
\[
 \lambda_T=\frac{\alpha_T}{64\Lambda_T\chi^2},\qquad
 \frac{16\Lambda_T\chi^2(2\lambda_T)}{\alpha_T}
 =\frac12<1.
\]
Thus the preceding conditional estimate for $S_i$ applies with $\eta=2\lambda_T$. Together with \eqref{eq:conditionaldriftmeanbound}, we obtain
\begin{align*}
 &\E_{Q^{\otimes N}}[e^{\lambda_TN|D_i(t,\mathbf Y)|^2}\mid Y^i]\\
 &\quad\le
 e^{2\lambda_T|b[\rho](t,Y_t^i)|^2/N}
 \E_{Q^{\otimes N}}[e^{2\lambda_T|S_i|^2}\mid Y^i]\\
 &\quad\le\frac{\exp\{2\lambda_T\chi^2\log\Lambda_T/(N\alpha_T)\}}
 {1-32\Lambda_T\chi^2\lambda_T/\alpha_T}\\
 &\quad=2\exp\left\{\frac{\log\Lambda_T}{32N\Lambda_T}\right\}
 \le2\exp\left\{\frac{\log\Lambda_T}{32\Lambda_T}\right\}
 \le2e^{1/32}.
\end{align*}
Convexity of the exponential gives pathwise
\[
 e^{\lambda_T\sum_i|D_i(t,\mathbf Y)|^2}
 =\exp\left\{\frac1N\sum_i\lambda_TN|D_i(t,\mathbf Y)|^2\right\}
 \le\frac1N\sum_i e^{\lambda_TN|D_i(t,\mathbf Y)|^2}.
\]
Take expectations under $Q^{\otimes N}$ and apply the tower property conditional on $Y^i$ to obtain~\eqref{eq:totalfluctuationexp}.
\end{proof}

\section{Weak construction and the global entropy bound}\label{sec:uncutentropy}
We construct the interacting particle path law $P_N$ starting from the product reference law $Q^{\otimes N}$. The following lemma proves that the stopping times tend to infinity almost surely and that the stopped stochastic exponentials define probability measures.

\begin{lemma}\label{lem:localizedconstruction}
Under the assumptions of Theorem~\ref{thm:uncutquantitative}, let $Y^1,\ldots,Y^N$ be independent nonlinear reference processes under $Q^{\otimes N}$, driven by independent Brownian motions $W^1,\ldots,W^N$. Recall $D_i$ from~\eqref{eq:uncutdriftdifference}. For $m\ge1$, define
\begin{equation}\label{eq:energystopping}
 \tau_m(\boldsymbol\omega):=\inf\left\{t\ge0:
          \int_0^t\sum_{i=1}^N|D_i(s,\boldsymbol\omega)|^2\dd s\ge m\right\},
 \qquad \inf\varnothing=\infty,
\end{equation}
and the stopped stochastic exponential
\begin{equation}\label{eq:stoppeddensity}
 \mathcal Z_t^{(m)}:=
 \exp\left\{\frac1{\sqrt2}\sum_i\int_0^{t\wedge\tau_m(\mathbf Y)}D_i(s,\mathbf Y)\cdot\dd W_s^i
 -\frac14\int_0^{t\wedge\tau_m(\mathbf Y)}\sum_i|D_i(s,\mathbf Y)|^2\dd s\right\}.
\end{equation}
Then for every finite $T$,
\begin{equation}\label{eq:referenceenergyfinite}
 \E_{Q^{\otimes N}}\int_0^T\sum_{i=1}^N|D_i(s,\mathbf Y)|^2\dd s<\infty,
 \qquad \tau_m(\mathbf Y)\uparrow\infty\quad Q^{\otimes N}\text{-a.s.}
\end{equation}
The process $(\mathcal Z_t^{(m)})_{t\ge0}$ is a mean-one true martingale under $Q^{\otimes N}$ with respect to $(\mathcal F_t)_{t\ge0}$ and defines the stopped interacting law by
\[
 \dd P_{N,m}|_{[0,T]}:=\mathcal Z_T^{(m)}\dd Q^{\otimes N}|_{[0,T]},
 \qquad P_{N,m}\circ e_0^{-1}=\rho_0^{\otimes N}.
\]
\end{lemma}
\begin{proof}

We apply Jensen's inequality to obtain
\[
 \exp\left\{\lambda_T\E_{Q^{\otimes N}}\sum_i|D_i(s,\mathbf Y)|^2\right\}
 \le\E_{Q^{\otimes N}}\exp\left\{\lambda_T\sum_i|D_i(s,\mathbf Y)|^2\right\}.
\]
Taking logarithms and using~\eqref{eq:totalfluctuationexp} give
\[
 \lambda_T\E_{Q^{\otimes N}}\sum_i|D_i(s,\mathbf Y)|^2
 \le\log\E_{Q^{\otimes N}}e^{\lambda_T\sum_i|D_i(s,\mathbf Y)|^2}
 \le\log2+1/32.
\]
Integrating and applying Tonelli's theorem gives
\[
 \E_{Q^{\otimes N}}\int_0^T\sum_i|D_i(s,\mathbf Y)|^2\dd s
 \le\frac{T}{\lambda_T}(\log2+1/32)<\infty.
\]
Thus
\[
 \Omega_*:=\bigcap_{n=1}^{\infty}
 \left\{\int_0^n\sum_{i=1}^N|D_i(s,\mathbf Y)|^2\dd s<\infty\right\}
\]
satisfies $Q^{\otimes N}(\Omega_*)=1$. 
Fix $\omega\in\Omega_*$ and a positive integer $n$. For every sufficiently large integer $m$,
\[
 m>\int_0^n\sum_{i=1}^N|D_i(s,\mathbf Y(\omega))|^2\dd s,
\]
and hence, for all $t\le n$,
\[
 \int_0^t\sum_{i=1}^N|D_i(s,\mathbf Y(\omega))|^2\dd s
 \le\int_0^n\sum_{i=1}^N|D_i(s,\mathbf Y(\omega))|^2\dd s<m,
\]
which shows that $\tau_m(\mathbf Y(\omega))>n$. As $n$ was arbitrary, we obtain as $m \rightarrow \infty$,
\[
 \tau_m(\mathbf Y)\uparrow\infty\qquad Q^{\otimes N}\text{-almost surely}.
\]

We now verify the martingale property of~\eqref{eq:stoppeddensity}. Denote the stochastic integral in the exponent of  \eqref{eq:stoppeddensity} by
\[
 M_t^{(m)}:=\frac1{\sqrt2}\sum_{i=1}^N
 \int_0^{t\wedge\tau_m(\mathbf Y)}D_i(s,\mathbf Y)\cdot\dd W_s^i.
\]
For each finite time $T$,
\[
 \E_{Q^{\otimes N}}\exp\left\{\frac12\langle M^{(m)}\rangle_T\right\}
 \le e^{m/4}<\infty.
\]
Novikov's condition therefore holds, and the stochastic exponential $\mathcal Z_t^{(m)}$ of \eqref{eq:stoppeddensity}
 is a true martingale under $Q^{\otimes N}$ with respect to $(\mathcal F_t)_{t\ge0}$, with expectation $1$ at every time, so it defines a probability change of measure.
Set $\dd P_{N,m}|_{[0,T]}:=\mathcal Z_T^{(m)}\dd Q^{\otimes N}|_{[0,T]}$.  As in the argument for~\eqref{eq:martingale_preserve_initial_distribution}, the identity $\E_{Q^{\otimes N}}[\mathcal Z_T^{(m)}\mid\mathcal F_0]=1$ preserves the initial law $\rho_0^{\otimes N}$.

\end{proof}

\begin{remark}
Under $Q^{\otimes N}$, each coordinate process $Y^i$ of the reference system $\mathbf Y$ satisfies the reference equation~\eqref{eq:mckean_vlasov_IKS}, which we write as
\begin{equation}\label{eq:stoppedreferenceSDE}
 \dd Y_t^i=b[\rho](t,Y_t^i)\dd t+\sqrt2\dd W_t^i,
 \qquad i=1,\ldots,N.
\end{equation}
 Under $P_{N,m}$, Girsanov's theorem implies that $\mathbf W^m:=(W^{1,m},\ldots,W^{N,m})$, defined by
\begin{equation}\label{eq:stoppedbrownianchange}
 W_t^{i,m}:=W_t^i-\frac1{\sqrt2}
 \int_0^{t\wedge\tau_m(\mathbf Y)}D_i(s,\mathbf Y)\dd s,
 \qquad 0\le t\le T,
\end{equation}
is a standard $2N$-dimensional Brownian motion with respect to $(\mathcal F_t)_{0\le t\le T}$.
Denote the process \eqref{eq:stoppedreferenceSDE} under $P_{N,m}$ by
$\mathbf X^{(m)}:=(X^{1,m},\ldots,X^{N,m})$.
 Substituting~\eqref{eq:stoppedbrownianchange} into~\eqref{eq:stoppedreferenceSDE} and using~\eqref{eq:uncutdriftdifference} therefore gives
\begin{equation}\label{eq:stoppedparticleSDE}
\begin{aligned}
 \dd X_t^{i,m}
 &=\bigl(b[\rho](t,X_t^{i,m})
 +\mathbf1_{\{t<\tau_m(\mathbf X^{(m)})\}}
 D_i(t,\mathbf X^{(m)})\bigr)\dd t+\sqrt2\dd W_t^{i,m}\\
 &=\Biggl[\mathbf1_{\{t<\tau_m(\mathbf X^{(m)})\}}
 \frac\chi N\sum_{j\ne i}\int_0^t e^{s-t}
 K(X_t^{i,m}-X_s^{j,m})\dd s\\
 &\qquad\quad+\mathbf1_{\{t\ge\tau_m(\mathbf X^{(m)})\}}
 b[\rho](t,X_t^{i,m})\Biggr]\dd t+\sqrt2\dd W_t^{i,m}.
\end{aligned}
\end{equation}
The superscript $(m)$ here records the stopping level in the drift. The process continues to evolve after $\tau_m(\mathbf X^{(m)})$, with drift $b[\rho]$, and is not the stopped trajectory $\mathbf X_{t\wedge\tau_m}$ of the final particle system.
We use $\mathbf Y$ under $Q^{\otimes N}$, $\mathbf X^{(m)}$ under $P_{N,m}$, and $\mathbf X$ under the unstopped law $P_N$. These symbols distinguish the laws of the canonical coordinate process. 
\end{remark}

To remove the stopping time in Lemma~\ref{lem:globaldensity}, we need an entropy bound independent of the stopping level, which is provided by the following lemma.

\begin{lemma}\label{lem:stoppedentropycontrol}
For the stopped laws of Lemma~\ref{lem:localizedconstruction}, define the stopped relative entropy by
\[
 \mathscr H^{\tau_m}(t):=H(P_{N,m}|_{[0,t]}\mid Q^{\otimes N}|_{[0,t]}).
\]
Let $C_T$ and $\lambda_T$ be as in~\eqref{eq:uncutconstants}.
Then $\sup_m\sup_{t\le T}\mathscr H^{\tau_m}(t)\le C_T$ for each finite $T$, and
\begin{equation}\label{eq:stoppedentropyidentity}
 \begin{split}
 \mathscr H^{\tau_m}(t)&=\frac14\E_{P_{N,m}}\int_0^{t\wedge\tau_m(\mathbf X^{(m)})}\sum_i|D_i(s,\mathbf X^{(m)})|^2\dd s,\\
 \frac{\dd}{\dd t}\mathscr H^{\tau_m}(t)&=\frac14\E_{P_{N,m}}
       \left[\mathbf1_{\{t<\tau_m(\mathbf X^{(m)})\}}\sum_i|D_i(t,\mathbf X^{(m)})|^2\right]
       \quad\text{for almost every }t.
 \end{split}
\end{equation}
Additionally,
\begin{equation}\label{eq:uncutclosedentropy}
 \frac{\dd}{\dd t}\mathscr H^{\tau_m}(t)\le\frac{\mathscr H^{\tau_m}(t)+\log2+1/32}{4\lambda_T},\qquad \mathscr H^{\tau_m}(0)=0.
\end{equation}
\end{lemma}
\begin{proof}
Substituting $\dd W_s^i=\dd W_s^{i,m}+2^{-1/2}\mathbf1_{\{s<\tau_m(\mathbf X^{(m)})\}}D_i(s,\mathbf X^{(m)})\dd s$ into the logarithm of~\eqref{eq:stoppeddensity} gives that
\[
 \log\mathcal Z_t^{(m)}
 =\frac1{\sqrt2}\sum_i\int_0^{t\wedge\tau_m(\mathbf X^{(m)})}D_i(s,\mathbf X^{(m)})\cdot\dd W_s^{i,m}
 +\frac14\int_0^{t\wedge\tau_m(\mathbf X^{(m)})}\sum_i|D_i(s,\mathbf X^{(m)})|^2\dd s.
\]
The stochastic integral $\frac1{\sqrt2}\sum_i\int_0^{t\wedge\tau_m(\mathbf X^{(m)})}D_i(s,\mathbf X^{(m)})\cdot\dd W_s^{i,m} $ is square integrable under $P_{N,m}$ with second moment at most $m/2$, hence has zero mean.
The definition of entropy and Tonelli's theorem give \eqref{eq:stoppedentropyidentity}.

To close the estimate for the relative entropy of the stopped particle law, we first establish the following entropy inequality \eqref{eq:entropyvariational}, which will be used repeatedly throughout the remainder of the paper.
For probability laws $P\ll S$ with finite $H(P\mid S)$ and bounded measurable ${\mathbf F}$, set
$\dd S_{\mathbf F}:=e^{\mathbf F}\dd S/\E_S e^{\mathbf F}$. Nonnegativity of entropy implies
\[
 0\le H(P\mid S_{\mathbf F})=H(P\mid S)-\E_P {\mathbf F}+\log\E_S e^{\mathbf F}.
\]
For nonnegative unbounded ${\mathbf F}$, truncate by ${\mathbf F}\wedge n$ and use monotone convergence. Thus
\begin{equation}\label{eq:entropyvariational}
 \E_P {\mathbf F}\le H(P\mid S)+\log\E_S e^{\mathbf F}.
\end{equation}
The same inequality holds for real valued measurable ${\mathbf F}$ with $\E_P|{\mathbf F}|<\infty$ and $\E_S e^{\mathbf F}<\infty$. This follows from the bounded case by clipping ${\mathbf F}$ to $[-n,n]$ and applying dominated convergence under both laws.

On paths restricted to $[0,t]$, take $P=P_{N,m}$, $S=Q^{\otimes N}$ and
${\mathbf F}=\lambda_T\sum_i|D_i(t,\boldsymbol\omega)|^2$. 
Equations~\eqref{eq:stoppedentropyidentity}, \eqref{eq:entropyvariational}, and~\eqref{eq:totalfluctuationexp} imply
\[
 4\lambda_T \frac{\dd}{\dd t}\mathscr H^{\tau_m}(t)
 \le\lambda_T\E_{P_{N,m}}\sum_i|D_i(t,\mathbf X^{(m)})|^2
 \le \mathscr H^{\tau_m}(t)+\log2+1/32,
\]
which gives~\eqref{eq:uncutclosedentropy}.

Multiply \eqref{eq:uncutclosedentropy} by $e^{-t/(4\lambda_T)}$ and integrate from $0$ to $t$ to obtain
\[
 \mathscr H^{\tau_m}(t)\le(\log2+1/32)(e^{t/(4\lambda_T)}-1)\le C_T,
 \qquad 0\le t\le T,
\]
uniformly in $m,N$.
\end{proof}

The uniform entropy bound of Lemma~\ref{lem:stoppedentropycontrol} now yields uniform integrability of the densities, which turns the stopped constructions into a global weak solution of~\eqref{eq:particle_system_IKS}.
\begin{lemma}\label{lem:globaldensity}
Under $Q^{\otimes N}$, define
\begin{equation}\label{eq:unstoppeddensity}
 \mathcal Z_t:=\exp\left\{
 \frac1{\sqrt2}\sum_{i=1}^N\int_0^t
 D_i(s,\mathbf Y)\cdot\dd W_s^i
 -\frac14\int_0^t\sum_{i=1}^N|D_i(s,\mathbf Y)|^2\dd s
 \right\},\qquad t\ge0.
\end{equation}
On each finite interval, the stopped densities $\{\mathcal Z^{(m)}\}_m$ are uniformly integrable and converge to the strictly positive mean-one martingale density $\mathcal Z$. Then we can define an exchangeable global continuous path law $P_N$, which solves~\eqref{eq:particle_system_IKS} as in Definition \ref{def:particlesolution}, and satisfies~\eqref{eq:uncutentropybound}.
In particular,
\[
 \lim_{m\to\infty}\E_{Q^{\otimes N}}
 |\mathcal Z_T^{(m)}-\mathcal Z_T|=0,\qquad
 0<\mathcal Z_T<\infty\quad Q^{\otimes N}\text{-a.s.},\qquad
 \E_{Q^{\otimes N}}\mathcal Z_T=1,
\]
\[
 \dd P_N|_{[0,T]}=\mathcal Z_T\dd Q^{\otimes N}|_{[0,T]},
 \qquad H(P_N|_{[0,T]}\mid Q^{\otimes N}|_{[0,T]})\le C_T.
\]
Here $C_T$ is defined in~\eqref{eq:uncutconstants}.
\end{lemma}
\begin{proof}
Fix $T$ and $N$. Since $\mathcal Z_T^{(m)}$ is the density of $P_{N,m}$ relative to the reference law $Q^{\otimes N}$, the entropy bound from Lemma \ref{lem:stoppedentropycontrol} gives
\begin{equation}\label{eq:lem4.4_1}
 \E_{Q^{\otimes N}}[\mathcal Z_T^{(m)}\log\mathcal Z_T^{(m)}]
 =\mathscr H^{\tau_m}(T)\le C_T.	
\end{equation}
For $u>1$, on $\{\mathcal Z_T^{(m)}>u\}$ we have $\log\mathcal Z_T^{(m)}\ge\log u>0$, and hence
\begin{equation}\label{eq:lem4.4_2}
	\begin{aligned}
 &\E_{Q^{\otimes N}}[\mathcal Z_T^{(m)}\mathbf1_{\{\mathcal Z_T^{(m)}>u\}}]\\
 &\quad\le\frac1{\log u}\E_{Q^{\otimes N}}
 [\mathcal Z_T^{(m)}\log\mathcal Z_T^{(m)}\mathbf1_{\{\mathcal Z_T^{(m)}>u\}}].
\end{aligned}
\end{equation}
Therefore, since $x\log x \geq -1/e$, \eqref{eq:lem4.4_1} yields
\begin{equation}\label{eq:lem4.4_3}
	\begin{aligned}
 &\E_{Q^{\otimes N}}
 [\mathcal Z_T^{(m)}\log\mathcal Z_T^{(m)}\mathbf1_{\{\mathcal Z_T^{(m)}>u\}}]\\
 &=\mathscr H^{\tau_m}(T)-\E_{Q^{\otimes N}}
 [\mathcal Z_T^{(m)}\log\mathcal Z_T^{(m)}\mathbf1_{\{\mathcal Z_T^{(m)}\le u\}}]\\
 &\le C_T+\frac1e.
\end{aligned}
\end{equation}
Combining the two estimates \eqref{eq:lem4.4_2} and \eqref{eq:lem4.4_3} yields
\[
 \lim_{u\to\infty}\sup_m
 \E_{Q^{\otimes N}}[\mathcal Z_T^{(m)}\mathbf1_{\{\mathcal Z_T^{(m)}>u\}}]=0,
\]
which is precisely uniform integrability of the nonnegative density family $\{\mathcal Z_T^{(m)}\}_m$.
By the finite energy estimate~\eqref{eq:referenceenergyfinite}, the stochastic exponential~\eqref{eq:unstoppeddensity} is well defined and is a strictly positive continuous local martingale under $Q^{\otimes N}$ with respect to $(\mathcal F_t)_{t\ge0}$.
Almost surely, for sufficiently large $m$, $\tau_m(\mathbf Y)>T$ and hence $\mathcal Z_T^{(m)}=\mathcal Z_T$.
Convergence therefore holds almost surely. Combining almost sure convergence with the uniform integrability already proved, Vitali's convergence theorem yields
\[
 \E_{Q^{\otimes N}}|\mathcal Z_T^{(m)}-\mathcal Z_T|\longrightarrow0,
 \qquad
 \E_{Q^{\otimes N}}\mathcal Z_T
 =\lim_m\E_{Q^{\otimes N}}\mathcal Z_T^{(m)}=1.
\]
Next fix $0\le s\le t$. Applying the preceding argument gives $\mathcal Z_s^{(m)}\to\mathcal Z_s$ and $\mathcal Z_t^{(m)}\to\mathcal Z_t$ in $L^1(Q^{\otimes N})$. Thus, 
\begin{align*}
 &\E_{Q^{\otimes N}}\left|
 \E_{Q^{\otimes N}}[\mathcal Z_t^{(m)}\mid\mathcal F_s]
 -\E_{Q^{\otimes N}}[\mathcal Z_t\mid\mathcal F_s]\right|\\
 &=\E_{Q^{\otimes N}}\left|
 \E_{Q^{\otimes N}}[\mathcal Z_t^{(m)}-\mathcal Z_t\mid\mathcal F_s]\right|\\
 &\le\E_{Q^{\otimes N}}|\mathcal Z_t^{(m)}-\mathcal Z_t|\longrightarrow0.
\end{align*}
On the other hand, each process $(\mathcal Z_t^{(m)})_{t\ge0}$ is a true martingale under $Q^{\otimes N}$ with respect to $(\mathcal F_t)_{t\ge0}$, so
\[
 \E_{Q^{\otimes N}}[\mathcal Z_t^{(m)}\mid\mathcal F_s]
 =\mathcal Z_s^{(m)}\longrightarrow\mathcal Z_s
 \quad\text{in }L^1(Q^{\otimes N}).
\]
Uniqueness of the $L^1$ limit gives
\[
 \E_{Q^{\otimes N}}[\mathcal Z_t\mid\mathcal F_s]
 =\lim_{m\to\infty}
 \E_{Q^{\otimes N}}[\mathcal Z_t^{(m)}\mid\mathcal F_s]
 =\mathcal Z_s
 \quad Q^{\otimes N}\text{-almost surely}.
\]
Thus $(\mathcal Z_t)_{t\ge0}$ is a mean-one true martingale under $Q^{\otimes N}$ with respect to $(\mathcal F_t)_{t\ge0}$.

 Write
\[
 \dd P_{N,T}:=\mathcal Z_T\dd Q^{\otimes N}|_{[0,T]}.
\]
Since $\mathcal Z_T\ge0$ and $\E_{Q^{\otimes N}}\mathcal Z_T=1$, this defines a probability measure
on $C([0,T];(\R^2)^N)$. 
Fix $0<S<T$ and let
\[
 \pi_{T,S}\colon C([0,T];(\R^2)^N)\longrightarrow C([0,S];(\R^2)^N),
 \qquad \pi_{T,S}(\boldsymbol\omega):=\boldsymbol\omega|_{[0,S]},
\]
be the continuous restriction map. For any $A\in\mathcal B(C([0,S];(\R^2)^N))$,
the random variable $\mathbf1_{\{\mathbf Y|_{[0,S]}\in A\}}$ is $\mathcal F_S$-measurable.
The martingale property of $(\mathcal Z_t)_{t\ge0}$ under $Q^{\otimes N}$ therefore gives
\begin{equation}\label{eq:appconsistency}
\begin{aligned}
 P_{N,T}(\pi_{T,S}^{-1}(A))
 &=\E_{Q^{\otimes N}}[\mathcal Z_T\mathbf1_{\{\mathbf Y|_{[0,S]}\in A\}}]\\
 &=\E_{Q^{\otimes N}}\!\left[
 \mathbf1_{\{\mathbf Y|_{[0,S]}\in A\}}\E_{Q^{\otimes N}}[\mathcal Z_T\mid\mathcal F_S]\right]\\
 &=\E_{Q^{\otimes N}}[\mathcal Z_S\mathbf1_{\{\mathbf Y|_{[0,S]}\in A\}}]
 =P_{N,S}(A).
\end{aligned}
\end{equation}
Thus $P_{N,T}\circ\pi_{T,S}^{-1}=P_{N,S}$. Apply the countable product extension theorem to the consistent laws of the restrictions to $[0,1],\ldots,[0,n]$, obtained from $P_{N,n}$. Each pair of successive paths agrees on the shorter interval almost surely. A countable intersection therefore gives compatible paths, which concatenate into a continuous path on $[0,\infty)$. Its law satisfies
\[
 \dd P_N|_{[0,T]}=\mathcal Z_T\dd Q^{\otimes N}|_{[0,T]}.
\]
The true martingale property and $\mathcal Z_0=1$ give $\E_{Q^{\otimes N}}[\mathcal Z_T\mid\mathcal F_0]=1$. The same argument as for~\eqref{eq:martingale_preserve_initial_distribution}, with the coordinate process under $P_N$ denoted by $\mathbf X$, yields
\begin{equation}\label{eq:particleinitiallaw}
 \Law_{P_N}(\mathbf X_0)
 =\Law_{Q^{\otimes N}}(\mathbf Y_0)
 =\rho_0^{\otimes N}.
\end{equation}
Thus the initial positions remain independent after the change of measure.

Fix any finite time $T$. Under the reference law $Q^{\otimes N}$, the coordinate process satisfies
\begin{equation}\label{eq:refer}
 \dd Y_t^i=b[\rho](t,Y_t^i)\dd t+\sqrt2\dd W_t^i.
\end{equation}
Since $(\mathcal Z_t)_{0\le t\le T}$ is a true martingale under $Q^{\otimes N}$ with respect to $(\mathcal F_t)_{0\le t\le T}$, Girsanov's theorem implies that $\widetilde {\mathbf  W}:=(\widetilde W_t^1, ..., \widetilde W_t^N)$ with
\begin{equation}\label{eq:unstoppedbrownianchange}
 \widetilde W_t^i
 :=W_t^i-\frac1{\sqrt2}\int_0^tD_i(s,\mathbf Y)\dd s,
 \qquad 0\le t\le T,
\end{equation}
forms a $2N$-dimensional standard Brownian motion under $P_N$.
Replacing $\dd W_t^i$ in \eqref{eq:refer} by $\dd\widetilde W_t^i+D_i(t,\mathbf Y)\dd t/\sqrt2$ gives
\begin{align*}
 \dd Y_t^i
 &=b[\rho](t,Y_t^i)\dd t
   +\sqrt2\left(\dd\widetilde W_t^i
       +\frac1{\sqrt2}D_i(t,\mathbf Y)\dd t\right)\\
 &=\bigl(b[\rho](t,Y_t^i)+D_i(t,\mathbf Y)\bigr)\dd t
   +\sqrt2\dd\widetilde W_t^i.
\end{align*}
Now denote the same coordinate process under $P_N$ by $\mathbf X$. By~\eqref{eq:uncutdriftdifference},
\begin{equation}\label{eq:fullparticledrift}
 b[\rho](t,X_t^i)+D_i(t,\mathbf X)
 =\frac\chi N\sum_{j\ne i}\int_0^t e^{s-t}K(X_t^i-X_s^j)\dd s.
\end{equation}
Consequently, under $P_N$,
\begin{equation}\label{eq:particle_IKS_2}
	\dd X_t^i
 =\frac\chi N\sum_{j\ne i}\left(\int_0^t e^{s-t}K(X_t^i-X_s^j)\dd s\right)\dd t
 +\sqrt2\dd\widetilde W_t^i.
\end{equation}
Since $T$ is arbitrary, the equation holds on every finite time interval.
For $i\ne j$, independence and the reference marginal densities give
\[
 \E_{Q^{\otimes N}}\int_0^T\mathbf1_{\{Y_t^i=Y_t^j\}}\dd t
 =\int_0^T\int_{\R^2}\int_{\R^2}\mathbf1_{\{x=y\}}\rho_t(x)\rho_t(y)\dd x\dd y\dd t=0.
\]
The collision time set therefore also has zero measure under $P_N$, so the indicator in~\eqref{eq:particle_system_IKS} does not change the integral equation.

Since the martingale density $\mathcal Z_T$ is strictly positive, the restrictions of $P_N$ and $Q^{\otimes N}$ to $[0,T]$ are equivalent, which together with Lemma \ref{lem:localizedconstruction} implies that
\[
 \int_0^T|D_i(s,\mathbf X)|\dd s
 \le\sqrt T\left(\int_0^T|D_i(s,\mathbf X)|^2\dd s\right)^{1/2}<\infty
 \qquad P_N\text{-almost surely}.
\]
By~\eqref{eq:fullparticledrift} and the drift bound~\eqref{eq:referencedriftbound}, the full particle drift is time integrable, since
\begin{equation}\label{eq:fullparticledriftintegrability}
 \int_0^T\left|\frac\chi N\sum_{j\ne i}
 \int_0^t e^{s-t}K(X_t^i-X_s^j)\dd s\right|\dd t
 \le B_TT+\int_0^T|D_i(t,\mathbf X)|\dd t<\infty
 \qquad P_N\text{-a.s.},
\end{equation}
which together with \eqref{eq:referencehistoryabsoluteintegrability}, \eqref{eq:particle_IKS_2} and the equivalence $P_N|_{[0, T]} \sim(Q|_{[0, T]})^{\otimes N}$ yields that $(\mathbf X, \widetilde {\mathbf W}, P_N)$ is the weak solution of the particle system \eqref{eq:particle_system_IKS} as in Definition \ref{def:particlesolution}.

The reference law, stopping rule and density are invariant under coordinate permutations, so $P_N$ is exchangeable. Fatou's lemma applied to $\mathcal Z_T^{(m)}\log\mathcal Z_T^{(m)}+1/e$ gives~\eqref{eq:uncutentropybound}.
\end{proof}

\begin{remark}\label{rem:novikovdensity}
Finiteness of the reference energy $\int_0^T \sum_{i=1}^N|D_i(t,\mathbf Y)|^2\dd t$ almost surely makes the unstopped stochastic integral well defined and its stochastic exponential $\mathcal Z$ a continuous local martingale under $Q^{\otimes N}$ with respect to $(\mathcal F_t)_{t\ge0}$. This alone does not imply $\E_{Q^{\otimes N}}\mathcal Z_T=1$. A direct application of Novikov's criterion on $[0,T]$ would require
\begin{equation}\label{eq:unstoppednovikovcondition}
 \E_{Q^{\otimes N}}\exp\left\{\frac14\int_0^T \sum_{i=1}^N|D_i(t,\mathbf Y)|^2\dd t\right\}<\infty.
\end{equation}
Proposition~\ref{prop:totalfluctuation} bounds $\E_{Q^{\otimes N}}e^{\lambda_T \sum_{i=1}^N|D_i(t,\mathbf Y)|^2}$ uniformly in $t\le T$, but does not provide the same estimate at every larger exponential coefficient due to Lemma \ref{lem:occupation}. Jensen's inequality would give the Novikov condition~\eqref{eq:unstoppednovikovcondition} directly from this bound if $T/4\le\lambda_T$, which would impose a smallness condition on the parameters. Failure of this sufficient estimate does not imply that the martingale identification of $\mathcal Z_T$ itself fails. The proof above instead uses the uniform entropy bound to obtain uniform integrability of the stopped densities and hence the mean-one martingale property.

\end{remark}

The unstopped energy identity below supplies the integrability needed for drift projection and the marginal entropy calculation in Lemmas~\ref{lem:marginaldiffusion} and~\ref{lem:marginalentropy}.
\begin{lemma}\label{lem:globalenergyidentity}
The law constructed in Lemma~\ref{lem:globaldensity} satisfies~
\begin{equation}\label{eq:unstoppedentropyidentity}
 H(P_N|_{[0,t]}\mid Q^{\otimes N}|_{[0,t]})
 =\frac14\E_{P_N}\int_0^t\sum_i|D_i(s,\mathbf X)|^2\dd s.
\end{equation}
 Its expected energy $ \E_{P_N}\int_0^T\sum_{i=1}^N|D_i(s,\mathbf X)|^2 \dd s$ on $[0,T]$ is at most $4C_T$, and the unstopped entropy obeys the same differential inequality as~\eqref{eq:uncutclosedentropy}.
Here $C_T$ is defined in~\eqref{eq:uncutconstants}.
\end{lemma}
\begin{proof}
On $\mathcal F_{T\wedge\tau_m(\mathbf X)}$, both $P_N$ and $P_{N,m}$ have density $\mathcal Z_{T\wedge\tau_m(\mathbf X)}$. Equation~\eqref{eq:stoppedentropyidentity} gives
\[
 \frac14\E_{P_N}\int_0^{T\wedge\tau_m(\mathbf X)}\sum_i|D_i(s,\mathbf X)|^2\dd s
 =\mathscr H^{\tau_m}(T)\le C_T.
\]
By monotone convergence and finite time equivalence of the two laws of $P_N$ and $Q^{\otimes N}$, the expected unstopped energy $ \E_{P_N}\int_0^T\sum_{i=1}^N|D_i(s,\mathbf X)|^2 \dd s$ is at most $4C_T$. Substituting the Girsanov Brownian motion \eqref{eq:unstoppedbrownianchange} into~\eqref{eq:unstoppeddensity} gives, under $P_N$,
\[
 \log\mathcal Z_t=\frac1{\sqrt2}\sum_i\int_0^tD_i(s,\mathbf X)\cdot\dd\widetilde W_s^i
 +\frac14\int_0^t\sum_i|D_i(s,\mathbf X)|^2\dd s.
\]
The stochastic integral $\frac1{\sqrt2}\sum_i\int_0^tD_i(s,\mathbf X)\cdot\dd\widetilde W_s^i$ has second moment at most $2C_T$ and hence mean zero. Taking expectations under $P_N$ proves~\eqref{eq:unstoppedentropyidentity}. Applying~\eqref{eq:entropyvariational} and~\eqref{eq:totalfluctuationexp} to its derivative gives~\eqref{eq:uncutclosedentropy} for the unstopped entropy.
\end{proof}

\begin{proof}[\textbf{Proof of Theorem~\ref{thm:uncutquantitative}}]
Lemma~\ref{lem:localizedconstruction} constructs the stopped systems, and Lemma~\ref{lem:stoppedentropycontrol} bounds their entropy independently of the stopping time.
Lemma~\ref{lem:globaldensity} removes stopping and yields an exchangeable global continuous path law with the prescribed initial law and the original interaction drift, and thus constructs a global weak solution of the particle system \eqref{eq:particle_system_IKS} with an upper bound of relative entropy uniform in the particle number $N$, completing the proof. 
\end{proof}

\section{Upper bounds on total variation distance and marginal path relative entropy}\label{sec:sharprate}

In this section, we prove Theorem~\ref{thm:sharprate} for the particle law $P_N$ constructed in Theorem~\ref{thm:uncutquantitative}. Following Lacker's path space entropy method, we use drift projection and the entropy identity from~\cite[Lemmas 4.1 and 4.4]{2023-PMP-Lacker} to derive a hierarchy for the marginal relative entropies. We establish the estimates needed to apply this method to the singular historical interaction. 
Throughout this section, we use the constants $B_T$, $\alpha_T$, $\Lambda_T$, $\lambda_T$, and $C_T$ defined in~\eqref{eq:uncutconstants}.

\subsection{Projected dynamics and the marginal entropy identity}
Write the centered pair force as
\begin{equation}\label{eq:centeredpairforce}
 V_{ij}(t,\boldsymbol\omega):=\chi\int_0^t e^{s-t}K(\omega_t^i-\omega_s^j)\dd s-b[\rho](t,\omega_t^i),\quad i\ne j.
\end{equation}
Under $P_N$ we abbreviate $V_{ij}(t,\mathbf X)$ as $V_{ij}(t)$ or $V_{ij}$. Under the reference law we always write $V_{ij}(t,\mathbf Y)$ explicitly.
By~\eqref{eq:uncutdriftdifference} and~\eqref{eq:centeredpairforce},
\begin{equation}\label{eq:driftcenteredpairs}
 D_i(t,\mathbf X)=\frac1N\sum_{j\ne i}V_{ij}(t)
 -\frac{b[\rho](t,X_t^i)}N.
\end{equation}
Let $\mathcal F_t^k:=\sigma(X_s^i:s\le t,\ i\le k)$, and let
\[
 P_N^{(k)}:=\Law_{P_N}(X^1,\ldots,X^k),
\]
and
\begin{equation}\label{eq:marginalentropydefinition}
 H_k(t):=H(P_N^{(k)}|_{[0,t]}\mid Q|_{[0,t]}^{\otimes k}).
\end{equation}
To apply the path relative entropy identity \eqref{eq:sharpderivative}, we first express the dynamics of the first $k$ particles in the filtration $(\mathcal F_t^k)_{t\ge0}$ generated by their paths as in \eqref{eq:projectedSDE}. The next lemma decomposes the difference between their drift in this filtration $(\mathcal F_t^k)_{t\ge0}$ and the reference drift $b[\rho](t,X_t^i)$, namely the projected drift error $\E_{P_N}[D_i(t,\mathbf X)\mid\mathcal F_t^k]$, into the three terms in~\eqref{eq:sharpdecomposition}, corresponding to observed particles, unobserved particles, and the correction due to excluded self-interaction.
 
\begin{lemma}\label{lem:marginaldiffusion}
For $1\le k\le N$, under $P_N$ there is a standard $2k$-dimensional Brownian motion $(\widetilde W^{1,k},\ldots,\widetilde W^{k,k})$ with respect to $(\mathcal F_t^k)_{t\ge0}$ such that
\begin{equation}\label{eq:projectedSDE}
 \dd X_t^i=\left(b[\rho](t,X_t^i)
 +\E_{P_N}[D_i(t,\mathbf X)\mid\mathcal F_t^k]\right)\dd t
 +\sqrt2\dd \widetilde W_t^{i,k},\qquad i\le k.
\end{equation}
For $k<N$, the conditional drift correction decomposes as
\begin{equation}\label{eq:sharpdecomposition}
 \E_{P_N}[D_i\mid\mathcal F_t^k]
 =\frac1N\sum_{\substack{j\le k\\j\ne i}}V_{ij}
 +\frac{N-k}{N}\E_{P_N}[V_{i,k+1}\mid\mathcal F_t^k]
 -\frac{b[\rho](t,X_t^i)}N,\quad k<N.
\end{equation}
\end{lemma}
\begin{proof}
By~\eqref{eq:fullparticledrift}, the full drift of $X^i$ under $P_N$ is $b[\rho](t,X_t^i)+D_i(t,\mathbf X)$. Its integrability follows from~\eqref{eq:unstoppedentropyidentity}, \eqref{eq:uncutentropybound}, and the drift bound in~\eqref{eq:referencedriftbound}. Applying~\cite[Lemma 4.1]{2023-PMP-Lacker} to $(X^1,\ldots,X^k)/\sqrt2$ therefore gives~\eqref{eq:projectedSDE}, with a progressively measurable version of the conditional drift. 

To obtain the decomposition~\eqref{eq:sharpdecomposition}, we take conditional expectations term by term in~\eqref{eq:driftcenteredpairs}. This requires $V_{ij}(t)\in L^1(P_N)$, so that each conditional expectation $\E_{P_N}[V_{ij}(t)\mid\mathcal F_t^k]$ is well defined. 
For $1\le i,j\le N$ with $i\ne j$ and $0\le t\le T$, we therefore prove
\begin{equation}\label{eq:externalforceintegrability}
 \E_{P_N}|V_{ij}(t)|
 \le |\chi|\left(\frac{C_T+\log\Lambda_T}{\alpha_T}\right)^{1/2}+B_T<\infty.
\end{equation}
Indeed, for $0<t\le T$, independence under the reference product law, Tonelli's theorem, and~\eqref{eq:historysquareexp} give
\begin{equation}\label{eq:pairhistoryexponential}
\begin{aligned}
 &\E_{Q^{\otimes2}}\exp\left\{\alpha_T
 \left|\int_0^t e^{s-t}K(Y_t^1-Y_s^2)\dd s\right|^2\right\}\\
 &=\int_{\R^2}\rho_t(x)\E_Q\exp\left\{\alpha_T
 \left|\int_0^t e^{s-t}K(x-Y_s)\dd s\right|^2\right\}\dd x
 \le\Lambda_T.
\end{aligned}
\end{equation}
By exchangeability, the contraction of relative entropy under marginalization in~\eqref{eq:marginalentropyjensen}, and~\eqref{eq:uncutentropybound}, we obtain
\begin{equation}\label{eq:pairpathentropybound}
 H\!\left(\operatorname{Law}_{P_N}(X^i|_{[0,t]},X^j|_{[0,t]})
 \mid (Q|_{[0,t]})^{\otimes2}\right)
 \le H(P_N|_{[0,t]}\mid Q^{\otimes N}|_{[0,t]})\le C_T.
\end{equation}
Applying~\eqref{eq:entropyvariational} with
$P=\operatorname{Law}_{P_N}(X^i|_{[0,t]},X^j|_{[0,t]})$, $S=Q|_{[0,t]}^{\otimes2}$,
and
\[
 {\mathbf F}=\alpha_T\left|
 \int_0^t e^{s-t}K(\omega_t^1-\omega_s^2)\dd s
 \right|^2,
\]
and using~\eqref{eq:pairhistoryexponential} and~\eqref{eq:pairpathentropybound}, we obtain
\begin{align}\label{eq:externalhistorysecond}
 &\alpha_T\E_{P_N}
 \left|\int_0^t e^{s-t}K(X_t^i-X_s^j)\dd s\right|^2\notag\\
 &\quad\le C_T+\log\E_{Q^{\otimes2}}\exp\left\{\alpha_T
 \left|\int_0^t e^{s-t}K(Y_t^1-Y_s^2)\dd s\right|^2\right\}
 \le C_T+\log\Lambda_T<\infty.
\end{align}
Combining~\eqref{eq:externalhistorysecond} with~\eqref{eq:centeredpairforce}, the Cauchy--Schwarz inequality, and the drift bound in~\eqref{eq:referencedriftbound} proves~\eqref{eq:externalforceintegrability}.
At $t=0$, both the historical integral and $b[\rho](0,\cdot)$ vanish.

We now take conditional expectations given $\mathcal F_t^k$ in~\eqref{eq:driftcenteredpairs}.
For $j\le k$, $V_{ij}$ is $\mathcal F_t^k$-measurable, which together with exchangeability for $j>k$ gives \eqref{eq:sharpdecomposition}.
\end{proof}

Using the reference well-posedness of Lemma~\ref{lem:frozenreference} and Lemma~\ref{lem:marginaldiffusion}, we now express the marginal entropy derivative through the projected drift error in the following lemma.

\begin{lemma}\label{lem:marginalentropy}
The marginal entropy $H_k$ recalled in \eqref{eq:marginalentropydefinition} is absolutely continuous, satisfies $H_k(0)=0$, and
\begin{equation}\label{eq:marginalentropyidentity}
 H_k(t)=\frac14\int_0^t\sum_{i=1}^k\E_{P_N}
 |\E_{P_N}[D_i(s,\mathbf X)\mid\mathcal F_s^k]|^2\dd s,\qquad 0\le t\le T.
\end{equation}
Consequently, its derivative satisfies
\begin{equation}\label{eq:sharpderivative}
 H_k'(t)=\frac14\sum_{i\le k}\E_{P_N}
 \left|\E_{P_N}[D_i(t,\mathbf X)\mid\mathcal F_t^k]\right|^2
 \quad\text{for almost every }t.
\end{equation}
\end{lemma}
\begin{proof}
We apply~\cite[Lemma 4.4(ii) and Remark 4.5]{2023-PMP-Lacker}
after dividing all coordinates by $\sqrt2$.
The reference equation is weakly well posed by
Lemma~\ref{lem:frozenreference}. For any prescribed
history $\zeta$ of the rescaled process, taking
$\gamma=\sqrt2\,\zeta$ in Lemma~\ref{lem:frozenreference} gives the continuation
$\mathbf Y^{r,\sqrt2\zeta}/\sqrt2$.
Thus the rescaled reference equation satisfies the
well-posedness requirement in~\cite[Definition 2.1]{2023-PMP-Lacker}.

The two path laws being compared are $P_N^{(k)}|_{[0,T]}$, whose dynamics are given by~\eqref{eq:projectedSDE}, and $(Q|_{[0,T]})^{\otimes k}$, corresponding to the frozen reference equation~\eqref{eq:frozenreferenceequation} with $r=0$ and initial distribution $\rho_0^{\otimes k}$. Relative entropy is invariant under the invertible coordinate scaling $\omega\mapsto\omega/\sqrt2$. By~\eqref{eq:lemC_3}, we have
\[
 H_k(T)
 \le H(P_N|_{[0,T]}\mid Q^{\otimes N}|_{[0,T]})
 \le C_T<\infty.
\]
The path relative entropy
identity in~\cite[Lemma 4.4(ii) and Remark 4.5]{2023-PMP-Lacker}
therefore gives
\[
 H_k(t)
 =\frac12\int_0^t\E_{P_N}
 \left|
 \frac1{\sqrt2}
 \left(
 \E_{P_N}[D_i(s,\mathbf X)\mid\mathcal F_s^k]
 \right)_{i=1}^k
 \right|^2\dd s
 =\frac14\int_0^t\sum_{i=1}^k
 \E_{P_N}\left|
 \E_{P_N}[D_i(s,\mathbf X)\mid\mathcal F_s^k]
 \right|^2\dd s,
\]
which proves~\eqref{eq:marginalentropyidentity}.
Taking $t=T$ in~\eqref{eq:marginalentropyidentity} and using $H_k(T)\le C_T$ shows that the nonnegative integrand is integrable on $[0,T]$. Hence $H_k$ is absolutely
continuous, $H_k(0)=0$, and differentiation yields
\eqref{eq:sharpderivative} for almost every $t\in[0,T]$.
\end{proof}

\begin{remark}
By~\eqref{eq:marginalentropyidentity} and~\eqref{eq:sharpderivative}, obtaining an upper bound on $H_k$ reduces to estimating
\[
 \sum_{i=1}^k\E_{P_N}\left|
 \E_{P_N}[D_i(t,\mathbf X)\mid\mathcal F_t^k]\right|^2.
\]
The decomposition~\eqref{eq:sharpdecomposition} separates the projected drift error $\E_{P_N}[D_i(t,\mathbf X)\mid\mathcal F_t^k]$ into the contributions from observed particles, unobserved particles, and the correction due to excluded self-interaction. In Section~\ref{sec:projecteddriftestimates}, Lemma~\ref{lem:externalforce} bounds the conditional contribution of unobserved particles by the entropy increment $H_{k+1}(t)-H_k(t)$, while Lemma~\ref{lem:internalforce} controls the sum of fluctuations among observed particles in terms of $H_k(t)$. The remaining correction $-b[\rho](t,X_t^i)/N$ is controlled by the drift bound in~\eqref{eq:referencedriftbound}. Combining these estimates gives the entropy hierarchy, which is closed in Lemma~\ref{lem:hierarchyclosure}.
\end{remark}

\subsection{Estimates for the projected drift error $\E_{P_N}[D_i(t,\mathbf X)\mid\mathcal F_t^k]$}\label{sec:projecteddriftestimates}
The next estimate will be applied to the conditional path law of an unobserved particle given the observed particle histories in Lemma~\ref{lem:externalforce}.

\begin{lemma}\label{lem:pathtransport}
For $0\le t\le T$ and any probability law $\nu$ with finite entropy relative to $Q|_{[0,t]}$, the following bound holds uniformly in $x\in\R^2$.
\begin{equation}\label{eq:sharptransport}
 \left|\chi\int\!\int_0^t e^{s-t}K(x-\omega_s)\dd s\,\nu(\dd\omega)-b[\rho](t,x)\right|^2
 \le\frac1{4\lambda_T}H(\nu\mid Q|_{[0,t]}).
\end{equation}
\end{lemma}
\begin{proof}
The case $t=0$ is immediate. Fix $0<t\le T$ and $x\in\R^2$.
Applying~\eqref{eq:entropyvariational} with $P=\nu$, $S=Q|_{[0,t]}$, and the nonnegative function $\mathbf F=\alpha_T\left|\int_0^t e^{s-t}K(x-\omega_s)\dd s\right|^2$, and using~\eqref{eq:historysquareexp}, gives
\begin{equation}\label{eq:pathtransportintegrability}
 \alpha_T\int\left|\int_0^t e^{s-t}K(x-\omega_s)\dd s\right|^2\nu(\dd\omega)
 \le H(\nu\mid Q|_{[0,t]})+\log\Lambda_T<\infty.
\end{equation}
By~\eqref{eq:pathtransportintegrability} and the Cauchy--Schwarz inequality, the historical integral $\omega\mapsto\int_0^t e^{s-t}K(x-\omega_s)\dd s$ belongs to $L^1(\nu;\R^2)$. Then using the bound of $b[\rho]$ from \eqref{eq:referencedriftbound} yields that $\xi\cdot(\chi\int_0^t e^{s-t}K(x-\omega_s)\dd s-b[\rho](t,x))$ is $\nu$-integrable for every $\xi\in\R^2$, as required for the application of~\eqref{eq:entropyvariational} below.

Lemma~\ref{lem:centeredsubgaussian} and the exponential moment bound for the squared historical force~\eqref{eq:historysquareexp} imply
\[
 \log\E_Q\exp\left\{\xi\cdot\left(\chi\int_0^t e^{s-t}K(x-Y_s)\dd s-b[\rho](t,x)\right)\right\}
 \le\frac{4\chi^2\Lambda_T}{\alpha_T}|\xi|^2.
\]
 We therefore apply~\eqref{eq:entropyvariational} again with $P=\nu$, $S=Q|_{[0,t]}$, and $\mathbf F=\xi\cdot(\chi\int_0^t e^{s-t}K(x-\omega_s)\dd s-b[\rho](t,x))$, which gives
\begin{align*}
 \xi\cdot\left(\chi\int\!\int_0^t e^{s-t}K(x-\omega_s)\dd s\,\nu(\dd\omega)-b[\rho](t,x)\right)
 \le H(\nu\mid Q|_{[0,t]})+\frac{4\chi^2\Lambda_T}{\alpha_T}|\xi|^2,
\end{align*}
Combining this inequality with $\sup_\xi\{\xi\cdot u-c|\xi|^2\}=|u|^2/(4c)$ and $16\chi^2\Lambda_T/\alpha_T=1/(4\lambda_T)$ yields \eqref{eq:sharptransport}.
\end{proof}

We next express the expected conditional relative entropy as the difference $H_{k+1}(t)-H_k(t)$ between two successive marginal relative entropies.
\begin{lemma}\label{lem:conditionalchain}
For $k<N$, the conditional law $\nu_t^k$ of path $k+1$ given $\mathcal F_t^k$ exists and satisfies
\begin{equation}\label{eq:conditionalentropychain}
\E_{P_N}H(\nu_t^k\mid Q|_{[0,t]})=H_{k+1}(t)-H_k(t)\leq C_T.
\end{equation}
 The conditional relative entropy \(H(\nu_t^k\mid Q|_{[0,t]})\) is nonnegative \(P_N\)-almost surely.
\end{lemma}

\begin{proof}
	The proof is given in Appendix~\ref{app:chain}.
\end{proof}

Combining Lemmas~\ref{lem:pathtransport} and~\ref{lem:conditionalchain} controls the contribution of the unobserved particles to the entropy hierarchy in Lemma~\ref{lem:hierarchyclosure}.

\begin{lemma}\label{lem:externalforce}
For $0\le t\le T$ and $1\le i\le k<N$, the conditional mean force exerted by particle $k+1$ satisfies
\begin{equation}\label{eq:sharpexternal}
 \E_{P_N}\left|
 \E_{P_N}[V_{i,k+1}(t)\mid\mathcal F_t^k]
 \right|^2
 \le \frac{H_{k+1}(t)-H_k(t)}{4\lambda_T}.
\end{equation}
\end{lemma}
\begin{proof}
Fix $i\le k<N$. Conditional on $\mathcal F_t^k$, $X_t^i$ is known and the conditional law of $X^{k+1}|_{[0,t]}$ is $\nu_t^k$. By~\eqref{eq:externalforceintegrability} in the proof of Lemma~\ref{lem:marginaldiffusion}, $|V_{i,k+1}(t)|$ is integrable under $P_N$. The conditional distribution integration formula in~\cite[Theorem 8.5(ii)]{[2021]copyright2021--Kallenberg}, applied componentwise to its positive and negative parts, therefore gives 
\begin{align*}
 &\E_{P_N}[V_{i,k+1}(t)\mid\mathcal F_t^k]\\
 &\quad=\chi\int_{C([0,t];\R^2)}
 \left(\int_0^t e^{s-t}K(X_t^i-\eta_s)\dd s\right)\nu_t^k(\dd\eta)
 -b[\rho](t,X_t^i).
\end{align*}
By~\eqref{eq:conditionalentropychain}, the conditional relative entropy $H(\nu_t^k\mid Q|_{[0,t]})$ has finite expectation and is therefore finite almost surely. Applying~\eqref{eq:sharptransport} with $x=X_t^i$ and $\nu=\nu_t^k$ gives
\[
 \left|\E_{P_N}[V_{i,k+1}(t)\mid\mathcal F_t^k]\right|^2
 \le\frac1{4\lambda_T}H(\nu_t^k\mid Q|_{[0,t]})
 \quad P_N\text{-a.s.}
\]
Taking $P_N$ expectations and applying~\eqref{eq:conditionalentropychain} yield \eqref{eq:sharpexternal}.

\end{proof}

The external term is controlled by Lemma~\ref{lem:externalforce}. To close the entropy hierarchy, we also need the following estimate for interactions among the observed particles.
\begin{lemma}\label{lem:internalforce}
For $1\le k\le N$, the internal fluctuations under the reference law satisfy
\begin{equation}\label{eq:sharpinternalexp}
 \E_{Q^{\otimes k}}\exp\left\{\frac{2\lambda_T}{k^2}
 \sum_{i=1}^k\left|\sum_{\substack{j\le k\\j\ne i}}V_{ij}(t,\mathbf Y)\right|^2\right\}\le2.
\end{equation}
Under the interacting law, they satisfy
\begin{equation}\label{eq:sharpinternal}
 \E_{P_N}\sum_{i=1}^k\left|\sum_{\substack{j\le k\\j\ne i}}V_{ij}\right|^2
 \le\frac{k^2}{2\lambda_T}\big(H_k(t)+\log2\big).
\end{equation}
\end{lemma}
\begin{proof}
Estimate~\eqref{eq:sharpinternalexp} follows by the same conditional centering, Gaussian integration, and Jensen's inequality argument as in the proof of Proposition~\ref{prop:totalfluctuation}. Applying~\eqref{eq:entropyvariational} to the actual $k$-path marginal and the product reference law, and using~\eqref{eq:sharpinternalexp} give \eqref{eq:sharpinternal}.
\end{proof}

\subsection{Closing the entropy hierarchy}
The preceding drift and entropy estimates now give a finite differential hierarchy. Comparing it with an explicit upper solution proves the rate in Theorem~\ref{thm:sharprate}.
\begin{lemma}\label{lem:hierarchyclosure}
With $\mathcal C_T$ defined in~\eqref{eq:sharpconstant}, the marginal entropies satisfy
\[
 H_k(0)=0,\qquad
 \sup_{0\le t\le T}H_k(t)\le\mathcal C_T\frac{k^2}{N^2},
 \qquad 1\le k\le N.
\]

\end{lemma}
\begin{proof}
Substituting~\eqref{eq:sharpdecomposition} into~\eqref{eq:sharpderivative} and using $|u+v-w|^2\le3(|u|^2+|v|^2+|w|^2)$, we obtain that for $1
\le k <N$ and almost every $t\in[0,T]$,
\begin{align*}
 H_k'(t)&\le\frac3{4N^2}\E_{P_N}\sum_{i\le k}|\sum_{j\le k,j\ne i}V_{ij}|^2\\
 &\quad+\frac{3(N-k)^2}{4N^2}\sum_{i\le k}\E_{P_N}
 |\E_{P_N}[V_{i,k+1}\mid\mathcal F_t^k]|^2
 +\frac3{4N^2}\sum_{i\le k}\E_{P_N}|b[\rho](t,X_t^i)|^2\\
 &\le\frac{3k^2}{8\lambda_TN^2}(H_k+\log2)
 +\frac{3k(N-k)^2}{16\lambda_TN^2}(H_{k+1}-H_k)
 +\frac{3kB_T^2}{4N^2},
\end{align*}
where the second inequality follows from~\eqref{eq:sharpinternal}, \eqref{eq:sharpexternal}, and the drift bound~\eqref{eq:referencedriftbound}.
Since $H_{k+1}-H_k\ge0$ and $(N-k)^2/N^2\le1$, we obtain
\begin{align}
 H_k'(t)
\le\frac{3}{8\lambda_T}H_k(t)
 +\left(\frac{3\log2}{8\lambda_T}+\frac{3B_T^2}{4}\right)\frac{k^2}{N^2}
 +\frac{3k}{16\lambda_T}(H_{k+1}(t)-H_k(t)),\quad k<N.
 \label{eq:sharphierarchy}
\end{align}

We close this hierarchy by a comparison argument. For $1\le k\le N$ define
\[
 v_k(t):=\left[C_T+t\left(\frac{3\log2}{8\lambda_T}+\frac{3B_T^2}{4}\right)\right]
 e^{15t/(16\lambda_T)}\frac{k^2}{N^2}.
\]
The already proved global estimate gives $H_N(t)\le C_T\le v_N(t)$, and $H_k(0)=0\le v_k(0)$. The comparison function $v_k$ satisfies
\[
\begin{aligned}
 &v_k'-\left[\frac3{8\lambda_T}v_k
 +\left(\frac{3\log2}{8\lambda_T}+\frac{3B_T^2}{4}\right)\frac{k^2}{N^2}
 +\frac{3k}{16\lambda_T}(v_{k+1}-v_k)\right]\\
 &\qquad\ge
 \left(\frac{3\log2}{8\lambda_T}+\frac{3B_T^2}{4}\right)
 (e^{15t/(16\lambda_T)}-1)\frac{k^2}{N^2}\ge0.
\end{aligned}
\]
Starting at $k=N-1$ and proceeding downwards, suppose $H_{k+1}\le v_{k+1}$. Subtracting the preceding supersolution inequality from~\eqref{eq:sharphierarchy} and using $H_{k+1}\le v_{k+1}$ gives, almost everywhere,
\[
 (H_k-v_k)'\le
 \left(\frac3{8\lambda_T}-\frac{3k}{16\lambda_T}\right)(H_k-v_k).
\]
Since $H_k-v_k$ is absolutely continuous,  Gronwall's inequality gives
\[
 (H_k-v_k)(t)\le e^{(3/(8\lambda_T)-3k/(16\lambda_T))t}(H_k-v_k)(0)\le0.
\]
 Consequently $H_k(t)\le v_k(t)\le\mathcal C_T k^2/N^2$ for all $t\le T$.
\end{proof}

\begin{proof}[\textbf{Proof of Theorem~\ref{thm:sharprate}}] By Lemma~\ref{lem:hierarchyclosure},
\[
 H_k(T)\le \mathcal C_T\frac{k^2}{N^2}.
\]
By the definition~\eqref{eq:marginalentropydefinition}, this proves the relative entropy bound in~\eqref{eq:sharpclaims}. Pinsker's inequality~\eqref{eq:pinsker} then gives
\[
 \left\|
 P_N^{(k)}|_{[0,T]}-(Q|_{[0,T]})^{\otimes k}
 \right\|_{\TV}
 \le \sqrt{\frac{H_k(T)}2}
 \le \sqrt{\frac{\mathcal C_T}{2}}\,\frac{k}{N},
\]
which proves the total variation bound in~\eqref{eq:sharpclaims}.
\end{proof}

\section{Lower bounds and optimality}\label{sec:optimality}

We prove Theorem~\ref{thm:lowerbound} for the particle family constructed in Theorem~\ref{thm:uncutquantitative}. The one-particle argument gives a lower bound of order $t^2/N$ on the total variation distance between the laws of $X_t^1$ and $Y_t$ for sufficiently small positive $t$, on an interval independent of $N$. For $k\ge2$, correlations with the initial positions yield lower bounds of order $k^2/N^2$ in path relative entropy and $k/N$ in path total variation.

Throughout this section, the initial density is continuous and compactly supported. The initial positions remain independent with common density $\rho_0$ due to \eqref{eq:particleinitiallaw}.

\begin{lemma}\label{lem:shortentropy}
Under the assumptions of Theorem~\ref{thm:uncutquantitative}, there is a finite constant $L$, independent of $N,k,s$, such that
\begin{equation}\label{eq:shortentropy}
 H(P_N^{(k)}|_{[0,s]}\mid Q|_{[0,s]}^{\otimes k})
 \le Ls^2\frac{k^2}{N^2},\qquad 0<s\le1.
\end{equation}
The constant $L$ depends on $\chi$ and the nonlinear density bound of $\rho$ on $[0,1]$.
\end{lemma}
\begin{proof}
Using \eqref{eq:convolutionbound} and $B_1$ from~\eqref{eq:uncutconstants}, we obtain the sharper bound
\begin{equation}\label{eq:shorttimedrift}
\begin{aligned}
|b[\rho](r,x)|
&\le \chi\int_0^r e^{u-r}\|K*\rho_u\|_\infty\,\mathrm du\\
&\le \chi\left(\sup_{0\le u\le1}\|\rho_u\|_\infty
+\frac1{2\pi}\right)\int_0^r e^{u-r}\,\mathrm du\\
&=B_1(1-e^{-r})
\le B_1r,\qquad 0\le r\le1.
\end{aligned}
\end{equation}
Write
\begin{equation}\label{eq:shorttimeconstants}
 \widehat\Lambda_s:=\sqrt2 e^{B_1^2s^3/4},\qquad
 \widehat\lambda_s:=\frac{\pi}{576\chi^2\widehat\Lambda_s s},\qquad
 \widehat C_s:=(\log2+1/32)(e^{s/(4\widehat\lambda_s)}-1).
\end{equation}
The parameter $\alpha_s=\pi/(9s)$ is unchanged. On $[0,s]$, the drift estimate~\eqref{eq:shorttimedrift} allows us to repeat the estimates leading to~\eqref{eq:uncutentropybound} with the constants in~\eqref{eq:shorttimeconstants}. These estimates apply to the restriction of the previously constructed law $P_N$ to $[0,s]$.

 Repeating the derivation of~\eqref{eq:sharphierarchy} with $\lambda_T$ replaced by $\widehat\lambda_s$ and the uniform drift bound $B_1s$ of $|b[\rho](r,x)|$ on $[0,s]$ gives, for $k<N$ and almost every $r\in[0,s]$,
\begin{equation}\label{eq:shorttimehierarchy}
\begin{aligned}
 H_k'(r)
 &\le \frac{3}{8\widehat\lambda_s}H_k(r)
 +\left(\frac{3\log2}{8\widehat\lambda_s}
       +\frac{3B_1^2s^2}{4}\right)\frac{k^2}{N^2}\\
 &\quad+\frac{3k}{16\widehat\lambda_s}
       \bigl(H_{k+1}(r)-H_k(r)\bigr),
\end{aligned}
\end{equation}
and
\begin{equation}\label{eq:shorttimeboundary}
 H_k(0)=0,\qquad H_N(r)\le\widehat C_s,
 \qquad 0\le r\le s.
\end{equation}
Choose the comparison function
\begin{equation}\label{eq:shorttimecomparison}
 v_{k,s}(r):=\left[\widehat C_s
 +r\left(\frac{3\log2}{8\widehat\lambda_s}
          +\frac{3B_1^2s^2}{4}\right)\right]
 e^{15r/(16\widehat\lambda_s)}\frac{k^2}{N^2},
 \qquad 0\le r\le s.
\end{equation}
The calculation in Lemma~\ref{lem:hierarchyclosure}, with these fixed parameters, gives
\[
\begin{aligned}
 v_{k,s}'(r)
 &\ge\frac{3}{8\widehat\lambda_s}v_{k,s}(r)
 +\left(\frac{3\log2}{8\widehat\lambda_s}
          +\frac{3B_1^2s^2}{4}\right)\frac{k^2}{N^2}\\
 &\quad+\frac{3k}{16\widehat\lambda_s}
       \bigl(v_{k+1,s}(r)-v_{k,s}(r)\bigr),\qquad k<N.
\end{aligned}
\]
Moreover, $v_{k,s}(0)\ge H_k(0)$ and $v_{N,s}(r)\ge\widehat C_s\ge H_N(r)$ by~\eqref{eq:shorttimeboundary}. The same backward comparison applied to~\eqref{eq:shorttimehierarchy} yields $H_k(r)\le v_{k,s}(r)$ on $[0,s]$. In particular,
\begin{equation}\label{eq:shorttimeentropycomparison}
 H_k(s)\le v_{k,s}(s)
 =\left[\widehat C_s
 +s\left(\frac{3\log2}{8\widehat\lambda_s}
          +\frac{3B_1^2s^2}{4}\right)\right]
 e^{15s/(16\widehat\lambda_s)}\frac{k^2}{N^2}.
\end{equation}
To estimate the coefficient in~\eqref{eq:shorttimeentropycomparison}, set $\ell:=\pi/(576\chi^2\sqrt2 e^{B_1^2/4})>0$. By~\eqref{eq:shorttimeconstants}, $\widehat\lambda_s\ge\ell/s$. Since $0<s\le1$, we obtain
\begin{align*}
 \frac{s}{4\widehat\lambda_s}&\le\frac{s^2}{4\ell},&
 \frac{15s}{16\widehat\lambda_s}&\le\frac{15s^2}{16\ell}\le\frac{15}{16\ell},\\
 s\frac{3\log2}{8\widehat\lambda_s}&\le\frac{3\log2}{8\ell}s^2,&
 s\frac{3(B_1s)^2}{4}&=\frac{3B_1^2s^3}{4}\le\frac{3B_1^2s^2}{4}.
\end{align*}
\[
 \widehat C_s=\left(\log 2+\frac{1}{32}\right)\left(e^{s /\left(4 \widehat{\lambda}_s\right)}-1\right) \le(\log2+1/32)\frac{s^2}{4\ell}e^{s^2/(4\ell)}
 \le\frac{\log2+1/32}{4\ell}e^{1/(4\ell)}s^2,
\]
where we used $
e^u-1=\int_0^u e^v d v \leq u e^u
$ for $u\geq 0$. Substituting these bounds into~\eqref{eq:shorttimeentropycomparison} yields 
\[
 H_k(s) \leq \left[\frac{\log2+1/32}{4\ell}e^{1/(4\ell)}
       +\frac{3\log2}{8\ell}+\frac{3B_1^2}{4}\right]
 e^{15/(16\ell)}s^2 \frac{k^2}{N^2}:=Ls^2\frac{k^2}{N^2}.
\]

\end{proof}

For $\varphi\in C_c^\infty(\R^2)$, write $\mathscr{P}_t:=e^{t\Delta}$ for the heat semigroup. For $0<s\le t\le1$ and two deterministic paths, define
\begin{equation}\label{eq:biasobservable}
 F_{s,t}(\omega^1,\omega^2)
 :=\nabla \mathscr{P}_{t-s}\varphi(\omega_s^1)\cdot
   \int_0^s e^{r-s}K(\omega_s^1-\omega_r^2)\dd r.
\end{equation}
The same function~\eqref{eq:biasobservable} is evaluated at $(X^1,X^2)$ under $P_N$, and at independent reference paths $(Y^1,Y^2)$ under $Q^{\otimes2}$. 

The following identity decomposes the one-particle bias $\E_{P_N}\varphi(X_t^1)-\E_Q\varphi(Y_t)$ into a term caused by the exclusion of self-interaction and a correlation remainder. We bound the remainder $\mathscr{A}_1$ uniformly in $N$ so that, for sufficiently small times independent of $N$, the reference contribution $\mathscr{A}_2$ yields the desired lower bound.

\begin{lemma}\label{lem:biasidentityremainder}
Under the assumptions in Theorem~\ref{thm:lowerbound}, let $\varphi\in C_c^\infty(\R^2)$ be arbitrary. Its one-particle bias $\E_{P_N}\varphi(X_t^1)-\E_Q\varphi(Y_t)$ admits the decomposition
\begin{align}\label{eq:biasidentity}
 \E_{P_N}\varphi(X_t^1)-\E_Q\varphi(Y_t)
 &=\chi\left(1-\frac1N\right)\int_0^t
      \big(\E_{P_N}[F_{s,t}(X^1,X^2)]-\E_{Q^{\otimes2}}[F_{s,t}(Y^1,Y^2)]\big)\dd s\notag\\
 &\quad-\frac\chi N\int_0^t\E_{Q^{\otimes2}}[F_{s,t}(Y^1,Y^2)]\dd s\notag\\
 & =:\mathscr{A}_1+\mathscr{A}_2.
\end{align}
Here $\mathscr{A}_1$ is the correlation remainder (the first term on the right-hand side), and $\mathscr{A}_2$ is the reference contribution caused by excluding self-interaction (the second term, including its minus sign). With $L$ from Lemma~\ref{lem:shortentropy} and $B_1$ from~\eqref{eq:uncutconstants}, define
\begin{equation}\label{eq:biasremainderconstant}
 C_{\varphi,L}:=24\|\nabla\varphi\|_\infty
 \sqrt{\frac{L\sqrt2 e^{B_1^2/4}}{\pi}},
\end{equation}
which is independent of $N,s,t$. Then
\begin{equation}\label{eq:biasremainder}
 |\mathscr{A}_1|=\left|\chi\left(1-\frac1N\right)\int_0^t
 \big(\E_{P_N}F_{s,t}(X^1,X^2)
       -\E_{Q^{\otimes2}}F_{s,t}(Y^1,Y^2)\big)\dd s\right|
 \le\frac{2\chi C_{\varphi,L}}{5N}t^{5/2},\qquad 0<t\le1.
\end{equation}
\end{lemma}
\begin{proof}
If $\varphi=0$, both conclusions are immediate. We therefore assume $\varphi\ne0$, which implies $\|\nabla\varphi\|_\infty>0$ because $\varphi$ is compactly supported.
Fix $0<t\le1$ and apply It\^o's formula to $(s,x)\mapsto \mathscr{P}_{t-s}\varphi(x)$.
Explicitly, $\partial_s\mathscr{P}_{t-s}\varphi=-\Delta \mathscr{P}_{t-s}\varphi$, while the It\^o correction for diffusion coefficient $\sqrt2$ is $\Delta \mathscr{P}_{t-s}\varphi$. Thus
\begin{align*}
 \dd(\mathscr{P}_{t-s}\varphi)(X_s^1)&=\nabla \mathscr{P}_{t-s}\varphi(X_s^1)\cdot
 \frac\chi N\sum_{j\ne1}\left(\int_0^s e^{r-s}K(X_s^1-X_r^j)\dd r\right)\dd s\\
 &\qquad+\sqrt2\nabla \mathscr{P}_{t-s}\varphi(X_s^1)\cdot\dd\widetilde W_s^1,
\end{align*}
\begin{align*}
 \E_{P_N}\varphi(X_t^1)-\int \mathscr{P}_t\varphi\,\rho_0
 &=\chi\frac{N-1}{N}\int_0^t\E_{P_N}[F_{s,t}(X^1,X^2)]\dd s,\\
 \E_Q\varphi(Y_t)-\int \mathscr{P}_t\varphi\,\rho_0
 &=\int_0^t\E_Q[\nabla \mathscr{P}_{t-s}\varphi(Y_s)\cdot b[\rho](s,Y_s)]\dd s
 =\chi\int_0^t\E_{Q^{\otimes2}}[F_{s,t}(Y^1,Y^2)]\dd s.
\end{align*}
 Subtracting the two expectation identities gives~\eqref{eq:biasidentity}.
The stochastic integrals have mean zero by the uniform gradient bound~\eqref{eq:heatgradientbound} and It\^o's isometry. The drift terms are integrable by~\eqref{eq:externalhistorysecond}, \eqref{eq:heatgradientbound} and boundedness of $b[\rho]$.

We next bound the correlation remainder $\mathscr{A}_1$. Recall $B_1$ from~\eqref{eq:uncutconstants} and $\widehat\Lambda_s$ from the proof of Lemma~\ref{lem:shortentropy}, and $H_2(s)$ from \eqref{eq:marginalentropydefinition}. The heat semigroup satisfies
\begin{equation}\label{eq:heatgradientbound}
 \|\nabla \mathscr{P}_u\varphi\|_\infty\le\|\nabla\varphi\|_\infty,
 \qquad u\ge0.
\end{equation}
Using~\eqref{eq:heatgradientbound}, $\|\nabla\varphi\|_\infty>0$, and Lemma~\ref{lem:historysubgaussian}, we obtain
\begin{equation}\label{eq:biasobservableexp}
 \E_{Q^{\otimes2}}\exp\left\{\frac{\alpha_s}{\|\nabla\varphi\|_\infty^2}|F_{s,t}(Y^1,Y^2)|^2\right\}
 \le\widehat\Lambda_s,\qquad s\le t\le1.
\end{equation}
Apply~\eqref{eq:centeredmgf} with
$U=F_{s,t}(Y^1,Y^2)$, $\alpha=\alpha_s/\|\nabla\varphi\|_\infty^2$, and $\Lambda=\widehat\Lambda_s$ to obtain
\begin{equation}\label{eq:biascenteredmgf}
 \log\E_{Q^{\otimes2}}\exp\left\{
 a\big(F_{s,t}(Y^1,Y^2)-\E_{Q^{\otimes2}}[F_{s,t}(Y^1,Y^2)]\big)\right\}
 \le\frac{4\|\nabla\varphi\|_\infty^2\widehat\Lambda_s}{\alpha_s}a^2,\qquad a\in\R.
\end{equation}
Applying~\eqref{eq:entropyvariational} directly to $\mathbf F=\alpha_s|F_{s,t}|^2/\|\nabla\varphi\|_\infty^2$ and using \eqref{eq:biasobservableexp}, we obtain
\begin{equation}\label{eq:biasobservablesecond}
 \frac{\alpha_s}{\|\nabla\varphi\|_\infty^2}\E_{P_N}|F_{s,t}(X^1,X^2)|^2
 \le H_2(s)+\log\widehat\Lambda_s<\infty.
\end{equation}
By~\eqref{eq:biasobservableexp} and~\eqref{eq:biasobservablesecond}, using Jensen's inequality and the Cauchy--Schwarz inequality, we obtain, for $0<s\le t\le1$,
\begin{equation}\label{eq:biasobservableintegrability}
\begin{aligned}
 \E_{Q^{\otimes2}}|F_{s,t}(Y^1,Y^2)|
 &\le\|\nabla\varphi\|_\infty
 \sqrt{\frac{\log\widehat\Lambda_s}{\alpha_s}}<\infty,\\
 \E_{P_N}|F_{s,t}(X^1,X^2)|
 &\le\|\nabla\varphi\|_\infty
 \sqrt{\frac{H_2(s)+\log\widehat\Lambda_s}{\alpha_s}}<\infty.
\end{aligned}
\end{equation}
Thus $F_{s,t}$ is integrable under both $P_N^{(2)}|_{[0,s]}$ and $(Q|_{[0,s]})^{\otimes2}$. Next applying~\eqref{eq:entropyvariational} again with
\[
 P=P_N^{(2)}|_{[0,s]},\qquad S=Q|_{[0,s]}^{\otimes2},
\]
\[
\mathbf F
 =a\big(F_{s,t}(\omega^1,\omega^2)
 -\E_{Q^{\otimes2}}[F_{s,t}(Y^1,Y^2)]\big),
\]
by \eqref{eq:biascenteredmgf} and \eqref{eq:biasobservableintegrability}, we obtain
\begin{align*}
 &a\big(\E_{P_N}[F_{s,t}(X^1,X^2)]-\E_{Q^{\otimes2}}[F_{s,t}(Y^1,Y^2)]\big)\\
 &\quad\le H_2(s)+\log\E_{Q^{\otimes2}}\exp\left\{
 a\big(F_{s,t}(Y^1,Y^2)-\E_{Q^{\otimes2}}[F_{s,t}(Y^1,Y^2)]\big)\right\}\\
 &\quad\le H_2(s)+\frac{4\|\nabla\varphi\|_\infty^2\widehat\Lambda_s}{\alpha_s}a^2,\qquad a\in\R.
\end{align*}
Since
\[
 \sup_{a\in\R}\left\{a u-\frac{4\|\nabla\varphi\|_\infty^2\widehat\Lambda_s}{\alpha_s}a^2\right\}
 =\frac{\alpha_s u^2}{16\|\nabla\varphi\|_\infty^2\widehat\Lambda_s},
\]
setting $u=\E_{P_N}[F_{s,t}(X^1,X^2)]-\E_{Q^{\otimes2}}[F_{s,t}(Y^1,Y^2)]$ gives
\begin{equation}\label{eq:biasexpectationcomparison}
 |\E_{P_N}[F_{s,t}(X^1,X^2)]-\E_{Q^{\otimes2}}[F_{s,t}(Y^1,Y^2)]|
 \le4\|\nabla\varphi\|_\infty\sqrt{\widehat\Lambda_s/\alpha_s}\sqrt{H_2(s)}
 \le C_{\varphi,L}\frac{s^{3/2}}N,
\end{equation}
where $C_{\varphi,L}$ is defined in~\eqref{eq:biasremainderconstant}, and the second inequality uses~\eqref{eq:shortentropy} with $k=2$, the definition of $\widehat\Lambda_s$ in~\eqref{eq:shorttimeconstants} with $s\le1$, and $\alpha_s=\pi/(9s)$ from~\eqref{eq:uncutconstants}. The above estimate with the fact that
\[
 \chi\left(1-\frac1N\right)\int_0^t C_{\varphi,L}\frac{s^{3/2}}N\dd s
 \le\frac{\chi C_{\varphi,L}}N\frac25t^{5/2}
\]
yields \eqref{eq:biasremainder}.

\end{proof}

We next determine the small time asymptotics needed to estimate the reference contribution $\mathscr{A}_2$ in~\eqref{eq:biasidentity}. 

\begin{lemma}\label{lem:referenceinitiallimit}
Under the assumptions in Theorem~\ref{thm:lowerbound}, let $\varphi\in C_c^\infty(\R^2)$ be arbitrary, and let $F_{s,t}$ be the path functional defined in~\eqref{eq:biasobservable}. As $t\downarrow0$, we have
\begin{equation}\label{eq:referencebiaslimit}
 \sup_{0<s\le t}\left|
 \frac1s\E_{Q^{\otimes2}}[F_{s,t}(Y^1,Y^2)]
 -\int\rho_0(x)\nabla\varphi(x)\cdot(K*\rho_0)(x)\dd x\right|\longrightarrow0.
\end{equation}
The density and its Coulomb field also satisfy
\begin{equation}\label{eq:initialdensityfieldcontinuity}
 \lim_{r\downarrow0}\|\rho_r-\rho_0\|_1=0,\qquad
 \lim_{r\downarrow0}\|K*(\rho_r-\rho_0)\|_\infty=0.
\end{equation}
\end{lemma}
\begin{proof}
Recall $B_1$ from~\eqref{eq:uncutconstants}. By~\eqref{eq:appinitialcontinuity} in Appendix~\ref{app:browniancomparison},
\[
 \|\rho_r-\rho_0\|_1\le \frac{B_1}{\sqrt6}r^{3/2}+\|\mathscr{P}_r\rho_0-\rho_0\|_1\longrightarrow0 \text{ as } r \downarrow 0.
\]
For $0<\varepsilon<1$, the density bound~\eqref{eq:MVinput} and a near/far split as in~\eqref{eq:convolutionbound} give
\begin{equation}\label{eq:initialfieldsplit}
 \|K*(\rho_r-\rho_0)\|_\infty
 \le\varepsilon(\|\rho_r\|_\infty+\|\rho_0\|_\infty)
       +\frac{\|\rho_r-\rho_0\|_1}{2\pi\varepsilon}.
\end{equation}
For fixed $\varepsilon$, the second term tends to zero uniformly over $0\le r\le t$ as $t\downarrow0$. Taking this limit first and then letting $\varepsilon\downarrow0$ proves uniform convergence of the left-hand side. The two terms in the split are
\begin{align*}
 &\int_{|x-y|<\varepsilon}|K(x-y)|\,|\rho_r(y)-\rho_0(y)|\dd y\\
 &\quad\le(\|\rho_r\|_\infty+\|\rho_0\|_\infty)
 \int_0^\varepsilon\frac1{2\pi u}2\pi u\dd u
 =\varepsilon(\|\rho_r\|_\infty+\|\rho_0\|_\infty),\\
 &\int_{|x-y|\ge\varepsilon}|K(x-y)|\,|\rho_r(y)-\rho_0(y)|\dd y
 \le\frac1{2\pi\varepsilon}\|\rho_r-\rho_0\|_1.
\end{align*}
By the definition~\eqref{eq:biasobservable}, independence under $Q^{\otimes2}$ and Fubini's theorem give
\begin{equation}\label{eq:referenceforceexpectation}
 \E_{Q^{\otimes2}}[F_{s,t}(Y^1,Y^2)]
 =\int_{\R^2}\rho_s(x)\nabla \mathscr{P}_{t-s}\varphi(x)\cdot
       \int_0^s e^{r-s}(K*\rho_r)(x)\dd r\dd x.
\end{equation}
Thus, for $0<s\le t$ we obtain
\begin{equation}\label{eq:referenceerrordecomposition}
\begin{aligned}
 &\frac1s\E_{Q^{\otimes2}}F_{s,t}(Y^1,Y^2)-\int\rho_0\nabla\varphi\cdot(K*\rho_0)\\
 &=\int\rho_s\nabla \mathscr{P}_{t-s}\varphi\cdot
 \left[\frac1s\int_0^s e^{r-s}K*\rho_r\dd r-K*\rho_0\right]\\
 &\quad+\int\rho_s(\nabla \mathscr{P}_{t-s}\varphi-\nabla\varphi)\cdot(K*\rho_0)
 +\int(\rho_s-\rho_0)\nabla\varphi\cdot(K*\rho_0).
\end{aligned}
\end{equation}
Using $(1-e^{-s})/s\le1$ and $0\le1-(1-e^{-s})/s=s^{-1}\int_0^s(1-e^{-u})\dd u\le s/2$, we obtain
\begin{equation}\label{eq:averagedfieldestimate}
\begin{aligned}
 &\left\|\frac1s\int_0^s e^{r-s}(K*\rho_r)\dd r-K*\rho_0\right\|_\infty\\
 &\quad = \left\|\frac1s\int_0^s e^{r-s}(K*(\rho_r-\rho_0))\dd r+\left(\frac1s\int_0^s e^{r-s} \dd r -1 \right)K*\rho_0\right\|_\infty\\
 &\quad\le\sup_{0\le r\le t}\|K*(\rho_r-\rho_0)\|_\infty
 +\left|\frac{1-e^{-s}}s-1\right|\|K*\rho_0\|_\infty\\
 &\quad\le\sup_{0\le r\le t}\|K*(\rho_r-\rho_0)\|_\infty
 +\frac t2\|K*\rho_0\|_\infty,\qquad 0<s\le t,
\end{aligned}
\end{equation}
Using~\eqref{eq:averagedfieldestimate}, \eqref{eq:heatgradientbound}, and $\int\rho_s=1$, we obtain

\begin{equation}\label{eq:referenceuniformerror}
\begin{aligned}
 &\left|\frac1s\E_{Q^{\otimes2}}[F_{s,t}(Y^1,Y^2)]
 -\int\rho_0\nabla\varphi\cdot(K*\rho_0)\right|\\
 &\quad\le \|\nabla\varphi\|_\infty\left[\sup_{r\le t}\|K*(\rho_r-\rho_0)\|_\infty
 +\frac t2\|K*\rho_0\|_\infty\right]\\
 &\qquad+\|K*\rho_0\|_\infty\sup_{u\le t}\|\nabla \mathscr{P}_u\varphi-\nabla\varphi\|_\infty
 +\|\nabla\varphi\|_\infty\|K*\rho_0\|_\infty\sup_{0\le v\le t}\|\rho_v-\rho_0\|_1.
\end{aligned}
\end{equation}
The right side of~\eqref{eq:referenceuniformerror} is independent of $s$ and tends to zero as $t\downarrow0$ by~\eqref{eq:initialdensityfieldcontinuity} and
\begin{equation}\label{eq:heatgradientcontinuity}
 \|\nabla \mathscr{P}_u\varphi-\nabla\varphi\|_\infty
 =\|\mathscr{P}_u(\nabla\varphi)-\nabla\varphi\|_\infty
 \longrightarrow0\qquad\text{as }u\downarrow0,
\end{equation}
which proves~\eqref{eq:referencebiaslimit}.

\end{proof}

The next two lemmas detect correlations through centered initial positions and give a lower bound uniform in the number of observed particles.
\begin{lemma}\label{lem:initialdriftcorrelation}
Under the assumptions of Theorem~\ref{thm:lowerbound}, define

\begin{equation}\label{eq:initialcorrelationconstants}
 m_0:=\int x\rho_0(x)\dd x,\qquad
 \sigma_0^2:=\int|x-m_0|^2\rho_0(x)\dd x,\qquad
 \mathscr{M}:=\sup_{x\in\operatorname{supp}\rho_0}|x-m_0|.
\end{equation}
Then $0<\sigma_0^2<\infty$ and $0<\mathscr{M}<\infty$, since $\rho_0$ is a compactly supported probability density and cannot be concentrated at one point. 
There is $t_0\in(0,1]$, independent of $N,i,j$, such that

\begin{equation}\label{eq:initialdriftcorrelation}
 \E_{P_N}\big[D_i(s,\mathbf X)\cdot(X_0^j-m_0)\big]
 \ge\frac{\chi s}{8\pi N},\qquad
 0<s\le t_0,\quad i\ne j,\quad N\ge2.
\end{equation}
\end{lemma}

\begin{proof}
 Set
\begin{equation}\label{eq:initialreferencecorrelation}
 a(s):=\E_{Q^{\otimes2}}\left[(Y_0^2-m_0)\cdot
 \int_0^s e^{r-s}K(Y_s^1-Y_r^2)\dd r\right].
\end{equation}
We first prove
\begin{equation}\label{eq:initialreferencecorrelationlimit}
 \lim_{s\downarrow0}\frac{a(s)}s
 =\iint(y-m_0)\cdot K(x-y)\rho_0(x)\rho_0(y)\dd x\dd y
 =\frac1{4\pi}.
\end{equation}
To justify the limit, choose a continuous function $\eta_\varepsilon:\R^2\to[0,1]$ satisfying
\[
 \eta_\varepsilon(z)=0\quad (|z|\le\varepsilon),\qquad
 \eta_\varepsilon(z)=1\quad (|z|\ge2\varepsilon),\qquad
 K^\varepsilon(z):=\eta_\varepsilon(z)K(z).
\]
Then $K^\varepsilon$ is bounded and continuous. Continuity of the reference paths implies
\[
 \sup_{0\le r\le s\le t}
 |K^\varepsilon(Y_s^1-Y_r^2)-K^\varepsilon(Y_0^1-Y_0^2)|
 \longrightarrow0\qquad Q^{\otimes2}\text{-a.s.},\quad t\downarrow0,
\]
which is also bounded by $2\|K^\varepsilon\|_\infty$. Since $Y_0^2$ has density $\rho_0$, and so does $X_0^2$ by~\eqref{eq:particleinitiallaw}, the definition of $\mathscr{M}$ in~\eqref{eq:initialcorrelationconstants} gives
\begin{equation}\label{eq:initialpositionbound}
\begin{aligned}
 |Y_0^2-m_0|&\le \mathscr{M}
 &&Q^{\otimes2}\text{-a.s.},\\
 |X_0^2-m_0|&\le \mathscr{M}
 &&P_N\text{-a.s.}
\end{aligned}
\end{equation}
Using~\eqref{eq:initialpositionbound} and the bounded convergence theorem therefore gives
\begin{equation}\label{eq:initialtruncateduniform}
\begin{aligned}
 \sup_{0\le r\le s\le t}\Big|&
 \E_{Q^{\otimes2}}[(Y_0^2-m_0)\cdot K^\varepsilon(Y_s^1-Y_r^2)]\\
 &-\E_{Q^{\otimes2}}[(Y_0^2-m_0)\cdot K^\varepsilon(Y_0^1-Y_0^2)]\Big|
 \longrightarrow0\qquad \text{as }t\downarrow0.
\end{aligned}
\end{equation}
By~\eqref{eq:initialpositionbound} and independence of the two reference paths, the truncation error satisfies
\begin{equation}\label{eq:initialtruncationerror}
\begin{aligned}
 &\E_{Q^{\otimes2}}\left[|Y_0^2-m_0|\,|K(Y_s^1-Y_r^2)|
 \mathbf1_{\{|Y_s^1-Y_r^2|\le2\varepsilon\}}\right]\\
 &\quad\le \mathscr{M}\iint\rho_s(x)\rho_r(y)|K(x-y)|
 \mathbf1_{\{|x-y|\le2\varepsilon\}}\dd y\dd x\\
 &\quad\le \mathscr{M}\|\rho_r\|_\infty\int_{|z|\le2\varepsilon}
 \frac{\dd z}{2\pi|z|}
 =2\mathscr{M}\|\rho_r\|_\infty\varepsilon.
\end{aligned}
\end{equation}
Write
\[
 I_0:=\iint(y-m_0)\cdot K(x-y)\rho_0(x)\rho_0(y)\dd x\dd y.
\]
Since $I_0=\E_{Q^{\otimes2}}[(Y_0^2-m_0)\cdot K(Y_0^1-Y_0^2)]$, we decompose the difference as
\begin{align*}
 &\E_{Q^{\otimes2}}[(Y_0^2-m_0)\cdot K(Y_s^1-Y_r^2)]-I_0\\
 &=\E_{Q^{\otimes2}}[(Y_0^2-m_0)\cdot(K-K^\varepsilon)(Y_s^1-Y_r^2)]\\
 &\quad+\E_{Q^{\otimes2}}\left[(Y_0^2-m_0)\cdot
 \bigl(K^\varepsilon(Y_s^1-Y_r^2)-K^\varepsilon(Y_0^1-Y_0^2)\bigr)\right]\\
 &\quad+\E_{Q^{\otimes2}}[(Y_0^2-m_0)\cdot(K^\varepsilon-K)(Y_0^1-Y_0^2)].
\end{align*}
Applying \eqref{eq:initialtruncationerror} to the first and third terms gives, for $0<t\le1$,
\begin{equation}\label{eq:initialuniformerrorbound}
\begin{aligned}
 &\sup_{0\le r\le s\le t}
 \left|\E_{Q^{\otimes2}}[(Y_0^2-m_0)\cdot K(Y_s^1-Y_r^2)]-I_0\right|\\
 &\quad\le2\mathscr{M}\varepsilon\left(
 \sup_{0\le u\le1}\|\rho_u\|_\infty+\|\rho_0\|_\infty\right)\\
 &\qquad+\sup_{0\le r\le s\le t}\left|
 \E_{Q^{\otimes2}}\left[(Y_0^2-m_0)\cdot
 \bigl(K^\varepsilon(Y_s^1-Y_r^2)-K^\varepsilon(Y_0^1-Y_0^2)\bigr)\right]\right|.
\end{aligned}
\end{equation}
Since $\varepsilon>0$ is arbitrary, by \eqref{eq:initialuniformerrorbound}, \eqref{eq:initialtruncateduniform} and \eqref{eq:MVinput}, we obtain
\begin{equation}\label{eq:initialkerneluniform}
 \sup_{0\le r\le s\le t}
 \left|\E_{Q^{\otimes2}}[(Y_0^2-m_0)\cdot K(Y_s^1-Y_r^2)]-I_0\right|
 \longrightarrow0\qquad \text{as } t\downarrow0.
\end{equation}
Since $(1-e^{-s})/s\in (0,1]$ tends to $1$ as $s\downarrow0$ and
 \[
\begin{aligned}
\mathbb E_{Q^{\otimes2}}\int_0^s
e^{r-s}|Y_0^2-m_0|\,|K(Y_s^1-Y_r^2)|\,\mathrm dr\le\mathscr M(1-e^{-s})
\left(\sup_{r\le1}\|\rho_r\|_\infty+\frac1{2\pi}\right)
<\infty,
\end{aligned}
\] 
adding and subtracting $I_0$ inside the integral, and using $\int_0^s e^{r-s}\dd r=1-e^{-s}$ and Fubini's theorem gives
\begin{equation}\label{eq:initialaveragedcorrelationlimit}
\begin{aligned}
 \left|\frac{a(s)}s-I_0\right|
 &=\left|\frac1s\int_0^s e^{r-s}
 \left(\E_{Q^{\otimes2}}[(Y_0^2-m_0)\cdot K(Y_s^1-Y_r^2)]-I_0\right)\dd r +\left(\frac{1-e^{-s}}s-1\right)I_0\right|\\
 &\le\sup_{0\le r\le s}
 \left|\E_{Q^{\otimes2}}[(Y_0^2-m_0)\cdot K(Y_s^1-Y_r^2)]-I_0\right|\\
 &\quad+\left|\frac{1-e^{-s}}s-1\right||I_0|
 \longrightarrow0\qquad \text{ as }s\downarrow0,
\end{aligned}
\end{equation}
which proves the first equality in~\eqref{eq:initialreferencecorrelationlimit}. To evaluate $I_0$, oddness of $K$ gives
\begin{equation}\label{eq:coulombinitialsymmetry}
\begin{aligned}
 \iint K(x-y)\rho_0(x)\rho_0(y)\dd x\dd y&=0,\\
 2\iint y\cdot K(x-y)\rho_0(x)\rho_0(y)\dd x\dd y
 &=\iint(y-x)\cdot K(x-y)\rho_0(x)\rho_0(y)\dd x\dd y
 =\frac1{2\pi},
\end{aligned}
\end{equation}
which combined with \eqref{eq:initialaveragedcorrelationlimit} proves~\eqref{eq:initialreferencecorrelationlimit}.

We next compare expectations under the interacting and reference laws. For fixed $i\ne j$ and $i\ne \ell$, use the scalar path functional

\[
 \pmb{\mathscr{F}}_{i,j,\ell,s}(\boldsymbol\omega):=(\omega_0^j-m_0)\cdot
 \int_0^s e^{r-s}K(\omega_s^i-\omega_r^\ell)\dd r.
\]
By~\eqref{eq:uncutdriftdifference}, this scalar functional is related to the drift difference by

\begin{equation}\label{eq:driftinitialobservable}
\begin{aligned}
 D_i(s,\boldsymbol\omega)\cdot(\omega_0^j-m_0)
 &=\frac\chi N\sum_{\ell\ne i}
 \pmb{\mathscr{F}}_{i,j,\ell,s}(\boldsymbol\omega)\\
 &\quad-(\omega_0^j-m_0)\cdot b[\rho](s,\omega_s^i),\qquad i\ne j.
\end{aligned}
\end{equation}

By \eqref{eq:initialpositionbound} and Lemma~\ref{lem:historysubgaussian} with the short time constants~\eqref{eq:shorttimeconstants}, conditioning on $Y^i$ and then averaging gives

\begin{equation}\label{eq:initialcorrelationexponential}
 \E_{Q^{\otimes N}}\exp\left\{
 \frac{\alpha_s}{\mathscr{M}^2}|\pmb{\mathscr{F}}_{i,j,\ell,s}(\mathbf Y)|^2\right\}
 \le\widehat\Lambda_s\le\Lambda_1,\qquad
 \alpha_s=\frac\pi{9s},\quad 0<s\le1.
\end{equation}
Using~\eqref{eq:initialcorrelationexponential}, repeat the argument for~\eqref{eq:biasexpectationcomparison} in Lemma~\ref{lem:biasidentityremainder}, with $\mathscr{M}$ in place of $\|\nabla\varphi\|_\infty$. Applying~\eqref{eq:shortentropy} to the $q:=|\{i,j,\ell\}|$ coordinates involved gives

\begin{equation}\label{eq:initialcorrelationcomparison}
\begin{aligned}
 &|\E_{P_N}\pmb{\mathscr{F}}_{i,j,\ell,s}(\mathbf X)
       -\E_{Q^{\otimes N}}\pmb{\mathscr{F}}_{i,j,\ell,s}(\mathbf Y)|\\
 &\quad\le4\mathscr{M}\sqrt{\Lambda_1/\alpha_s}\sqrt{H_q(s)}
 \le12q\mathscr{M}\sqrt{\frac{L\Lambda_1}{\pi}}\frac{s^{3/2}}N,
 \qquad q:=|\{i,j,\ell\}|\in\{2,3\},
\end{aligned}
\end{equation}
where we used $\widehat\Lambda_s\le\Lambda_1$ and $\alpha_s=\pi/(9s)$. Exchangeability identifies the relative entropy of these $q$ coordinates with $H_q(s)$. We have $q=2$ when $\ell=j$ and $q=3$ when $i\ne j\ne \ell$.
Under the product reference law, $Y_0^j-m_0$ is centered and independent of the paths with labels $i,\ell$ when $\ell\ne j$, and is also independent of $b[\rho](s,Y_s^i)$. Consequently,~\eqref{eq:uncutdriftdifference} gives
\begin{equation}\label{eq:11111}
	\E_{Q^{\otimes N}}[D_i(s,\mathbf Y)\cdot(Y_0^j-m_0)]
 =\frac\chi N a(s),
\end{equation}
where for the reference drift term, independence of $Y^i$ and $Y^j$ and the definition of $m_0$ in~\eqref{eq:initialcorrelationconstants} give
\begin{equation}\label{eq:referenceinitialdriftzero}
 \E_{Q^{\otimes N}}[(Y_0^j-m_0)\cdot b[\rho](s,Y_s^i)]
 =\E_Q[Y_0-m_0]\cdot\E_Q[b[\rho](s,Y_s)]=0,
 \qquad i\ne j.
\end{equation}

 Thus applying~\eqref{eq:referenceinitialdriftzero}, \eqref{eq:tvboundedobservable}, \eqref{eq:initialpositionbound}, \eqref{eq:shorttimedrift}, then Pinsker's inequality~\eqref{eq:pinsker} with \eqref{eq:shortentropy}, we obtain
\begin{equation}\label{eq:initialreferencedriftbound}
\begin{aligned}
 &|\E_{P_N}[(X_0^j-m_0)\cdot b[\rho](s,X_s^i)]|\\
 &=\Big|\E_{P_N}[(X_0^j-m_0)\cdot b[\rho](s,X_s^i)]
 -\E_{Q^{\otimes N}}[(Y_0^j-m_0)\cdot b[\rho](s,Y_s^i)]\Big|\\
 &\le2\mathscr{M}B_1s\|P_N^{(2)}|_{[0,s]}-(Q|_{[0,s]})^{\otimes2}\|_{\TV}\\
 &\le2\mathscr{M}B_1s\sqrt{H_2(s)/2}
 \le2\sqrt2\mathscr{M}B_1\sqrt L\,\frac{s^2}{N}.
\end{aligned}
\end{equation}
 Applying \eqref{eq:driftinitialobservable}, \eqref{eq:11111}, \eqref{eq:referenceinitialdriftzero}, \eqref{eq:initialcorrelationcomparison} and~\eqref{eq:initialreferencedriftbound} gives
\begin{equation}\label{eq:initialdriftcorrelationerror}
\begin{aligned}
 &\left|\E_{P_N}[D_i(s,\mathbf X)\cdot(X_0^j-m_0)]-\frac\chi N a(s)\right|\\
 &=\left|\frac{\chi}{N}\sum_{\ell\ne i}
\left(
\E_{P_N}\pmb{\mathscr F}_{i,j,\ell,s}(\mathbf X)
-\E_{Q^{\otimes N}}\pmb{\mathscr F}_{i,j,\ell,s}(\mathbf Y)
\right)-\E_{P_N}[(X_0^j-m_0)\cdot b[\rho](s,X_s^i)]\right|\\
 &\quad\le\frac\chi N\bigl(24+36(N-2)\bigr)
 \mathscr{M}\sqrt{\frac{L\Lambda_1}{\pi}}\frac{s^{3/2}}N
 +2\sqrt2\mathscr{M}B_1\sqrt L\,\frac{s^2}{N}\\
 &\quad\le\left(36\chi \mathscr{M}\sqrt{\frac{L\Lambda_1}{\pi}}
 +2\sqrt2\mathscr{M}B_1\sqrt L\right)\frac{s^{3/2}}N
 :=C_0\frac{s^{3/2}}N,\qquad 0<s\le1.
\end{aligned}
\end{equation}
By~\eqref{eq:initialreferencecorrelationlimit}, choose $t_0\in(0,1]$ such that
\begin{equation}
	\label{eq:22222}
 \left|\frac{a(s)}s-\frac1{4\pi}\right|\le\frac1{16\pi},
 \qquad C_0\sqrt s\le\frac\chi{16\pi},\qquad 0<s\le t_0.
\end{equation}
This choice is independent of $N,i,j$. Substituting~\eqref{eq:22222} into~\eqref{eq:initialdriftcorrelationerror} proves~\eqref{eq:initialdriftcorrelation}.
\end{proof}

\begin{lemma}\label{lem:quadraticentropylower}
With $\sigma_0^2$ and $t_0$ from Lemma~\ref{lem:initialdriftcorrelation}, the marginal path relative entropy satisfies

\begin{equation}\label{eq:quadraticentropylower}
 H_k(t)\ge\frac{\chi^2t^3}{768\pi^2\sigma_0^2}
 \frac{k(k-1)}{N^2},\qquad 0<t\le t_0,\quad 2\le k\le N.
\end{equation}
\end{lemma}
\begin{proof}
For $i\le k$, the sum $\sum_{j\le k,j
\ne i}(X_0^j-m_0)$ is $\mathcal F_s^k$-measurable. By \eqref{eq:initialdriftcorrelation}, we have
\begin{equation}\label{eq:44444}
	\begin{aligned}
 &\E_{P_N}\left[\E_{P_N}[D_i(s,\mathbf X)\mid\mathcal F_s^k]
 \cdot\sum_{\substack{j\le k\\j\ne i}}(X_0^j-m_0)\right]\\
 &\quad=\sum_{\substack{j\le k\\j\ne i}}
 \E_{P_N}[D_i(s,\mathbf X)\cdot(X_0^j-m_0)]
 \ge\frac{\chi s(k-1)}{8\pi N}.
\end{aligned}
\end{equation}
By~\eqref{eq:particleinitiallaw}, the initial law under $P_N$ is $\rho_0^{\otimes N}$. Independence and centering therefore give exactly
\begin{equation}\label{eq:initialsumvariance}
 \E_{P_N}\left|\sum_{\substack{j\le k\\j\ne i}}(X_0^j-m_0)\right|^2
 =(k-1)\sigma_0^2,
\end{equation}
where the cross terms vanish since the initial positions are independent and have mean $m_0$. The Cauchy--Schwarz inequality combined with \eqref{eq:44444} and \eqref{eq:initialsumvariance} now yields
\begin{equation}\label{eq:projecteddriftlower}
 \E_{P_N}|\E_{P_N}[D_i(s,\mathbf X)\mid\mathcal F_s^k]|^2
 \ge\frac{\chi^2s^2(k-1)}{64\pi^2\sigma_0^2N^2}.
\end{equation}
Summing~\eqref{eq:projecteddriftlower} over $i$ and applying the identity \eqref{eq:marginalentropyidentity} gives
\[
 H_k(t)\ge\frac{\chi^2k(k-1)}{256\pi^2\sigma_0^2N^2}
 \int_0^t s^2\dd s
 =\frac{\chi^2t^3}{768\pi^2\sigma_0^2}\frac{k(k-1)}{N^2}.
\]
\end{proof}

The same drift correlations in Lemma \ref{lem:initialdriftcorrelation} also give a total variation lower bound.

\begin{lemma}\label{lem:collectivetvlower}
Under the assumptions of Theorem~\ref{thm:lowerbound}, for every $T>0$ there
exists $c_T^{(\ge2)}>0$, independent of $N,k$, such that
\begin{equation}\label{eq:collectivetvlower}
 \|P_N^{(k)}|_{[0,T]}-Q|_{[0,T]}^{\otimes k}\|_{\TV}
 \ge c_T^{(\ge2)}\frac{k}{N},\qquad 2\le k\le N.
\end{equation}
\end{lemma}
\begin{proof}
Fix $0<t\le\min\{T,t_0\}$, where $t_0$ is given by
Lemma~\ref{lem:initialdriftcorrelation}. Define
\begin{equation}\label{eq:collectivetvobservable}
\begin{aligned}
 \mathcal S_{k,t}(\boldsymbol\omega)
 :=\frac1{k\sqrt t}\sum_{i=1}^k
  \left(\sum_{\substack{j\le k\\j\ne i}}(\omega_0^j-m_0)\right)\cdot\left(\omega_t^i-\omega_0^i-
              \int_0^t b[\rho](s,\omega_s^i)\dd s\right).
\end{aligned}
\end{equation}

We first compute the expectation of $\mathcal S_{k,t}(\boldsymbol\omega)$ under the particle law. Integrating the particle equation~\eqref{eq:particle_IKS_2} and using \eqref{eq:fullparticledrift} gives
\[
 X_t^i-X_0^i-\int_0^t b[\rho](s,X_s^i)\dd s
 =\int_0^t D_i(s,\mathbf X)\dd s+\sqrt2\,\widetilde W_t^i
 \qquad P_N\text{-a.s.}
\]
By exchangeability and~\eqref{eq:initialpositionbound}, the norm of $\sum_{\substack{j\le k\\j\ne i}}(X_0^j-m_0)$ is at most $(k-1)\mathscr{M}$. Under $P_N$, $\widetilde W_t^i$ is independent of the initial positions. Thus,
\[
 \E_{P_N}\Bigg[
 \Bigg(\sum_{\substack{j\le k\\j\ne i}}(X_0^j-m_0)\Bigg)
 \cdot\sqrt2\,\widetilde W_t^i\Bigg]=0.
\]
By Cauchy--Schwarz and~\eqref{eq:unstoppedentropyidentity},
~\eqref{eq:uncutentropybound}, we obtain that
\[
 \E_{P_N}\int_0^t |D_i(s,\mathbf X)|\dd s
 \le \sqrt{t}\left(\E_{P_N}\int_0^t |D_i(s,\mathbf X)|^2\dd s\right)^{1/2}
 \le 2\sqrt{t C_T},
\]
which combined with the bound $(k-1)\mathscr{M}$ of $\sum_{\substack{j\le k\\j\ne i}}(X_0^j-m_0)$ therefore makes $(\sum_{\substack{j\le k\\j\ne i}}(X_0^j-m_0))\cdot D_i(s,\mathbf X)$ absolutely integrable.
Fubini's theorem and~\eqref{eq:initialdriftcorrelation} yield
\begin{equation}\label{eq:collectivetvsignal}
\begin{aligned}
 \E_{P_N} \mathcal S_{k,t}(\mathbf X)
 &=\frac1{k\sqrt t}\sum_{i=1}^k\sum_{\substack{j\le k\\j\ne i}}
   \int_0^t \E_{P_N}\big[(X_0^j-m_0)\cdot D_i(s,\mathbf X)\big]\dd s\\
 &\ge \frac{k-1}{\sqrt t}\int_0^t \frac{\chi s}{8\pi N}\dd s
 =\frac{\chi t^{3/2}(k-1)}{16\pi N}
 \ge\frac{\chi t^{3/2}}{32\pi}\frac{k}{N}.
\end{aligned}
\end{equation}

We then estimate the exponential moment of \eqref{eq:collectivetvobservable} under the product reference law.
By~\eqref{eq:mckean_vlasov_IKS}, we obtain that
\[
 Y_t^i-Y_0^i-\int_0^t b[\rho](s,Y_s^i)\dd s=\sqrt2\,W_t^i.
\]
Thus~\eqref{eq:collectivetvobservable} becomes
\[
 \mathcal S_{k,t}(\mathbf Y)
 =\frac{\sqrt2}{k\sqrt t}\sum_{i=1}^k
   \left(\sum_{\substack{j\le k\\j\ne i}}(Y_0^j-m_0)\right)\cdot W_t^i .
\]
Under $Q^{\otimes k}$, the Brownian drivers $\{W^i\}_{i=1}^k$ are independent of one another and of the initial positions. Given $Y_0^1,\ldots,Y_0^k$, the coefficients of the $W_t^i$ are fixed and $\mathcal S_{k,t}(\mathbf Y)$ is centered real Gaussian. Since 
\[
 \E_{Q^{\otimes k}}\bigl[
 W_t^i(W_t^\ell)^{\mathsf T}\mid Y_0^1,\ldots,Y_0^k\bigr]
 =\delta_{i\ell}\,tI_2,\qquad 1\le i,\ell\le k,
\]
where $\delta_{i\ell}$ denotes the Kronecker delta and $I_2$ denotes the $2\times2$ identity matrix, and
\begin{align*}
 \E_{Q^{\otimes k}}\Bigl[
 \Bigl|\bigl(\sum_{\substack{j\le k\\j\ne i}}(Y_0^j-m_0)\bigr)\cdot W_t^i\Bigr|^2
 \mid Y_0^1,\ldots,Y_0^k\Bigr]
 =t\Bigl|\sum_{\substack{j\le k\\j\ne i}}(Y_0^j-m_0)\Bigr|^2.
\end{align*}
by \eqref{eq:initialpositionbound}, we obtain
\begin{equation}\label{eq:collectivetvvariance}
\begin{aligned}
 &\operatorname{Var}_{Q^{\otimes k}}\!
  \left(\mathcal S_{k,t}(\mathbf Y)\mid Y_0^1,\ldots,Y_0^k\right)\\
 &\quad=\frac{2}{k^2t}\sum_{i=1}^k t
             \left|\sum_{\substack{j\le k\\j\ne i}}(Y_0^j-m_0)\right|^2\\
 &\quad=\frac{2}{k^2t}\sum_{i=1}^k t
             \left|\sum_{j=1}^k(Y_0^j-m_0)-(Y_0^i-m_0)\right|^2\\
 &\quad=\frac{2}{k^2}\left[
         (k-2)\left|\sum_{j=1}^k (Y_0^j-m_0)\right|^2
         +\sum_{i=1}^k|Y_0^i-m_0|^2\right]\\
 &\quad\le 2\left|\frac1{\sqrt k}\sum_{j=1}^k(Y_0^j-m_0)\right|^2+\frac{2\mathscr{M}^2}{k}.
\end{aligned}
\end{equation}
Using \eqref{eq:initialpositionbound} again yields that
\[
 |v\cdot(Y_0^j-m_0)|\le \mathscr{M}|v|,\qquad \E_{Q^{\otimes k}}Y_0^j=m_0.
\]
For $v\ne0$, Jensen's inequality implies that
\begin{align*}
 e^{v\cdot(Y_0^j-m_0)}
 \le\left(\frac12+\frac{v\cdot(Y_0^j-m_0)}{2\mathscr{M}|v|}\right)e^{\mathscr{M}|v|}
    +\left(\frac12-\frac{v\cdot(Y_0^j-m_0)}{2\mathscr{M}|v|}\right)e^{-\mathscr{M}|v|},
 \end{align*}
where the coefficients of $e^{\pm \mathscr{M}|v|}$ satisfy that
\begin{align*}
\E_{Q^{\otimes k}}\!\left[\frac12\pm\frac{v\cdot(Y_0^j-m_0)}{2\mathscr{M}|v|}\right]
 =\frac12\pm\frac{v\cdot(\E_{Q^{\otimes k}}Y_0^j-m_0)}{2\mathscr{M}|v|}
 =\frac12.
\end{align*}
Thus,
\begin{align}
 \E_{Q^{\otimes k}}e^{v\cdot(Y_0^j-m_0)}
 &\le \frac{e^{\mathscr{M}|v|}+e^{-\mathscr{M}|v|}}2\nonumber\\
 &=\sum_{n=0}^{\infty}\frac{(\mathscr{M}|v|)^{2n}}{(2n)!}
 \le\sum_{n=0}^{\infty}\frac{(\mathscr{M}^2|v|^2/2)^n}{n!}
 =e^{\mathscr{M}^2|v|^2/2}.\label{eq:23d4f}
\end{align}
By independence of the initial positions and \eqref{eq:23d4f},
\begin{equation}\label{eq:dewccaq}
\begin{aligned}
 \E_{Q^{\otimes k}}\exp\left\{\frac{v}{\sqrt k}\cdot
                          \sum_{j=1}^k(Y_0^j-m_0)\right\}
 &=\prod_{j=1}^k \E_{Q^{\otimes k}}
            \exp\left\{\frac{v}{\sqrt k}\cdot (Y_0^j-m_0)\right\}\\
 &\le e^{\mathscr{M}^2|v|^2/2}.
\end{aligned}	
\end{equation}
Using \eqref{eq:gaussian_integral_form} from the proof of Proposition~\ref{prop:totalfluctuation} and \eqref{eq:dewccaq}, we obtain, for $2\mathscr{M}^2\theta^2<1$,
\begin{equation}\label{eq:lemma_6_6_initial_estimate}
\begin{aligned}
 &\E_{Q^{\otimes k}}\exp\left\{\theta^2
                \left|\frac1{\sqrt k}\sum_{j=1}^k(Y_0^j-m_0)\right|^2\right\}\\
 &\quad=\frac1{2\pi}\int_{\R^2}e^{-|v|^2/2}
     \E_{Q^{\otimes k}}\exp\left\{\frac{\sqrt2\,\theta}{\sqrt k}
                  v\cdot\sum_{j=1}^k(Y_0^j-m_0)\right\}\dd v\\
 &\quad\le\frac1{2\pi}\int_{\R^2}e^{-(1-2\mathscr{M}^2\theta^2)|v|^2/2}\dd v
 =\frac1{1-2\mathscr{M}^2\theta^2}.
\end{aligned}
\end{equation}
For a real centered Gaussian with variance $\sigma^2>0$, $G \sim \mathcal{N}\left(0, \sigma^2\right)$ satisfies that $\E e^{\theta G}=e^{\theta^2 \sigma^2 / 2}$, which together with \eqref{eq:collectivetvvariance} and \eqref{eq:lemma_6_6_initial_estimate} yields that
\begin{equation}\label{eq:lemma_6_6_observable_func}
	\begin{aligned}
 \E_{Q^{\otimes k}} e^{\theta \mathcal S_{k,t}(\mathbf Y)}
 &=\E_{Q^{\otimes k}}\!\left[
    \E_{Q^{\otimes k}}\!\left[e^{\theta \mathcal S_{k,t}(\mathbf Y)}
    \mid Y_0^1,\ldots,Y_0^k\right]\right]\\
 &=\E_{Q^{\otimes k}}\exp\left\{\frac{\theta^2}{2}
   \operatorname{Var}_{Q^{\otimes k}}\!\left(
   \mathcal S_{k,t}(\mathbf Y)\mid Y_0^1,\ldots,Y_0^k\right)\right\}\\
 &\le e^{\theta^2 \mathscr{M}^2/k}\E_{Q^{\otimes k}}\exp\left\{\theta^2
          \left|\frac1{\sqrt k}\sum_{j=1}^k(Y_0^j-m_0)\right|^2\right\}\\
 &\le\frac{e^{\theta^2 \mathscr{M}^2/k}}{1-2\theta^2 \mathscr{M}^2},\qquad
 2\theta^2 \mathscr{M}^2<1.
\end{aligned}
\end{equation}
For $\theta=\pm1/(2\mathscr{M})$, $2\theta^2 \mathscr{M}^2=1/2<1$. Applying \eqref{eq:lemma_6_6_observable_func}
for $\theta=\pm1/(2\mathscr{M})$ and using $e^{|z|/(2\mathscr{M})}\le e^{z/(2\mathscr{M})}+e^{-z/(2\mathscr{M})}$ give
\begin{equation}\label{eq:collectivetvexponential}
 \E_{Q^{\otimes k}} \exp\left\{\frac{|\mathcal S_{k,t}(\mathbf Y)|}{2\mathscr{M}}\right\}
 \le 4e^{1/(4k)}
 \le 4e^{1/4}.
\end{equation}

For $J\ge1$, let $f_J(z):=\max\{-J,\min\{z,J\}\}$ and
$R_J(z):=z-f_J(z)$. Since $f_J$ and
$R_J$ are odd and the conditional Gaussian law is centered, the tower
property gives
\begin{align}\label{eq:234rfe}
 \E_{Q^{\otimes k}} f_J(\mathcal S_{k,t}(\mathbf Y))=\E_{Q^{\otimes k}} R_J(\mathcal S_{k,t}(\mathbf Y))=0.
\end{align}
Using $\log(1+x)\le x$ for $x\ge0$ and $e^x\le1+x+\tfrac12x^2e^{|x|}$, and \eqref{eq:234rfe}, we obtain, for $|\theta|\le 1/(4\mathscr{M})$,
\begin{equation}\label{eq:collectivetvtail}
\begin{aligned}
 \log \E_{Q^{\otimes k}} e^{\theta R_J(\mathcal S_{k,t}(\mathbf Y))}
 &\le \frac{\theta^2}{2}\E_{Q^{\otimes k}}\!\left[
 |R_J(\mathcal S_{k,t}(\mathbf Y))|^2
 \exp\left\{\frac{|R_J(\mathcal S_{k,t}(\mathbf Y))|}{4\mathscr{M}}\right\}\right]\\
 &\le \varepsilon_J\theta^2,\qquad
 \varepsilon_J:=2e^{1/4}\sup_{x>J}x^2e^{-x/(4\mathscr{M})},
\end{aligned}
\end{equation}
where the second inequality follows from that $|R_J(z)|\le |z|\mathbf1_{\{|z|>J\}}$ implies
\[
 |R_J(z)|^2e^{|R_J(z)|/(4\mathscr{M})}
 \le \left(\sup_{x>J}x^2e^{-x/(4\mathscr{M})}\right)e^{|z|/(2\mathscr{M})},
\]
and evaluating at $z=\mathcal S_{k,t}(\mathbf Y)$ and taking expectations
give the bound $2\varepsilon_J$ by~\eqref{eq:collectivetvexponential}.
The quantity $\varepsilon_J$ tends to zero as $J\to\infty$, uniformly in $k$ and $t$.

 $|\theta R_J(\mathcal S_{k,t})|$ is
$P_N$-integrable by the energy and initial position bounds used
for~\eqref{eq:collectivetvsignal}. For $0<\theta\le1/(4\mathscr{M})$, applying~\eqref{eq:entropyvariational} with $P=P_N^{(k)}|_{[0,t]}$, $S=(Q|_{[0,t]})^{\otimes k}$, and $\mathbf F=\pm\theta R_J(\mathcal S_{k,t})$, and using~\eqref{eq:collectivetvtail} for $\pm\theta R_J(\mathcal S_{k,t})$ give
\[
 \theta\big|\E_{P_N} R_J(\mathcal S_{k,t}(\mathbf X))\big|
 \le H_k(t)+\varepsilon_J\theta^2.
\]
Take $\theta=k/(4\mathscr{M}N)$. Dividing by $\theta$ and using~\eqref{eq:shortentropy}
gives
\begin{equation}\label{eq:ewdcqw}
\big|\E_{P_N} R_J(\mathcal S_{k,t}(\mathbf X))\big|
 \le \frac{4\mathscr{M}N}{k}H_k(t)+\frac{\varepsilon_J}{4\mathscr{M}}\frac{k}{N}
 \le \left(4\mathscr{M}Lt^2+\frac{\varepsilon_J}{4\mathscr{M}}\right)\frac{k}{N}.	
\end{equation}
Set $T_{\geq 2}:=\min\{T,t_0,(\chi/(512\pi \mathscr{M}L))^2\}>0$. Choose $J\ge1$ so that
$\varepsilon_J/(4\mathscr{M})\le \chi T_{\geq 2}^{3/2}/(128\pi)$. Using \eqref{eq:collectivetvsignal}, \eqref{eq:234rfe} and \eqref{eq:ewdcqw}, we obtain that
\begin{align*}
 &\E_{P_N} f_J(\mathcal S_{k,T_{\geq 2}}(\mathbf X))
       -\E_{Q^{\otimes k}} f_J(\mathcal S_{k,T_{\geq 2}}(\mathbf Y))\\
 &\quad=\E_{P_N}\mathcal S_{k,T_{\geq 2}}(\mathbf X)
       -\E_{P_N} R_J(\mathcal S_{k,T_{\geq 2}}(\mathbf X))\\
 &\quad\ge\frac{\chi T_{\geq 2}^{3/2}}{32\pi}\frac{k}{N}
         -\frac{\chi T_{\geq 2}^{3/2}}{64\pi}\frac{k}{N}
 =\frac{\chi T_{\geq 2}^{3/2}}{64\pi}\frac{k}{N},
\end{align*}
which combined with $\sup_z |f_J(z)|\le J$ and \eqref{eq:tvboundedobservable} gives that
\[
 \|P_N^{(k)}|_{[0,T_{\geq 2}]}-(Q|_{[0,T_{\geq 2}]})^{\otimes k}\|_{\TV}
 \ge \frac{\chi T_{\geq 2}^{3/2}}{128\pi J}\frac{k}{N},
\]
which, together with the fact that total variation contracts under path restriction to $[0,T_{\geq 2}]$, proves~\eqref{eq:collectivetvlower} on $[0,T]$ with $c_T^{(\ge2)}:=\chi T_{\geq 2}^{3/2}/(128\pi J)$.

\end{proof}

\begin{proof}[\textbf{Proof of Theorem~\ref{thm:lowerbound}}]
We now choose $\varphi\in C_c^\infty(\R^2)$ such that $\varphi(x)=|x|^2$ on an open neighborhood of $\operatorname{supp}\rho_0$, as in the theorem statement. 
Since $\nabla\varphi(x)=2x$ on $\operatorname{supp}\rho_0$, exchanging $x,y$, using the oddness of $K$, and applying~\eqref{eq:coulombinitialsymmetry} give
\begin{align*}
 \int\rho_0\nabla\varphi\cdot(K*\rho_0)
 =2\iint x\cdot K(x-y)\rho_0(x)\rho_0(y)\dd x\dd y=-\frac1{2\pi}.
\end{align*}
Using~\eqref{eq:referencebiaslimit}, we quantify the leading term in $\mathscr{A}_2$, recalled in \eqref{eq:biasidentity}, by
\[
 \varepsilon(t):=\sup_{0<s\le t}\left|s^{-1}\E_{Q^{\otimes2}}[F_{s,t}(Y^1,Y^2)]+\frac1{2\pi}\right|
 \longrightarrow0,
 \qquad
 \left|\int_0^t\E_{Q^{\otimes2}}[F_{s,t}(Y^1,Y^2)]\dd s+\frac{t^2}{4\pi}\right|
 \le\frac{t^2}2\varepsilon(t),
\]
and thus obtain 
\[
 \sup_{N\ge2}\left|\frac N{t^2}
 (\E_{P_N}\varphi(X_t^1)-\E_Q\varphi(Y_t))-\frac\chi{4\pi}\right|
 \le\frac{2\chi C_{\varphi,L}}5\sqrt t+\frac\chi2\varepsilon(t)\longrightarrow0,
\]
where this estimate follows from~\eqref{eq:biasidentity} and~\eqref{eq:biasremainder}. Choosing $t_*\le1$ such that 
\begin{equation}\label{eq:small_time_total_variation}
	(2\chi C_{\varphi,L}/5)\sqrt t+(\chi/2)\varepsilon(t)\le\chi/(8\pi)
\end{equation}
for every $0<t\le t_*$, we obtain
\begin{equation}\label{eq:biaslowerbound}
 \E_{P_N}\varphi(X_t^1)-\E_Q\varphi(Y_t)
 \ge\frac{\chi t^2}{8\pi N},\qquad 0<t\le t_*.
\end{equation}
For any $T>0$, define
\begin{equation}\label{eq:tvlowerconstant}
 T_{1}:=\min\{T,t_*\},\qquad
 c_T^{(1)}:=\frac{\chi T_{1}^2}{16\pi\|\varphi\|_\infty}>0.
\end{equation}
We apply~\eqref{eq:tvboundedobservable} with $f=\varphi$.
Total variation contracts under projection because each event in the image space has an inverse image in the original path space, so its defining supremum is taken over a smaller class of events. Thus,
\begin{equation}\label{eq:total_variation_lower_bound}
	\begin{aligned}
 \|P_N^{(1)}|_{[0,T]}-Q|_{[0,T]}\|_{\TV}
 &\ge\|\operatorname{Law}_{P_N}(X_{T_{1}}^1)-\rho_{T_{1}}(x)\dd x\|_{\TV}\\
 &\ge\frac{|\E_{P_N}\varphi(X_{T_{1}}^1)-\E_Q\varphi(Y_{T_{1}})|}{2\|\varphi\|_\infty}
 \ge\frac{\chi T_{1}^2}{16\pi\|\varphi\|_\infty N}=\frac{c_T^{(1)}}{N}.\end{aligned}
\end{equation}
Together with~\eqref{eq:collectivetvlower}, this proves the lower bound in \eqref{eq:optimalfixedTV} with
\begin{equation}\label{eq:collectivetvlowerconstant}
 c_T:=\min\{c_T^{(1)},c_T^{(\ge2)}\}.
\end{equation}
For $k=1$, Pinsker's inequality~\eqref{eq:pinsker} and~\eqref{eq:total_variation_lower_bound}
give $H_1(T)\ge 2(c_T^{(1)})^2/N^2$.
To obtain the entropy lower bound uniformly in $k$, set $T_{\text{ent}}:=\min\{T,t_0\}$ with $t_0$ from Lemma~\ref{lem:initialdriftcorrelation}. Entropy contraction under time restriction due to \eqref{eq:marginalentropyidentity}, and Lemma~\ref{lem:quadraticentropylower} give, for $k\ge2$,
\[
 H_k(T)\ge H_k(T_{\text{ent}})
 \ge\frac{\chi^2T_{\text{ent}}^3}{768\pi^2\sigma_0^2}\frac{k(k-1)}{N^2}
 \ge\frac{\chi^2T_{\text{ent}}^3}{1536\pi^2\sigma_0^2}\frac{k^2}{N^2}.
\]
Combining the two cases, we may take

\begin{equation}\label{eq:entropylowerconstant}
 c_T^{\mathrm{ent}}:=\min\left\{2(c_T^{(1)})^2,
 \frac{\chi^2T_{\text{ent}}^3}{1536\pi^2\sigma_0^2}\right\}>0,
\end{equation}
The upper bounds in~\eqref{eq:optimalfixedTV} and~\eqref{eq:optimalfixedentropy}
are given by Theorem~\ref{thm:sharprate}.
\end{proof}

\begin{remark}\label{rem:vanishingmemory}

In contrast, using only $B_1$ instead of the sharper upper bound \eqref{eq:shorttimedrift} would then give only
\begin{equation}\label{eq:remark_6.6_1}
	 \left|\E_{P_N}F_{s,t}(X^1,X^2)
       -\E_{Q^{\otimes2}}F_{s,t}(Y^1,Y^2)\right|
 \le C\sqrt{sH_2(s)}\le C\frac{s}{N},
\end{equation}
and
\begin{equation}\label{eq:remark_6.6_2}
	|\E_{P_N}\pmb{\mathscr{F}}_{i,j,\ell,s}(\mathbf X)
       -\E_{Q^{\otimes N}}\pmb{\mathscr{F}}_{i,j,\ell,s}(\mathbf Y)|\le C s/N.
\end{equation}
Then the estimate \eqref{eq:remark_6.6_2} can not yield the lower bound \eqref{eq:initialdriftcorrelation} by choosing small enough time as in \eqref{eq:22222}.
 Integrating the estimate \eqref{eq:remark_6.6_1} in time gives $|\mathscr{A}_1|\le Ct^2/N$. By Lemma~\ref{lem:referenceinitiallimit}, $\mathscr{A}_2\sim\chi t^2/(4\pi N)$ as $t\downarrow0$. Thus the bound on $|\mathscr{A}_1|$ has the same order in $t$ as the leading term of $\mathscr{A}_2$. These bounds also do not imply~\eqref{eq:biaslowerbound} by choosing small enough time $t_*$ as in \eqref{eq:small_time_total_variation}. 
\end{remark}

\begin{remark}[Short time order of one-particle path relative entropy]\label{rem:shorttimeentropyorder}

For $k=1$, for almost every $s>0$, the decomposition in \eqref{eq:sharpdecomposition} becomes
\[
 \E_{P_N}[D_1(s,\mathbf X)\mid\mathcal F_s^1]
 =-\frac{b[\rho](s,X_s^1)}{N}+ \frac{N-1}{N}\E_{P_N}[V_{12}(s)\mid\mathcal F_s^1].
\]
Applying~\eqref{eq:sharpexternal} on $[0,s]$ with the short time
parameter $\widehat\lambda_s$ from~\eqref{eq:shorttimeconstants} gives
\[
 \E_{P_N}\left|\frac{N-1}{N}\E_{P_N}[V_{12}(s)\mid\mathcal F_s^1]\right|^2
 \le\frac{H_2(s)-H_1(s)}{4\widehat\lambda_s}
 \le C\frac{s^3}{N^2},\qquad 0<s\le1,
\]
where we used~\eqref{eq:shortentropy} and $\widehat\lambda_s^{-1}=O(s)$.
By~\eqref{eq:shorttimedrift} and the Cauchy--Schwarz inequality, the
cross term in the squared drift error $|\E_{P_N}[D_1(s,\mathbf X)\mid\mathcal F_s^1]|^2$ is $O(s^{5/2}/N^2)$. Thus
\eqref{eq:marginalentropyidentity} yields, uniformly in $N\ge2$,
\[
 H_1(T)=\frac{1}{4N^2}\int_0^T\E_{P_N}|b[\rho](s,X_s^1)|^2\dd s
         +O\left(\frac{T^{7/2}}{N^2}\right).
\]
By~\eqref{eq:mckean_vlasov_IKS}, \eqref{eq:initialdensityfieldcontinuity},
and~\eqref{eq:averagedfieldestimate}, $b[\rho](s,\cdot)/s$ converges
uniformly to $\chi K*\rho_0$, which does not require the compact support assumption of initial densities according to the proof of \eqref{eq:initialdensityfieldcontinuity}. Pinsker's inequality~\eqref{eq:pinsker},
and~\eqref{eq:apptvl1} give
\[
 \|\Law_{P_N}(X_s^1)-\rho_0(x)\dd x\|_{\TV}
 \le\sqrt{H_1(s)/2}+\tfrac12\|\rho_s-\rho_0\|_1.
\]
The right-hand side tends to zero uniformly in $N$ by~\eqref{eq:shortentropy}
and~\eqref{eq:initialdensityfieldcontinuity}. Then by using \eqref{eq:convolutionbound} and \eqref{eq:tvboundedobservable}, we have that
\[
\begin{aligned}
&\left|\frac{\mathbb E_{P_N}|b[\rho](s,X_s^1)|^2}{s^2}
-\int_{\mathbb R^2}|\chi(K*\rho_0)(x)|^2\rho_0(x)\,\mathrm dx\right|\\
&\qquad\le \left\|\left|\frac{b[\rho](s,\cdot)}s\right|^2-|\chi(K*\rho_0)(x)|^2\right\|_\infty\\
&\qquad+2\|\chi(K*\rho_0)(x)\|_\infty^2
\left\|\operatorname{Law}_{P_N}(X_s^1)-\rho_0(x)\,\mathrm dx\right\|_{\mathrm{TV}} \rightarrow 0, \text{  as } s \downarrow 0 .
\end{aligned}
\]
Hence when $T$ is small enough,  
\begin{equation}\label{eq:oneparticleentropyasymptotic}
 H_1(T)=\frac{\chi^2T^3}{12N^2}
       \int_{\R^2}|(K*\rho_0)(x)|^2\rho_0(x)\dd x
       +o\left(\frac{T^3}{N^2}\right),
\end{equation}
uniformly in $N\ge2$. Next, what remains to be proved is that the coefficient $\int_{\R^2}|(K*\rho_0)(x)|^2\rho_0(x)\dd x>0$. For any $\psi\in C_c^{\infty}(\mathbb R^2)$, using $-\nabla\cdot K=\delta_0$, we have that
\begin{equation}\label{eq:wcefc}
	\int_{\mathbb R^2} K*\rho_0(x) \cdot \nabla \psi (x) \dd x = -\int_{\mathbb R^2} \nabla \cdot ( K*\rho_0(x))\psi (x) \dd x=  \int_{\mathbb R^2}  \rho_0(x)\psi (x) \dd x.
\end{equation}
Since  $\rho_0$ is a continuous bounded probability density, then we can choose a nonempty ball $B\subset\mathbb R^2$ such that $\rho_0\ge c$ on $B$ for some constant $c>0$. If $\int_{\R^2}|(K*\rho_0)(x)|^2\rho_0(x)\dd x=0$, 
\begin{equation*}
	0 \leq c \int_B|(K*\rho_0)(x)|^2 \mathrm{~d} x \leq \int_{\mathbb{R}^2} \rho_0(x)|(K*\rho_0)(x)|^2 \mathrm{~d} x=0.
\end{equation*}
Thus $K*\rho_0=0$ almost every in $B$. We choose a non-zero and nonnegative function $\psi\in C_c^{\infty}(B)$. Then according to \eqref{eq:wcefc}, we have that
\begin{equation*}
	0=\int_B (K*\rho_0) \cdot \nabla \psi \mathrm{~d} x=\int_B \rho_0 \psi \mathrm{~d} x \geq c \int_B \psi \mathrm{~d} x>0,
\end{equation*}
which makes a contradiction and yields that $\int_{\R^2}|(K*\rho_0)(x)|^2\rho_0(x)\dd x$ is strictly positive.
 Hence the one-particle path relative entropy has sharp time order $T^3/N^2$.
\end{remark}

According to Remark \ref{rem:shorttimeentropyorder}, when the time is sufficiently small, the leading term in the projected drift error for the one-particle relative entropy is the correction due to excluded self-interaction, i.e., $-\frac{b[\rho](s,X_s^1)}{N}$. Compared with the one-particle relative entropy, the projected drift error $\E_{P_N}[D_i\mid\mathcal F_t^k]$ corresponding to the multi-particle relative entropy additionally includes the contribution of observed particles, i.e., $\frac1N\sum_{\substack{j\le k\\j\ne i}}V_{ij}$. Through a more refined analysis of the projected drift error, we find that the contribution of observed particles is the dominant term, rather than $-\frac{b[\rho](s,X_s^1)}{N}$ from the one-particle relative entropy. Using the entropy identity \eqref{eq:marginalentropyidentity}, we further prove a sharp time estimate for the multi-particle relative entropies for sufficiently small time as in Proposition \ref{lem:multiparticleshorttimeentropy}.

\begin{proof}[\textbf{Proof of Proposition \ref{lem:multiparticleshorttimeentropy}}]

\emph{Step 1. The estimates of Brownian motion.}
For independent paths $Z^1,Z^2$ under $R^{\otimes2}$, set
\[
\begin{gathered}
 J_s(\omega^1,\omega^2):=\int_0^s e^{u-s}K(\omega_s^1-\omega_u^2)\dd u,\\
 \check\rho_0(z):=\rho_0(-z),\qquad
 q_0:=\rho_0*\check\rho_0,\qquad q_r:=\mathscr{P}_rq_0,
\end{gathered}
\]
where $\mathscr{P}_r=e^{r\Delta}$. Independence of the initial positions and Brownian increments gives
\begin{equation}\label{eq:two_brownian_laws}
	 \Law_{R^{\otimes2}}(Z_s^1-Z_u^2)=q_{s+u}(z)\dd z,\qquad 0\le u\le s .
\end{equation}
By the Cauchy--Schwarz
inequality, continuity of translations in $L^2$ and heat semigroup theory,
\begin{equation}\label{eq:settings_time_order_relative_entropy}
\begin{aligned}
 q_0(0)&=\|\rho_0\|_2^2,\qquad
 \|q_r\|_\infty\le\|q_0\|_\infty\le\|\rho_0\|_2^2,\\
 \|q_0(\cdot+h)-q_0\|_\infty
 &\le\|\rho_0\|_2\|\rho_0(\cdot+h)-\rho_0\|_2
 \longrightarrow0\text{  as } h\to0,\\
 \sup_{0\le r\le2s}\|q_r-q_0\|_\infty&\longrightarrow0 \text{  as }s\downarrow0.
\end{aligned}	
\end{equation}

Writing $p_h(z)=(4\pi h)^{-1}e^{-|z|^2/4h}$ for the heat kernel, since $\nabla\cdot K=-\delta_0$ and the heat semigroup can commute with the divergence operator on $\mathbb R^n$, then for $r>0$ and $|e|=1$ we have
\[
\begin{aligned}
 2\pi r\, (\mathscr{P}_hK)(re)\cdot e&=\int_{|z|=r}(\mathscr{P}_{h}K) (z) \cdot z/r d \textbf{S}\\
 &=\int_{|z|\le r}\nabla\cdot(\mathscr{P}_hK)(z)\dd z\\
 &=-\int_{|z|\le r}p_h(z)\dd z
 =-\bigl(1-e^{-r^2/(4h)}\bigr).
\end{aligned}
\]
Consequently, 
\begin{equation}\label{eq:shorttimeheatcoulomb}
 (\mathscr{P}_hK)(z)=K(z)\bigl(1-e^{-|z|^2/(4h)}\bigr),\qquad h>0.
\end{equation}

For $0\le u<v\le s$, the independent Brownian increment of the second path and independence of the paths $Z_1,Z_2$ give
\begin{equation}\label{eq:2eqdfqdc}
	\begin{aligned}
		 \E_{R^{\otimes2}}\bigl[K(Z_s^1-Z_v^2)
     \mid Z_s^1,Z^2|_{[0,u]}\bigr]&= \E_{R^{\otimes2}}\bigl[K(Z_s^1-Z_u^2-(Z_v^2-Z_u^2))
     \mid Z_s^1,Z^2|_{[0,u]}\bigr]
     \\
     &=(\mathscr{P}_{v-u}K)(Z_s^1-Z_u^2).
	\end{aligned}
\end{equation}
By \eqref{eq:two_brownian_laws}, \eqref{eq:shorttimeheatcoulomb} and \eqref{eq:2eqdfqdc},
\begin{equation}\label{eq:shorttimebrownianpaircorrelation}
\begin{aligned}
 &\E_{R^{\otimes2}}
   [K(Z_s^1-Z_u^2)\cdot K(Z_s^1-Z_v^2)]\\
   &= \E_{R^{\otimes2}}
   [K(Z_s^1-Z_u^2)\cdot \E_{R^{\otimes2}}\bigl[K(Z_s^1-Z_v^2)
     \mid Z_s^1,Z^2|_{[0,u]}\bigr]]
   \\
 &=\int_{\R^2}q_{s+u}(z)|K(z)|^2
       \bigl(1-e^{-|z|^2/(4(v-u))}\bigr)\dd z.
\end{aligned}
\end{equation}
The same conditioning as in \eqref{eq:shorttimebrownianpaircorrelation}, \eqref{eq:appheatmoment}, \eqref{eq:settings_time_order_relative_entropy}  and the near/far estimate in~\eqref{eq:convolutionbound} give
\begin{equation}\label{eq:fubini_requirement_G}
	\begin{aligned}
 &\E_{R^{\otimes2}}[|K(Z_s^1-Z_u^2)|\,|K(Z_s^1-Z_v^2)|]\\
 &\qquad\le C(v-u)^{-1/2}\E_{R^{\otimes2}}|K(Z_s^1-Z_u^2)|\\
 &\qquad\le C(v-u)^{-1/2}\bigl(\|\rho_0\|_2^2+1/(2\pi)\bigr).
\end{aligned}
\end{equation}
Since $\int_0^s\int_u^s(v-u)^{-1/2}\dd v\dd u=4s^{3/2}/3$, \eqref{eq:fubini_requirement_G} and Fubini's theorem give
\begin{equation}\label{eq:cwfecdw}
	\E_{R^{\otimes2}}|J_s(Z^1,Z^2)|^2
 =2\int_0^s\int_u^s e^{u+v-2s}\E_{R^{\otimes2}}
   [K(Z_s^1-Z_u^2)\cdot K(Z_s^1-Z_v^2)]\dd v\dd u .
\end{equation}
For $0<\delta<1$ and $h\downarrow0$, polar coordinates give
\begin{equation}\label{eq:Kernel_estimate_lacal}
	\begin{aligned}
 \int_{|z|\le\delta}|K(z)|^2\bigl(1-e^{-|z|^2/(4h)}\bigr)\dd z
 &=\frac{1}{4\pi}\int_0^{\delta^2/(4h)}\frac{1-e^{-w}}w\dd w\\
 &=\frac{\log(1/h)}{4\pi}+O_\delta(1),
\end{aligned}
\end{equation}
using $\int_0^1(1-e^{-w})\dd w/w+\int_1^\infty e^{-w}\dd w/w<\infty$ and $\int_1^{\delta^2/4h} 1/w \dd w = \log (1/h) + \log(\delta^2/4)$.
By \eqref{eq:settings_time_order_relative_entropy}, for each $\varepsilon>0$, we can choose $\delta$ and then $s$ small enough such that
\begin{equation}\label{eq:continuity_two_brownian_laws}
\sup_{\substack{0\le u\le s\\|z|\le\delta}}
 |q_{s+u}(z)-\|\rho_0\|_2^2|\le \sup_{0\le r\le2s}\|q_r-q_0\|_\infty + \sup_{|z|\leq\delta}|q_0(z)-q_0(0)| \le\varepsilon.	
\end{equation}
With $h:=v-u$, for the small enough $s$ and the fixed $\varepsilon$ and $\delta$,  \eqref{eq:shorttimebrownianpaircorrelation}, \eqref{eq:Kernel_estimate_lacal} and \eqref{eq:continuity_two_brownian_laws} then give
\begin{equation}\label{eq:approximation_estimate_eq:shorttimebrownianpaircorrelation}
	\begin{aligned}
& \left|\E_{R^{\otimes2}}
   [K(Z_s^1-Z_u^2)\cdot K(Z_s^1-Z_v^2)] -\frac{\|\rho_0\|_2^2}{4\pi}\log(1/h)\right| \\
 &\qquad \leq  \int_{|z|\le\delta}|q_{s+u}(z)-\|\rho_0\|_2^2||K(z)|^2
       \bigl(1-e^{-|z|^2/(4h)}\bigr)\dd z      +\int_{|z|\ge\delta}q_{s+u}(z)|K(z)|^2
       \bigl(1-e^{-|z|^2/(4h)}\bigr)\dd z
       \\
 &\qquad\quad+\left|\int_{|z|\le\delta}\|\rho_0\|_2^2|K(z)|^2
       \bigl(1-e^{-|z|^2/(4h)}\bigr)\dd z -\frac{\|\rho_0\|_2^2}{4\pi}\log(1/h)\right|           \\
 &\qquad\le \varepsilon\int_{|z|\le\delta}
   |K(z)|^2\bigl(1-e^{-|z|^2/(4h)}\bigr)\dd z\\
 &\qquad\quad+\frac{1}{(2\pi\delta)^2}+\|\rho_0\|_2^2 ~O_\delta(1)
 \le\frac{\varepsilon}{4\pi}\log(1/h)+C_\delta .
\end{aligned}
\end{equation}
Integrating the bound on $\E_{R^{\otimes2}}
   [K(Z_s^1-Z_u^2)\cdot K(Z_s^1-Z_v^2)]$, and using \eqref{eq:cwfecdw} and \eqref{eq:approximation_estimate_eq:shorttimebrownianpaircorrelation} yield
\[
 \limsup_{s\downarrow0}
 \left|\frac{\E_{R^{\otimes2}}|J_s(Z^1,Z^2)|^2}{s^2\log(1/s)}
       -\frac{\|\rho_0\|_2^2}{4\pi}\right|
 \le\frac{\varepsilon}{4\pi},
\]
where we use the fact that
\[
\begin{aligned}
 2\int_0^s\int_u^s\log(1/(v-u))\dd v\dd u
 &=2\int_0^s(s-h)\log(1/h)\dd h\\
 &=s^2\log(1/s)+\tfrac32s^2,\\
 \sup_{0\le u<v\le s}|e^{u+v-2s}-1|&\le 2s .
\end{aligned}
\]
Since $\varepsilon$ is arbitrary,
\begin{equation}\label{eq:shorttimebrownianpairvariance}
 \E_{R^{\otimes2}}|J_s(Z^1,Z^2)|^2
 =\frac{\|\rho_0\|_2^2}{4\pi}s^2\log(1/s)
  +o\bigl(s^2\log(1/s)\bigr).
\end{equation}

\emph{Step 2. The second moment under the nonlinear reference law.}
For the densities $L_s^{(1)},L_s^{(2)}$ corresponding with \eqref{eq:brownian_girsanov_density} by the independent Brownian paths $Z^i_s=Z_0^i+\sqrt{2} W^i_s ~(i\in\{1,2\})$, using \eqref{eq:historychangeofmeasure}, \eqref{eq:referencedensitysecond}, and~\eqref{eq:shorttimedrift} gives
\begin{equation}\label{eq:two_brownian_girsanov_densities}
	\begin{aligned}
 \frac{\dd (Q|_{[0,s]})^{\otimes2}}{\dd(R|_{[0,s]})^{\otimes2}}
 &=L_s^{(1)}L_s^{(2)},\qquad \E_R L_s^i=1,\\
 \E_R[|L_s^i|^2]&\le\exp\left\{\frac{B_1^2}{2}\int_0^s u^2\dd u\right\}
 =e^{B_1^2s^3/6},\\
 \E_{R^{\otimes2}}|L_s^{(1)}L_s^{(2)}-1|^2
 &=\bigl(\E_R[L_s^2]\bigr)^2-1\le e^{B_1^2s^3/3}-1=O(s^3).
\end{aligned}
\end{equation}
Conditioning on $Z_s^1$ and $Z_0^2$, and using~\eqref{eq:exp} with
$\theta=1/(18\pi s)$ yield
\begin{equation}\label{eq:four_moment_J_two_brownian}
	 \E_{R^{\otimes2}}|J_s(Z^1,Z^2)|^4
 \le \frac{1}{(2\pi)^4}\sup_{z,a}\E_z A_s(a)^4
 \le\frac{4}{(2\pi)^4\theta^2}=O(s^2).
\end{equation}
By the Cauchy--Schwarz inequality, \eqref{eq:two_brownian_girsanov_densities} and \eqref{eq:four_moment_J_two_brownian},
\begin{equation}\label{eq:sdcevcdwv}
\begin{aligned}
 &\left|\E_{Q^{\otimes2}}|J_s(Y^1,Y^2)|^2
       -\E_{R^{\otimes2}}|J_s(Z^1,Z^2)|^2\right|\\
 &\qquad=\left|\E_{R^{\otimes2}}
       [(L_s^{(1)}L_s^{(2)}-1)|J_s(Z^1,Z^2)|^2]\right|
 \le Cs^{5/2}.
\end{aligned}	
\end{equation}

Since
\[
 \E_{Q^{\otimes2}}[\chi J_s(Y^1,Y^2)\mid Y^1]
 =\chi\int_0^s e^{u-s}(K*\rho_u)(Y_s^1)\dd u=b[\rho](s,Y_s^1),
\]
by~\eqref{eq:centeredpairforce} and~\eqref{eq:shorttimedrift}, we have that
\[
\begin{aligned}
 \E_{Q^{\otimes2}}|V_{12}(s,\mathbf Y)|^2
 &=\chi^2\E_{Q^{\otimes2}}|J_s(Y^1,Y^2)|^2-\E_Q|b[\rho](s,Y_s)|^2,\\
 0\le\E_Q|b[\rho](s,Y_s)|^2&\le B_1^2s^2.
\end{aligned}
\]
Together with~\eqref{eq:shorttimebrownianpairvariance} and \eqref{eq:sdcevcdwv}, this gives
\begin{equation}\label{eq:shorttimereferencepairvariance}
 \E_{Q^{\otimes2}}|V_{12}(s,\mathbf Y)|^2
 =\frac{\chi^2\|\rho_0\|_2^2}{4\pi}s^2\log(1/s)\bigl(1+o(1)\bigr).
\end{equation}

\emph{Step 3. The squared sum of the observed interactions.}
For $k\ge2$, set
\[
 S_k(s,\boldsymbol\omega):=\sum_{i=1}^k
       \left|\sum_{\substack{j\le k\\j\ne i}}V_{ij}(s,\boldsymbol\omega)\right|^2.
\]
For $j,\ell\ne i$ and $j\ne\ell$, conditional independence gives
\[
\begin{aligned}
 &\E_{Q^{\otimes k}}[V_{ij}(s,\mathbf Y)\cdot V_{i\ell}(s,\mathbf Y)\mid Y^i]\\
 &\qquad=\E_{Q^{\otimes k}}[V_{ij}(s,\mathbf Y)\mid Y^i]
         \cdot\E_{Q^{\otimes k}}[V_{i\ell}(s,\mathbf Y)\mid Y^i]=0 .
\end{aligned}
\]
Thus
\begin{equation}\label{eq:shorttimeinternalreferencevariance}
 \E_{Q^{\otimes k}}S_k(s,\mathbf Y)
 =k(k-1)\E_{Q^{\otimes2}}|V_{12}(s,\mathbf Y)|^2.
\end{equation}
Applying Lemma~\ref{lem:historysubgaussian} with the drift bound \eqref{eq:shorttimedrift}
on $[0,s]$ gives $\widehat\Lambda_s$ in~\eqref{eq:shorttimeconstants}.
Using $\widehat\lambda_s$ in the proof of~\eqref{eq:sharpinternalexp}, we obtain
\begin{equation}\label{eq:dcvcq}
\E_{Q^{\otimes k}}e^{2\ell\Xi}
 \le \E_{Q^{\otimes k}}e^{2s\widehat\lambda_s\Xi}\le2,\qquad
 \Xi:=\frac{S_k(s,\cdot)}{k^2s},\qquad 0<s\le1,	
\end{equation}
where $\widehat\lambda_s\ge\ell/s$ as in Lemma~\ref{lem:shortentropy}.
With $\overline\Xi:=\Xi-\E_{Q^{\otimes k}}\Xi$ and \eqref{eq:dcvcq}, we have
\begin{equation}\label{eq:csvdcds}
\begin{aligned}
 0\le \E_{Q^{\otimes k}}\Xi&\le\frac{\log2}{2\ell},\qquad
 |\overline\Xi|\le \Xi+\frac{\log2}{2\ell},\\
 \E_{Q^{\otimes k}}\bigl[|\overline\Xi|^2 e^{\ell|\overline\Xi|}\bigr]
 &=\E_{Q^{\otimes k}}\bigl[|\overline\Xi|^2 e^{-\ell|\overline\Xi|}e^{2\ell|\overline\Xi|}\bigr] \le C\E_{Q^{\otimes k}}e^{2\ell\Xi}\le C,\\
 \log\E_{Q^{\otimes k}} e^{\pm\theta\overline\Xi}
 &\le \frac{\theta^2}{2}
       \E_{Q^{\otimes k}}\bigl[|\overline\Xi|^2 e^{\ell|\overline\Xi|}\bigr]
 \le C\theta^2,\qquad 0<\theta\le\ell,
\end{aligned}	
\end{equation}
where the last bound uses $e^x\le1+x+\tfrac12x^2e^{|x|}$ and
$\E_{Q^{\otimes k}}\overline\Xi=0$. With $P=P_N^{(k)}|_{[0,s]}$
and $S=Q^{\otimes k}|_{[0,s]}$, \eqref{eq:entropyvariational} and \eqref{eq:dcvcq} give
\[
 2\ell~\E_{P_N^{(k)}}\Xi\le H_k(s)+\log2,
\]
which together with \eqref{eq:entropyvariational} and \eqref{eq:csvdcds} yields that
\begin{equation}
	\theta\left|\E_{P_N^{(k)}}\Xi-\E_{Q^{\otimes k}}\Xi\right|\le H_k(s)+C\theta^2.
\end{equation}
Taking $\theta=sk/N\le\ell$ with $s\leq\min\{1,\ell\}$ and using~\eqref{eq:shortentropy},
\begin{align}
 &\left|\E_{P_N}S_k(s,\mathbf X)-\E_{Q^{\otimes k}}S_k(s,\mathbf Y)\right|
 \notag\\
 &\qquad\le k^2s\left(\frac{H_k(s)}{\theta}+C\theta\right)
 \le Cs^2\frac{k^3}{N}\le Cs^2 k^2.\label{eq:shorttimeinternaltransfer}
\end{align}
By~\eqref{eq:shorttimereferencepairvariance}, \eqref{eq:shorttimeinternalreferencevariance},
\eqref{eq:shorttimeinternaltransfer}, and $k^2\le2k(k-1)$,
\begin{equation}\label{eq:shorttimeinternalparticlevariance}
 \E_{P_N}S_k(s,\mathbf X)
 =\frac{\chi^2\|\rho_0\|_2^2}{4\pi}
   k(k-1)s^2\log(1/s)\bigl(1+o(1)\bigr)
\end{equation}
uniformly over $2\le k\le N$.

\emph{Step 4. The leading term of the projected drift error and path entropy.}
Write $Q_s=Q|_{[0,s]}$. Let $\widetilde f_j$ be the density with respect to $Q_s$ of the conditional law of $X^N|_{[0,s]}$ given $\mathcal F_s^j$ for $1\le j<N$, which exists due to \eqref{eq:appconditionaldensity}.
By exchangeability and~\eqref{eq:conditionalentropychain},
\[
 \Delta_j(s):=H_{j+1}(s)-H_j(s)
 =\E_{P_N\otimes Q_s}[\widetilde f_j\log \widetilde f_j].
\]
For $A\in\mathcal F_s^j\subset \mathcal F_s^{j+1}$, $B\in\mathcal B(C([0,s];\R^2))$, and $j<N-1$,
\[
\begin{aligned}
\int_{A\times B}\widetilde f_j\,\mathrm d(P_N\otimes Q_s)
&=P_N\bigl(A\cap\{X^N|_{[0,s]}\in B\}\bigr)\\
&=\int_A
   P_N\bigl(X^N|_{[0,s]}\in B\mid\mathcal F_s^{j+1}\bigr)(\omega)
   \,P_N(\mathrm d\omega)\\
&=\int_A\left(\int_B
   \widetilde f_{j+1}(\omega,\eta)\,Q_s(\mathrm d\eta)\right)
   P_N(\mathrm d\omega)\\
&=\int_{A\times B}\widetilde f_{j+1}\,\mathrm d(P_N\otimes Q_s).
\end{aligned}
\]
Thus
\[
 \widetilde f_j=\E_{P_N\otimes Q_s}
 \bigl[\widetilde f_{j+1}\mid\mathcal F_s^j\otimes\mathcal B(C([0,s];\R^2))\bigr].
\]
Conditional Jensen's inequality for $x\log x$ gives
\[
 \Delta_j(s)\le\Delta_{j+1}(s),\qquad
 \Delta_k(s)
 \le\frac{\sum_{j=k}^{m-1}\Delta_j(s)}{m-k}
 \le\frac{H_m(s)}{m-k},\qquad k<m\le N .
\]
In particular, \eqref{eq:shortentropy} yields
\begin{equation}\label{eq:cefcwawd}
	 \Delta_k(s)\le
 \begin{cases}
 4Ls^2 k/N^2,& 2k\le N \quad(m=2k),\\
 Ls^2/(N-k),& k<N<2k \quad(m=N).
 \end{cases}
\end{equation}
For $i\le k$, denote the projected drift error and its observed contribution by
\[
 \Gamma_i(s):=\E_{P_N}[D_i(s,\mathbf X)\mid\mathcal F_s^k],
 \qquad
 I_i(s):=\frac1N\sum_{\substack{j\le k\\j\ne i}}V_{ij}(s,\mathbf X).
\]
By~\eqref{eq:sharpdecomposition} and \eqref{eq:driftcenteredpairs},
\begin{equation}\label{eq:afeeacf}
\begin{aligned}
 \Gamma_i(s)-I_i(s)&=U_i(s)-\frac{b[\rho](s,X_s^i)}{N},\\
 U_i(s)&:=
 \begin{cases}
 \dfrac{N-k}{N}\E_{P_N}[V_{i,k+1}(s)\mid\mathcal F_s^k],& k<N,\\
 0,& k=N.
 \end{cases}
\end{aligned}	
\end{equation}
Using \eqref{eq:cefcwawd}, \eqref{eq:sharpexternal} with the short time parameters of Step 3
and $\widehat\lambda_s^{-1}\le s/\ell$, we obtain, for $k<N$,
\begin{equation}\label{eq:cwdwfvwe}
	\begin{aligned}
 \sum_{i=1}^k\E_{P_N}|U_i(s)|^2
 &\le\frac{s k(N-k)^2}{4\ell N^2}\Delta_k(s)\\
 &\le C s^3
 \begin{cases}
 k^2(N-k)^2/N^4,&2k\le N,\\
 k(N-k)/N^2,&k<N<2k
 \end{cases}\\
 &\le C\frac{s^3k^2}{N^2}.
\end{aligned}
\end{equation}
By~\eqref{eq:shorttimedrift}, 
\begin{equation}\label{eq:vwvds}
 \frac1{N^2}\sum_{i=1}^k\E_{P_N}|b[\rho](s,X_s^i)|^2
 \le\frac{B_1^2s^2 k}{N^2}.	
\end{equation}
Writing $\boldsymbol\Gamma$ and $\boldsymbol I$ for the vectors of components
$\Gamma_i$ and $I_i$, respectively, by \eqref{eq:afeeacf}, \eqref{eq:cwdwfvwe} and \eqref{eq:vwvds}, we obtain
\begin{align}
 \E_{P_N}|\boldsymbol\Gamma(s)-\boldsymbol I(s)|^2
 &\le C\frac{s^3k^2+s^2k}{N^2},\nonumber\\
 \sup_{N\ge k\ge2}
 \frac{N^2\E_{P_N}|\boldsymbol\Gamma(s)-\boldsymbol I(s)|^2}
      {k(k-1)s^2\log(1/s)}
 &\le C\frac{2s+1}{\log(1/s)}\label{eq:caseevc}
 \longrightarrow0 .
\end{align}
Also, by the Cauchy--Schwarz inequality,
\[
\begin{aligned}
 &\left|\E_{P_N}|\boldsymbol\Gamma(s)|^2
       -\E_{P_N}|\boldsymbol I(s)|^2\right|=\left|\E_{P_N}|\boldsymbol\Gamma(s)-\boldsymbol I(s)+\boldsymbol I(s)|^2
       -\E_{P_N}|\boldsymbol I(s)|^2\right|\\
 &\qquad\le
 2\bigl(\E_{P_N}|\boldsymbol I(s)|^2\bigr)^{1/2}
  \bigl(\E_{P_N}|\boldsymbol\Gamma(s)-\boldsymbol I(s)|^2\bigr)^{1/2}
 +\E_{P_N}|\boldsymbol\Gamma(s)-\boldsymbol I(s)|^2,
\end{aligned}
\]
which combined with \eqref{eq:shorttimeinternalparticlevariance}, \eqref{eq:caseevc} and
$\E_{P_N}|\boldsymbol I(s)|^2=N^{-2}\E_{P_N}S_k(s,\mathbf X)$,
\[
 \E_{P_N}|\boldsymbol\Gamma(s)|^2
 =\frac{\chi^2\|\rho_0\|_2^2}{4\pi}
  \frac{k(k-1)}{N^2}s^2\log(1/s)\bigl(1+o(1)\bigr),
 \qquad s\downarrow0,
\]
uniformly over $2\le k\le N$. Finally, \eqref{eq:marginalentropyidentity} gives
\[
\begin{aligned}
 H_k(T)
 &=\frac14\int_0^T\E_{P_N}|\boldsymbol\Gamma(s)|^2\dd s\\
 &=\frac{\chi^2\|\rho_0\|_2^2}{16\pi}\frac{k(k-1)}{N^2}
     \left(\int_0^T s^2\log(1/s)\dd s\right)\bigl(1+o(1)\bigr),
\end{aligned}
\]
which together with
\begin{equation*}
	\int_0^T s^2\log(1/s)\dd s=\frac{T^3}{3}\log(1/T)+\frac{T^3}{9}.
\end{equation*}
proves~\eqref{eq:multiparticleentropyasymptotic}.  This combined with \eqref{eq:oneparticleentropyasymptotic} completes the proof of Proposition \ref{lem:multiparticleshorttimeentropy}.
\end{proof}

\appendix
\section{Proof of Lemma~\ref{lem:occupation}}\label{app:occupation}
\begin{proof}
We first establish the singular moment estimate for the heat kernel. Since $Z_s=z+\sqrt2W_s$, its transition density for $s>0$ is
\[
 p_s(z,x):=\frac1{4\pi s}\exp\left(-\frac{|x-z|^2}{4s}\right),
 \qquad \int_{\R^2}p_s(z,x)\dd x=1.
\]
Fix $0<q<2$ and split the integral into the ball of radius $\sqrt s$ centered at the singularity $a$ and its complement,
\begin{align*}
 \E_z|Z_s-a|^{-q}
 &=\int_{|x-a|\le\sqrt s}|x-a|^{-q}p_s(z,x)\dd x
 +\int_{|x-a|>\sqrt s}|x-a|^{-q}p_s(z,x)\dd x.
\end{align*}
Inside the ball, use $p_s(z,x)\le(4\pi s)^{-1}$ to obtain
\begin{equation}\label{eq:A.1}
	\begin{aligned}
 \int_{|x-a|\le\sqrt s}|x-a|^{-q}p_s(z,x)\dd x
 &\le\frac1{4\pi s}\,2\pi\int_0^{\sqrt s}r^{1-q}\dd r\\
 &=\frac1{2s}\frac{s^{(2-q)/2}}{2-q}
 =\frac1{2(2-q)}s^{-q/2}.
\end{aligned}
\end{equation}
The condition $q<2$ ensures integrability of the radial integral at radius zero.
Outside the ball, using $|x-a|^{-q}\le s^{-q/2}$ and the unit mass of the heat kernel yields
\begin{equation}\label{eq:A.2}
	\begin{aligned}
 \int_{|x-a|>\sqrt s}|x-a|^{-q}p_s(z,x)\dd x
 &\le s^{-q/2}\int_{|x-a|>\sqrt s}p_s(z,x)\dd x
 \le s^{-q/2}.
\end{aligned}
\end{equation}
Adding~\eqref{eq:A.1} and~\eqref{eq:A.2} gives
\begin{equation}\label{eq:appheatmoment}
 \sup_{z,a}\E_z|Z_s-a|^{-q}\le c_qs^{-q/2},
 \qquad c_q:=1+\frac1{2(2-q)}.
\end{equation}
Following the classical Kac moment method of \cite{1999-SPA-FitzsimmonsPitman}, we next bound all positive integer moments of the occupation integral $A_h(a):=\int_0^h|Z_s-a|^{-1}\dd s$, then establish exponential integrability by a series expansion and the monotone convergence theorem. To avoid assuming integrability of the singular potential in advance, fix $M>0$ and temporarily write
$V_{M,a}(x):=\min\{M,|x-a|^{-1}\}$, with value $M$ at $x=a$, and
$A_{h,M}(a):=\int_0^hV_{M,a}(Z_s)\dd s$.

\noindent\emph{Step 1. Iterating the Markov property backwards through the ordered times.}

Tonelli's theorem gives
\[
 \E_z A_{h,M}(a)^m
 =\int_{[0,h]^m}\E_z\prod_{\ell=1}^m V_{M,a}(Z_{s_\ell})
       \dd s_1\cdots\dd s_m.
\]
The integrand is invariant under permutations of the time coordinates.
 Hence
\begin{equation}\label{eq:apporderedmoment}
 \E_z A_{h,M}(a)^m
 =m!\int_{0<s_1<\cdots<s_m<h}
       \E_z\prod_{\ell=1}^m V_{M,a}(Z_{s_\ell})\dd s_1\cdots\dd s_m.
\end{equation}

Set $s_0:=0$ and let $\mathcal H_s:=\sigma(Z_0,W_u:0\le u\le s)$ be the filtration generated by the initial variable and the Brownian motion up to time $s$.
Estimate~\eqref{eq:appheatmoment} with $q=1$ implies, for every $r>0$,
\begin{equation}\label{eq:apptruncatedheat}
 \sup_{a,y}\E_y V_{M,a}(Z_r)\le c_1r^{-1/2},\qquad c_1=\frac32.
\end{equation}
The bound is uniform in the singularity location $a$, the starting point $y$, and the truncation level $M>0$.

The increment
$Z_{s_m}-Z_{s_{m-1}}=\sqrt2(W_{s_m}-W_{s_{m-1}})$ is independent of
$\mathcal H_{s_{m-1}}$ and has the same law as $\sqrt2W_{s_m-s_{m-1}}$, whereas
$Z_{s_{m-1}}$ is $\mathcal H_{s_{m-1}}$-measurable. Since $V_{M,a}$ is bounded and Borel measurable, the Markov property and~\eqref{eq:apptruncatedheat} give, almost surely,
\begin{equation}\label{eq:appconditionalheat}
 \begin{aligned}
 &\E_z\left[V_{M,a}(Z_{s_m})\mid\mathcal H_{s_{m-1}}\right]\\
 &=\E_z\left[V_{M,a}\left(Z_{s_m}-Z_{s_{m-1}}+Z_{s_{m-1}}\right)
       \mid\mathcal H_{s_{m-1}}\right]\\
 &=\left.\E_y V_{M,a}(Z_{s_m-s_{m-1}})\right|_{y=Z_{s_{m-1}}}
 \le c_1(s_m-s_{m-1})^{-1/2}.
 \end{aligned}
\end{equation}
Using~\eqref{eq:appconditionalheat} and the tower property now yields
\begin{align*}
 \E_z\prod_{\ell=1}^m V_{M,a}(Z_{s_\ell})
 &=\E_z\left[\prod_{\ell=1}^{m-1}V_{M,a}(Z_{s_\ell})
       \E_z\big[V_{M,a}(Z_{s_m})\mid\mathcal H_{s_{m-1}}\big]\right]\\
 &\le c_1(s_m-s_{m-1})^{-1/2}
       \E_z\prod_{\ell=1}^{m-1}V_{M,a}(Z_{s_\ell}).
\end{align*}
Iterate through $s_{m-1},\ldots,s_2$ and finally use
$\E_z V_{M,a}(Z_{s_1})\le c_1s_1^{-1/2}$ to obtain
\begin{equation}\label{eq:appproductmoment}
 \E_z\prod_{\ell=1}^m V_{M,a}(Z_{s_\ell})
 \le c_1^m\prod_{\ell=1}^m(s_\ell-s_{\ell-1})^{-1/2}.
\end{equation}
Substituting~\eqref{eq:appproductmoment} into~\eqref{eq:apporderedmoment} gives
\begin{equation}\label{eq:appsimplexbound}
 \E_z A_{h,M}(a)^m\le m!c_1^m
 \int_{0<s_1<\cdots<s_m<h}
 \prod_{\ell=1}^m(s_\ell-s_{\ell-1})^{-1/2}\dd s_1\cdots\dd s_m.
\end{equation}

\noindent\emph{Step 2. Evaluating the ordered time integral.}
Set $r_\ell:=s_\ell-s_{\ell-1}$. This linear change of variables has Jacobian one and maps the domain to
$r_\ell>0$, $\sum_{\ell=1}^m r_\ell<h$. Rescaling $r_\ell=hu_\ell$ gives
\begin{equation}\label{eq:appdirichlet}
\begin{aligned}
 &\int_{0<s_1<\cdots<s_m<h}
 \prod_{\ell=1}^m(s_\ell-s_{\ell-1})^{-1/2}\dd s_1\cdots\dd s_m\\
 &\qquad=h^{m/2}\int_{\substack{u_\ell>0\\\sum_{\ell=1}^m u_\ell<1}}
                 \prod_{\ell=1}^m u_\ell^{-1/2}\dd u_1\cdots\dd u_m
 =h^{m/2}\frac{\Gamma(1/2)^m}{\Gamma(1+m/2)},
\end{aligned}
\end{equation}
where $\Gamma$ denotes the Gamma function.

Substitute~\eqref{eq:appdirichlet} into~\eqref{eq:appsimplexbound} and let $M\uparrow\infty$. Since $A_{h,M}(a)^m\uparrow A_h(a)^m$, monotone convergence yields
\begin{equation}\label{eq:appoccupationmoment}
 \sup_{z,a}\E_z A_h(a)^m
 \le\frac{m!\,[c_1\Gamma(1/2)]^m h^{m/2}}{\Gamma(1+m/2)}.
\end{equation}
Applying~\eqref{eq:appoccupationmoment} with moment order $2m$, expanding the exponential, and using $\binom{2m}{m}\le4^m$, $\Gamma(m+1)=m!$ and $\Gamma(1/2)=\sqrt{\pi}$ gives
\begin{equation}\label{eq:appsquaredseries}
 \E_z e^{\theta A_h(a)^2}
 \le\sum_{m=0}^\infty\frac{(2m)!}{(m!)^2}(c_1^2\pi\theta h)^m
 \le\sum_{m=0}^\infty(4c_1^2\pi\theta h)^m.
\end{equation}
Summing the geometric series in~\eqref{eq:appsquaredseries} for $4c_1^2\pi\theta h<1$ and recalling that $c_1=3/2$ complete the proof of Lemma~\ref{lem:occupation}. 

\end{proof}

\section{Proof of Lemma~\ref{lem:conditionalchain}}\label{app:chain}
\begin{proof}
Throughout this proof, fix $N$ and $t$ and use the local notation
\[
 Q_t:=Q|_{[0,t]},\qquad
 P_\ell:=P_N^{(\ell)}|_{[0,t]},\quad \ell\in\{k,k+1\}.
\]
Thus $P_\ell$ is the interacting path law of the constructed particle system \eqref{eq:particle_system_IKS} on $C([0,t];\R^2)^\ell$, whereas $Q_t^{\otimes\ell}$ is the independent reference law. In particular, $H_\ell(t)=H(P_\ell\mid Q_t^{\otimes\ell})$. 
Let $\nu_t^k$ be the conditional law of $X^{k+1}|_{[0,t]}$ given $\mathcal F_t^k:=\sigma(X_s^i:s\le t,\ i\le k)$. 

Define
\[
 f_{k+1}(u,v):=\frac{\dd P_{k+1}}{\dd Q_t^{\otimes(k+1)}}(u,v),
 \qquad
 f_k(u):=\frac{\dd P_{k}}{\dd Q_t^{\otimes k}}(u).
\]
By~\eqref{eq:unstoppeddensity} and Lemma~\ref{lem:globaldensity}, the density $\mathcal Z_t$ is strictly positive and finite $Q_t^{\otimes N}$-almost surely, and hence $P_N|_{[0,t]}\sim Q_t^{\otimes N}$. Let $\pi_k$ denote projection onto the first $k$ paths. For every Borel set $A\subset C([0,t];\R^2)^k$,
\[
 P_k(A)=0
 \iff P_N|_{[0,t]}(\pi_k^{-1}(A))=0
 \iff Q_t^{\otimes N}(\pi_k^{-1}(A))=0
 \iff Q_t^{\otimes k}(A)=0.
\]
Thus $P_k\sim Q_t^{\otimes k}$. Since
\[
 P_k(\{f_k=0\})
 =\int_{\{f_k=0\}}f_k(u)Q_t^{\otimes k}(\dd u)=0,
\]
the equivalence $P_k\sim Q_t^{\otimes k}$ gives $Q_t^{\otimes k}(\{f_k=0\})=0$. Moreover, $\int f_k\,\dd Q_t^{\otimes k}=1$ implies that $f_k$ is finite almost everywhere. Consequently,
\begin{equation}\label{eq:marginaldensitypositive}
 0<f_k(u)<\infty\qquad Q_t^{\otimes k}\text{-a.e.}
\end{equation}

For every Borel set $A\subset \bigl(C([0,t];\R^2)\bigr)^k$, Tonelli's theorem gives
\[
\begin{aligned}
\int_A f_k(u)\,Q_t^{\otimes k}(du)
&=P_{k}(A)\\
&=P_{k+1}(A\times C([0,t];\R^2))\\
&=\int_{A\times C([0,t];\R^2)}f_{k+1}(u,v)\,
Q_t^{\otimes k}(du)\,Q_t(dv)\\
&=\int_A\left(\int_{C([0,t];\R^2)}f_{k+1}(u,v)\,Q_t(dv)\right)
Q_t^{\otimes k}(du).
\end{aligned}
\]
Almost everywhere uniqueness of Radon--Nikodym densities and \eqref{eq:marginaldensitypositive} allow us to choose the version
\begin{equation}\label{eq:lemC_2}
	f_k(u)=\int_{C([0,t];\R^2)} f_{k+1}(u,v)Q_t(\dd v)>0\quad Q_t^{\otimes k}\text{-a.e.}
\end{equation}
All subsequent quotients are taken on the full measure set where~\eqref{eq:marginaldensitypositive} and~\eqref{eq:lemC_2} hold. For a Borel set $B\subset C([0,t];\R^2)$, since
\begin{equation}\label{eq:lemC_1}
	\int_{C([0,t];\R^2)}\frac{f_{k+1}(u,v)}{f_k(u)}Q_t(\dd v)=1,
\end{equation}
and
\begin{align*}
 \int_A\nu_t^k(u,B)P_k(\dd u)&=P_{k+1}(A\times B)\\
 &=\int_{A\times B}f_{k+1}(u,v)Q_t^{\otimes k}(\dd u)Q_t(\dd v)\\
 &=\int_A\left(\int_B\frac{f_{k+1}(u,v)}{f_k(u)}Q_t(\dd v)\right)
       f_k(u)Q_t^{\otimes k}(\dd u)\\
 &=\int_A\left(\int_B\frac{f_{k+1}(u,v)}{f_k(u)}Q_t(\dd v)\right)
       P_k(\dd u),
\end{align*}
the conditional law has density
\begin{equation}\label{eq:appconditionaldensity}
 \nu_t^k(u,\dd v)=\frac{f_{k+1}(u,v)}{f_k(u)}Q_t(\dd v).
\end{equation}
This gives a version of the conditional law of the $(k+1)$-st path given the first $k$ paths.
The inequality $r\log r-r+1\ge0$, with $0\log0=0$, and \eqref{eq:lemC_1} imply that
\begin{equation}\label{eq:lemC_4}
	H(\nu_t^k(u,\cdot)\mid Q_t)
 =\int_{C([0,t];\R^2)}\left[
 \frac{f_{k+1}(u,v)}{f_k(u)}\log\frac{f_{k+1}(u,v)}{f_k(u)}
 -\frac{f_{k+1}(u,v)}{f_k(u)}+1\right]Q_t(\dd v)\ge0.
\end{equation}
By the marginal density identity~\eqref{eq:lemC_2} and Jensen's inequality for the convex function $x\mapsto x\log x$, with $0\log0:=0$, we have
\begin{equation}\label{eq:marginalentropyjensen}
\begin{aligned}
 H_k(t)
 &=\int f_k(u)\log f_k(u)Q_t^{\otimes k}(\dd u)\\
 &\le\int\!\int f_{k+1}(u,v)\log f_{k+1}(u,v)
 Q_t(\dd v)Q_t^{\otimes k}(\dd u)
 =H_{k+1}(t).
\end{aligned}
\end{equation}
 Since $\int f_k\,\dd Q_t^{\otimes k}=1$, the inequality $x\log x-x+1\ge0$ gives
\[
 H_k(t)
 =\int(f_k\log f_k-f_k+1)\,\dd Q_t^{\otimes k}\ge0,
\]
which combined with~\eqref{eq:uncutentropybound} and \eqref{eq:marginalentropyjensen} yields
\begin{equation}\label{eq:lemC_3}
0	\le H_k(t)\leq H_{k+1}(t)\le H_N(t) \leq C_T<\infty.
\end{equation}
Take $\ell=k,k+1$. On $0<f_\ell<1$, the bound $r\log r\ge-1/e$ and the fact that the reference law is a probability measure give
\[
 \int_{\{0<f_\ell<1\}}-f_\ell\log f_\ell\,\dd Q_t^{\otimes\ell}
 \le\frac1e.
\]
On the other hand, the definition and finiteness of relative entropy imply
\begin{equation}\label{eq:applogpositive}
\begin{aligned}
 \int_{\{f_\ell\ge1\}}f_\ell\log f_\ell\,\dd Q_t^{\otimes\ell}
 &=H_\ell(t)+\int_{\{0<f_\ell<1\}}-f_\ell\log f_\ell\,\dd Q_t^{\otimes\ell}\\
 &\le C_T+\frac1e.
\end{aligned}
\end{equation}
Combining~\eqref{eq:applogpositive} with the negative part bound yields
\begin{equation}\label{eq:logdensityintegrability}
 \int|\log f_\ell|\,\dd P_\ell
 =\int f_\ell|\log f_\ell|\,\dd Q_t^{\otimes\ell}
 \le C_T+\frac2e<\infty,\qquad \ell\in\{k,k+1\}.
\end{equation}
Using \eqref{eq:lemC_2}, \eqref{eq:logdensityintegrability} and the conditional density~\eqref{eq:appconditionaldensity}, we may therefore integrate
$\log f_{k+1}=\log f_k+\log(f_{k+1}/f_k)$ under the joint law to obtain
\begin{equation}\label{eq:appchainidentity}
\begin{aligned}
 H_{k+1}(t)
 &=\int_{\bigl(C([0,t];\R^2)\bigr)^k}f_k(u)\log f_k(u)Q_t^{\otimes k}(\dd u)\\
 &\quad+\int_{\bigl(C([0,t];\R^2)\bigr)^k}f_k(u)
 H(\nu_t^k(u,\cdot)\mid Q_t)Q_t^{\otimes k}(\dd u)\\
 &=H_k(t)+\E_{P_N}H(\nu_t^k\mid Q|_{[0,t]}).
\end{aligned}
\end{equation}
Rearranging~\eqref{eq:appchainidentity} gives~\eqref{eq:conditionalentropychain}, which, together with~\eqref{eq:lemC_4} and~\eqref{eq:lemC_3}, completes the proof.
\end{proof}

\section{Continuity of the density at the initial time}\label{app:browniancomparison}

We now verify $\|\rho_r-\rho_0\|_1\to0$ as $r\downarrow 0$. Recall the Brownian reference law $R$ from Section~\ref{sec:notations_conventions}. Under $R$, $Z_u=Z_0+\sqrt2W_u^R$, where $Z_0$ has density $\rho_0$ and is independent of the Brownian motion.
Fix $0<r\le1$. The bound $|b[\rho](u,x)|\le B_1u$ from the proof of Lemma~\ref{lem:shortentropy}
verifies Novikov's condition. Girsanov's theorem and weak uniqueness of the frozen reference equation~\eqref{eq:frozenreferenceequation}
(Lemma~\ref{lem:frozenreference}, with starting time zero and one point history $\gamma_0=z$, followed by averaging over $\rho_0(z)\dd z$) give
\begin{equation}\label{eq:appbrownianRN}
 \frac{\dd Q|_{[0,r]}}{\dd R|_{[0,r]}}(Z)
 =\exp\left\{\frac1{\sqrt2}\int_0^r b[\rho](u,Z_u)\cdot\dd W_u^R
 -\frac14\int_0^r|b[\rho](u,Z_u)|^2\dd u\right\}.
\end{equation}
Under $Q$, denote the same coordinate process by $Y$ and the transformed Brownian motion by $W^Q$.
The change of measure yields that
\[
 \dd W_u^R=\dd W_u^Q+\frac1{\sqrt2}b[\rho](u,Y_u)\dd u.
\]
Substituting this relation into the logarithm of~\eqref{eq:appbrownianRN} gives
\begin{equation}\label{eq:appbrownianlog}
 \log\frac{\dd Q|_{[0,r]}}{\dd R|_{[0,r]}}(Y)
 =\frac1{\sqrt2}\int_0^r b[\rho](u,Y_u)\cdot\dd W_u^Q
 +\frac14\int_0^r|b[\rho](u,Y_u)|^2\dd u.
\end{equation}
It\^o's isometry gives
\begin{equation}\label{eq:appbrownianisometry}
 \E_Q\left|\frac1{\sqrt2}\int_0^r b[\rho](u,Y_u)\cdot\dd W_u^Q\right|^2
 =\frac12\E_Q\int_0^r|b[\rho](u,Y_u)|^2\dd u
 \le\frac{B_1^2}{2}\int_0^r u^2\dd u=\frac{B_1^2r^3}{6}<\infty.
\end{equation}
Taking expectation in \eqref{eq:appbrownianlog} with respect to $Q$, with the martingale term justified by~\eqref{eq:appbrownianisometry}, gives, by the definition of relative entropy,
\begin{equation}\label{eq:referencebrownianentropy}
 \begin{aligned}
 H(Q|_{[0,r]}\mid R|_{[0,r]})
 &=\E_Q\log\frac{\dd Q|_{[0,r]}}{\dd R|_{[0,r]}}(Y)\\
 &=\frac14\E_Q\int_0^r|b[\rho](u,Y_u)|^2\dd u\\
 &\le\frac{B_1^2}{4}\int_0^r u^2\dd u=\frac{B_1^2r^3}{12}.
 \end{aligned}
\end{equation}

We now identify the reference time marginal and convert path entropy into an $L^1$ density estimate.
Let $e_r(\omega):=\omega(r)$. Under $R$, $Z_r=Z_0+\sqrt2W_r^R$, with $Z_0$ independent of the Brownian motion. The density of $\sqrt2W_r^R$ is the planar heat kernel $p_r$, so the conditional density of $Z_r$ given $Z_0=y$ is $p_r(x-y)$.
\[
 p_r(x):=\frac1{4\pi r}e^{-|x|^2/(4r)},\qquad
 (\mathscr{P}_r\rho_0)(x)=\int_{\R^2}p_r(x-y)\rho_0(y)\dd y.
\]
For every Borel set $A\subset\R^2$,
\begin{align*}
 (R|_{[0,r]}\circ e_r^{-1})(A)
 &=R(Z_r\in A)\\
 &=\int_{\R^2}\rho_0(y)\int_Ap_r(x-y)\dd x\dd y\\
 &=\int_A(\mathscr{P}_r\rho_0)(x)\dd x.
\end{align*}
\begin{equation}\label{eq:referencetimemarginals}
 R|_{[0,r]}\circ e_r^{-1}=(\mathscr{P}_r\rho_0)(x)\dd x,
 \qquad Q|_{[0,r]}\circ e_r^{-1}=\rho_r(x)\dd x,
\end{equation}
where $e_r^{-1}(A)$ denotes the inverse image of $A$ under evaluation.
By~\eqref{eq:referencetimemarginals}, for every such $A$,
\begin{equation}\label{eq:apptvcontraction}
 \left|\int_A(\rho_r-\mathscr{P}_r\rho_0)\dd x\right|
 =\left|Q|_{[0,r]}(e_r^{-1}(A))-R|_{[0,r]}(e_r^{-1}(A))\right|
 \le\|Q|_{[0,r]}-R|_{[0,r]}\|_{\TV}.
\end{equation}
Taking the supremum over $A$ and combining~\eqref{eq:apptvcontraction} and~\eqref{eq:apptvl1} with Pinsker's inequality~\eqref{eq:pinsker} yields
\begin{equation}\label{eq:referencemarginalpinsker}
 \begin{aligned}
 \|\rho_r-\mathscr{P}_r\rho_0\|_1
 &=2\|\rho_r(x)\dd x-(\mathscr{P}_r\rho_0)(x)\dd x\|_{\TV}\\
 &\le2\|Q|_{[0,r]}-R|_{[0,r]}\|_{\TV}\\
 &\le2\sqrt{\tfrac12 H(Q|_{[0,r]}\mid R|_{[0,r]})}
 =\sqrt{2H(Q|_{[0,r]}\mid R|_{[0,r]})}.
 \end{aligned}
\end{equation}
Substituting~\eqref{eq:referencebrownianentropy} into~\eqref{eq:referencemarginalpinsker} and applying the triangle inequality yields
\begin{equation}\label{eq:appinitialcontinuity}
\begin{aligned}
 \|\rho_r-\rho_0\|_1
 &\le\|\rho_r-\mathscr{P}_r\rho_0\|_1+\|\mathscr{P}_r\rho_0-\rho_0\|_1\\
 &\le\sqrt{2H(Q|_{[0,r]}\mid R|_{[0,r]})}+\|\mathscr{P}_r\rho_0-\rho_0\|_1\\
 &\le\frac{B_1}{\sqrt6}r^{3/2}+\|\mathscr{P}_r\rho_0-\rho_0\|_1\longrightarrow0, \text{ as } r \downarrow 0.
\end{aligned}
\end{equation}

\bibliographystyle{abbrv}
\bibliography{PEO_KS_2d.bib}

\end{document}